\documentclass[11pt,twoside]{article}

\usepackage[english]{babel}
\usepackage{amssymb}
\usepackage{mathrsfs}
\usepackage[reqno,tbtags]{amsmath}
\usepackage{amsthm}
\usepackage{amsfonts}
\usepackage{latexsym}
\usepackage{indentfirst}
\usepackage{color}
\usepackage[T1]{fontenc}
\usepackage{txfonts}
\usepackage{esint}
\usepackage{enumerate}
\usepackage{anysize}
\usepackage[colorlinks=true,
  linkcolor=blue,
  citecolor=red,
  urlcolor=magenta,
  backref=page,
  hyperfootnotes=false]{hyperref}

\allowdisplaybreaks[1]
\hypersetup{
  pdftitle={Strong Type Estimates for the Bilinear Hilbert Transform in the Range r > 1/2},
  pdfauthor={Mingming Cao, Dachun Yang, Wen Yuan and Yirui Zhao}
}

\newtheorem{theorem}{Theorem}[section]
\newtheorem{lemma}[theorem]{Lemma}

\newtheorem{proposition}[theorem]{Proposition}
\theoremstyle{definition}

\newtheorem*{remark*}{Remark}

\numberwithin{equation}{section}

\newcommand{\R}{\mathbb R}
\newcommand{\Z}{\mathbb Z}

\newcommand{\BHT}{\operatorname{BHT}}
\newcommand{\supp}{\operatorname{supp}}
\newcommand{\dist}{\operatorname{dist}}
\newcommand{\av}{\operatorname{avg}}
\newcommand{\1}{\mathbf 1}

\newcommand{\eps}{\varepsilon}

\DeclareMathOperator{\sgn}{sgn}

\hypersetup{bookmarksnumbered=true,bookmarksdepth=4}
\newcounter{proofpart}
\newcommand{\steplevel}{\ifnum\value{subsection}=0 2\else 3\fi}
\newcommand{\proofstep}[2]{\par\smallskip\noindent
  \stepcounter{proofpart}%
  \pdfbookmark[\steplevel]{Step #1: #2}{proofstep.\arabic{proofpart}}%
  \textbf{Step~#1:}\enspace\emph{#2.}\enspace\ignorespaces}
\newcommand{\proofcase}[2]{\par\smallskip\noindent
  \stepcounter{proofpart}%
  \pdfbookmark[4]{Case #1: #2}{proofcase.\arabic{proofpart}}%
  \textbf{Case~#1:}\enspace\emph{#2.}\enspace\ignorespaces}
\begin{document}
\title{\bfseries\Large The Bilinear Hilbert Transform in the Full H\"{o}lder Range}
\author{Mingming Cao, Dachun Yang, Wen Yuan and Yirui Zhao}
\date{\textcolor{red}{\today}}
\maketitle
\begingroup
\renewcommand{\thefootnote}{}
\footnotetext{
\par This project is partially supported by the National Natural Science
Foundation of China (Grant Nos. 12571101, 12431006, and 12371093),
the Beijing Natural Science Foundation (Grant No. 1262011), and the
Fundamental Research Funds for the Central Universities
(Grant No. 2253200028).}
\endgroup
\vspace{-0.7cm}
\begin{center}
\begin{minipage}{13cm}

\small\textbf{Abstract.}\quad
We resolve the longstanding open problem of whether the restriction $r>2/3$ in the theorem of Lacey and Thiele on the bilinear Hilbert transform can be removed. More precisely, we prove that the bilinear Hilbert transform is bounded from $L^p(\R) \times L^q(\R)$ to $L^r(\R)$  for all $p, q \in (1, \infty)$ satisfying $\frac1r = \frac1p + \frac1q$. This extends the theorem of Lacey and Thiele to the remaining range $1/2 < r \leq 2/3$. A fundamental obstruction arises from the fact that when $r<2/3$, even weak-type estimates fail uniformly over the class of bilinear multipliers introduced by Muscalu, Tao, and Thiele. To overcome this obstruction, we use the invariance of the multiplier under common translations of the two frequencies to express the corresponding sums as convolutions on compact Abelian groups. An even moment estimate for nested families of intervals reduces the problem to a collection of intervals of bounded overlap. On this collection, the midpoint relation $(x+t) + (x-t) = 2x$ allows us to localize $f$ and $g$ separately by Gaussian functions. The main point is to retain in a fourth moment estimate the sharp dimensional factor in Young's inequality, which also occurs in the normalization of the Gaussian functions.
\end{minipage}
\end{center}
\vspace{0.1cm}

\tableofcontents

\section{Introduction and main result}\label{sec:intro}
The bilinear Hilbert transform is defined by
\begin{equation}\label{eq:BHT}
\BHT(f, g)(x) 
:= \operatorname{p.v.}\int_{\R}f(x-t)g(x+t)\,\frac{dt}{t}, \qquad x \in \R, 
\end{equation}
for all $f, g \in \mathcal{S}(\R)$. The study of the bilinear Hilbert transform originated in Calderón’s work on the Cauchy integral along Lipschitz curves. In their celebrated resolution of Calderón’s conjecture, Lacey and Thiele \cite{LT1,LT2} established the strong-type estimate
\[
\|\BHT(f, g)\|_{L^r(\R)}
\le C_{p,q} \|f\|_{L^p(\R)} \|g\|_{L^q(\R)}
\]
whenever
\[
1<p,q<\infty,\qquad
\frac1r=\frac1p+\frac1q, \quad \text{and} \quad
r>\frac23.
\]
Their work marked a major advance in time-frequency analysis and laid the foundation for the subsequent development of the theory of multilinear singular Fourier multipliers.

A longstanding open problem is whether the restriction \(r>2/3\) can be removed. Indeed, for \(1<p,q<\infty\), the scaling relation \(1/r=1/p+1/q\) only requires that \(r>1/2\). Thus, the remaining question is whether the strong-type estimate of Lacey and Thiele continues to hold throughout the range $1/2 < r \leq 2/3$ (see \cite[Open Question 1.2]{Hu} and \cite[p. 2]{AG}). Recently, Di Plinio \cite[Theorem A]{DP} and Hu \cite[Theorem 1.1]{Hu} independently obtained the weak-type estimate
\[
\|\BHT(f,g)\|_{L^{2/3,\infty}(\R)}
\le C_{p, q} \|f\|_{L^p(\R)} \|g\|_{L^q(\R)}
\]
on the critical line $\frac1p+\frac1q=\frac32$ with $1<p, q<2$.

A natural approach to the full range of strong-type estimates would be to establish a restricted weak-type estimate at \((1,1,1/2)\) and then appeal to multilinear interpolation. However, Alves and Grafakos \cite[Theorem 1.1 and Corollary 1.2]{AG} have recently shown that this endpoint estimate fails, even when both functions are characteristic functions of sets of finite measure. The failure of the endpoint estimate leaves open the possibility of obtaining restricted weak-type estimates at exponents arbitrarily close to \((1,1,1/2)\), with constants that may deteriorate as the endpoint is approached. This distinction plays an essential role in our argument. In particular, it allows us to tolerate an arbitrarily small power loss in a suitably normalized estimate, which suffices to recover the desired strong-type bounds by multilinear interpolation.

In this article, we give an affirmative answer to the above question.

\begin{theorem}\label{thm:all}
Let $p, q \in (1, \infty)$ and $\frac{1}{r} = \frac{1}{p} + \frac{1}{q}$. Then there exists a positive constant $C_{p,q}$, depending only on $p$ and $q$, such that, for all $f, g \in \mathcal{S}(\R)$,
\[
\|\BHT(f, g)\|_{L^r(\R)}
\le C_{p, q}\|f\|_{L^p(\R)} \|g\|_{L^q(\R)}.
\]
Consequently, $\BHT$ extends uniquely to a bounded bilinear operator
from $L^p(\R)\times L^q(\R)$ to $L^r(\R)$.
\end{theorem}

\subsection{Main difficulties and ideas of the proof}
A difficulty in passing below $2/3$ can already be seen at a
single scale. Lacey \cite[Subsection~2.2]{Lac} showed that the
bounds for the corresponding bilinear wave packet sums cannot
hold uniformly over the choices of signs if $r<2/3$.
Moreover, for the class of multipliers of Muscalu, Tao, and
Thiele \cite{MTTsing} satisfying the differential inequalities
in \cite[(1.3)]{DP} relative to the diagonal, Di Plinio
\cite[Theorem~A]{DP} showed that the uniform weak type estimate
holds if and only if $r\ge2/3$. Thus, to study \eqref{eq:BHT}
in the range $r\in(1/2,2/3)$, we need to distinguish its multiplier
from other multipliers satisfying the same differential inequalities.

Throughout this article, let $e(t):=\exp(2\pi i t)$ for any
$t\in\R$ and let $\widehat f(\xi):=\int_{\R}f(x)e(-x\xi)\,dx$.
With this convention, the multiplier of $\BHT$ is
$m(\xi,\eta):=-i\pi\sgn(\xi-\eta)$. Observe that, for any
$\xi,\eta,\omega\in\R$,
\[
 m(\xi+\omega,\eta+\omega)=m(\xi,\eta).
\]
In the spatial variables, the same property follows from the
identity
\[
 e[\omega(x-t)]e[\omega(x+t)]=e(2\omega x).
\]
We use these two expressions of the modulation invariance of
$\BHT$ at different stages of the proof.

To explain the first use, let $U,V,W$ be trigonometric polynomials
on a compact Abelian group $G$ equipped with its Haar probability
measure. By the orthogonality of characters, we have
\[
 \sum_{\gamma\in\widehat G}
 \widehat U(\gamma)\widehat V(\gamma)\widehat W(-\gamma)
 =\int_G\int_G U(z)V(z')W(z+z')\,dz\,dz'
 =\int_G (U*V)(z)W(z)\,dz .
\]
In Section~\ref{sec:near}, we obtain an identity of this form
for the contributions of a collection of common frequency shifts
to the trilinear form of $\BHT$ (see \eqref{eq:lift}).
It allows us to estimate the sum over these frequencies by using
a convolution operator on $G$. The group and the frequencies
may change from one collection of intervals to another.
We therefore have to control both the convolution operators
and the sum over different collections.

For the second use, we retain the original integral on a family
of exceptional intervals. Since its three spatial variables
$y_1=x-t$, $y_2=x+t$, and $y_3=x$ satisfy $y_1+y_2=2y_3$,
we may localize the first two functions separately on a torus
and use the convolution of the two localizing functions for
the third one (see \eqref{eq:jointrepr}). This step leads to a
fourth moment estimate for convolutions. The dimension of the
torus may be large even though the original operator acts on
the real line. We explain below why the precise dependence of
this estimate on the dimension is needed.

\subsection{Spatial localization}\label{sec:spatial}
In this subsection, we reduce the study of the bilinear Hilbert transform to uniform estimates for finite sums of spatially localized trilinear forms. The localization preserves both the modulation invariance of the multiplier and the midpoint relation in the defining integral. We then introduce an exceptional set to obtain local average estimates on the good intervals and show that the contribution of the bad intervals is absolutely summable. 

Let $\vartheta$ be an even smooth function equal to one on
$[-2\cdot10^4,2\cdot10^4]$ and supported in
$[-4\cdot10^4,4\cdot10^4]$. For any $v\in\R$, let
\[
 m_0(v):=-i\pi\sgn(v)[\vartheta(v)-\vartheta(2v)]
 \quad\text{and}\quad K:=\check m_0,
\]
where $\check m_0$ denotes the inverse Fourier transform of $m_0$.
Then $m_0$ is supported in $\{v\in\R:10^4\le |v|\le4\cdot10^4\}$
and $\sum_{s\in2^\Z}m_0(sv)=-i\pi\sgn(v)$ for any $v\ne0$.
Let $\psi$ be a nonnegative Schwartz function with integral one
and $\supp\widehat\psi\subseteq[-1/100,1/100]$. Such a function
can be obtained by normalizing the squared modulus of a nonzero
Schwartz function with Fourier support in $[-1/200,1/200]$.
We choose $\vartheta$ and $\psi$ as in
Subsection~\ref{sec:terminal-aux} so that the Gevrey estimates
used in Section~\ref{sec:recursive} also hold.

For any standard dyadic interval $I$, let $s:=|I|$ and
$\psi_I(x):=\psi((x-c_I)/s)$ for any $x\in\R$. By the Poisson
summation formula, $\sum_{|I|=s}\psi_I(x)=1$. Define
\begin{equation}\label{eq:pieces}
 \Lambda_I(f,g,h):=\int_{\R}\psi_I(x)h(x)
    \int_{\R}f(x-t)g(x+t)\frac{1}{s}K\left(\frac{t}{s}\right)\,dt\,dx .
\end{equation}
We simply write $\Lambda_I$ for $\Lambda_I(f,g,h)$ when the three
functions are clear from the context. For any finite collection
$\mathcal C$, let $T_{\mathcal C}(f,g)$ be the function satisfying
$\int_\R T_{\mathcal C}(f,g)h=\sum_{I\in\mathcal C}\Lambda_I(f,g,h)$
for any bounded measurable function $h$.

For any $f,g\in L^2(\R)$, there exists a sequence of finite
collections $\{\mathcal C_n\}_{n\ge1}$ such that
\begin{equation}\label{eq:limit}
 \lim_{n\to\infty}\|T_{\mathcal C_n}(f,g)-\BHT(f,g)\|_{L^1(\R)}=0.
\end{equation}
Indeed, at each fixed scale $s$, by the nonnegativity of the
functions $\psi_I$ and the Cauchy--Schwarz inequality, we have
\[
 \sum_{|I|=s}\|T_{\{I\}}(f,g)\|_{L^1(\R)}
 \le \int_\R \frac{1}{s}\left|K\left(\frac{t}{s}\right)\right|
             \int_\R |f(x-t)g(x+t)|\,dx\,dt
 \le\|K\|_1\|f\|_{L^2(\R)} \|g\|_{L^2(\R)}.
\]
Thus, the sum at each scale converges absolutely in $L^1(\R)$.
For any $s\in(0,\infty)$, let $T_s$ be the operator with multiplier
$-i\pi\sgn(\xi-\eta)\vartheta(s(\xi-\eta))$. Summing over all
intervals of dyadic lengths from $a$ to $b$ gives $T_a-T_{2b}$.
By Fourier inversion and \cite[Theorem~1]{LT2}, first for
Schwartz functions and then by density in $L^2(\R)$, we obtain
\[
 T_s(f,g)=\int_\R\check\vartheta(v)
           \BHT(f(\cdot-sv),g(\cdot+sv))\,dv
 \quad\text{in }L^1(\R).
\]
Since $\int_\R\check\vartheta(v)\,dv=1$, by the continuity of
translations in $L^2(\R)$ and the dominated convergence theorem,
we conclude that $T_s(f,g)\to\BHT(f,g)$ in $L^1(\R)$ as $s\to0^+$.
For the other limit, the inverse Fourier transform of
$-i\pi\sgn(v)\vartheta(sv)$ has supremum norm bounded by a constant
multiple of $s^{-1}$. Hence, for $f,g\in L^1(\R)\cap L^2(\R)$,
\[
 \|T_s(f,g)\|_{L^1(\R)} 
 \lesssim \frac{1}{s}\int_{\R^2}|f(x-t)g(x+t)|\,dx\,dt
 =\frac{1}{2s}\|f\|_{L^1(\R)} \|g\|_{L^1(\R)}.
\]
The uniform $L^2(\R)\times L^2(\R)\to L^1(\R)$ estimate for $T_s$
then implies $T_s(f,g)\to0$ in $L^1(\R)$ as $s\to\infty$ for any
$f,g\in L^2(\R)$. By first choosing $a$ and $b$ and then truncating
the spatial sum at each of the finitely many scales, we obtain
\eqref{eq:limit}.

\subsection{The exceptional open set}
Let $\mathcal M$ be the uncentered Hardy--Littlewood maximal
operator on $\R$. By its weak type $(1,1)$ estimate, there
exists an absolute positive constant $C_*$ such that
\[
 O_0:=\{x\in\R:\mathcal M\1_E(x)>C_*X\}
       \cup\{x\in\R:\mathcal M\1_F(x)>C_*Y\}
 \quad\text{satisfies}\quad |O_0|\le 1/8.
\]
In Section~\ref{sec:select}, we enlarge $O_0$ to an open set $O$
of measure at most $1/4$. For the time being, let $O$ be any such
enlargement and let $H':=H\setminus O$. An interval $I$ of length
$s$ is said to be \emph{good} if $\dist(c_I,O^c)\le2s$ and
\emph{initially good} if $\dist(c_I,O_0^c)\le2s$. It is said to
be \emph{bad} if $\dist(c_I,O^c)>2s$. For any $I\subseteq J$
and $O_\star\in\{O_0,O\}$, we have
\[
 \dist(c_J,O_\star^c)\le\dist(c_I,O_\star^c)
                  +\frac{1}{2}(|J|-|I|).
\]
Thus, any good interval is initially good, and any dyadic
ancestor of an initially good interval is also initially good.
For an initially good interval $I$, by including a nearest
point of $O_0^c$ in the interval of integration and applying
the definition of $O_0$, we find that, for any $L\in[1,\infty)$,
\begin{equation}\label{eq:density}
 \int_{|y-c_I|\le Ls}|f(y)|\,dy\lesssim XLs
 \quad \text{ and } \quad
 \int_{|y-c_I|\le Ls}|g(y)|\,dy\lesssim YLs .
\end{equation}
For an arbitrary interval $I$, let $d_I:=\dist(c_I,O^c)/s$.
By using a nearest point of $O^c$ instead, we see that
\eqref{eq:density} holds with $L$ on the right-hand sides
replaced by $L+d_I$.

For any $|h|\le\1_{H'}$ and any $A\in(0,\infty)$, we claim that
\begin{equation}\label{eq:phys}
 |\Lambda_I(f,g,h)|\lesssim_A XYs(1+d_I)^{-A}.
\end{equation}
Indeed, $h(x)=0$ for almost every $x$ with $|x-c_I|<d_Is$.
On the set where $L\le1+(|x-c_I|+|t|)/s<2L$, with $L\ge1$
dyadic, we may therefore assume $L\gtrsim1+d_I$. The product
$|\psi_I(x)K(t/s)|$ is bounded by $C_mL^{-m}$ for any $m>0$.
By changing variables from $(x,t)$ to $(x-t,x+t)$ and using
the above variant of \eqref{eq:density}, we bound the contribution
of this set by a constant multiple of $s^{-1}L^{-m}XY(Ls)^2$.
Taking $m>A+2$ and summing over $L$ proves \eqref{eq:phys}.

If $I$ is bad, then $s<d(y):=\dist(y,O^c)\sim sd_I$ for any
$y\in I$. By \eqref{eq:phys} with $A=2$ and the disjointness
of the intervals of the same length, we obtain
\[
 \sum_{I\ \mathrm{bad}}|\Lambda_I|
 \lesssim XY\int_O\sum_{\genfrac{}{}{0pt}{}{s\in2^\Z}{s<d(y)}}
       \left(\frac{s}{d(y)}\right)^2\,dy
 \lesssim XY,
\]
where the implicit positive constants are independent of $O$.

\subsection{Local densities}\label{sec:count}

For any interval $I$ and $v\in L^1_{\mathrm{loc}}(\R)$, let
\begin{equation}\label{eq:localdensity}
 d_v(I):=\sup_{L\ge1}\frac{1}{L|I|}
              \int_{|x-c_I|\le L|I|}|v(x)|\,dx .
\end{equation}
By the same decomposition as in the proof of \eqref{eq:phys},
we have $|\Lambda_I(f,g,h)|\lesssim d_f(I)d_g(I)|I|$
whenever $|h|\le1$. Moreover, if $I\subseteq J$, then
$d_v(J)\le2d_v(I)$. Indeed, for any $L\ge1$, the interval
centered at $c_J$ with radius $L|J|$ is contained in the interval
centered at $c_I$ with radius $2L|J|$.

We also need to compare $d_v(I)$ with averages on intervals
which need not be centered at $c_I$. For any interval $D$
containing $c_I$ and satisfying $|D|\ge|I|$, we have
\begin{equation}\label{eq:witness}
 \int_D|v|\le d_v(I)|D|
 \quad \text{ and } \quad
 d_v(I)\lesssim\frac{|D|}{|I|}\inf_{x\in D}\mathcal Mv(x).
\end{equation}
The first inequality follows by taking $L=|D|/|I|$
in \eqref{eq:localdensity}. For the second one, we enlarge the
interval of radius $L|I|$ by $|D|$ on both sides. The resulting
interval contains $D$ and has length at most
$4L|I|(|D|/|I|)$. Taking the supremum over $L\ge1$
gives the desired estimate.

\subsection{Reduction to two estimates}\label{sec:strategy}

Let $E,F,H$ be measurable subsets of $\R$ such that
\[
 |H|=1,\qquad 0<X:=|E|\le Y:=|F|\le1,\qquad Z:=XY.
\]
Let $|f|\le\1_E$ and $|g|\le\1_F$. For any given
$\delta\in(0,1/10)$, our aim is to show that, for any finite
collection $\mathcal C$ of standard dyadic intervals, there
exists a measurable set $H'\subseteq H$, with $|H'|\ge3/4$,
such that, for any $|h|\le\1_{H'}$,
\[
 \bigg|\sum_{I\in\mathcal C}\Lambda_I(f,g,h) \bigg|
 \lesssim_\delta (XY)^{1-\delta},
\]
provided that $Y$ is sufficiently small depending only on $\delta$.
Here $\Lambda_I$ is the spatially localized form in \eqref{eq:pieces},
and the implicit positive constant is independent of $\mathcal C$.
The reason for allowing an arbitrarily small loss $\delta$ is that,
for any fixed $p,q\in(1,\infty)$, we can choose $\delta$ so that
$1-\delta>\max\{1/p,1/q\}$. The passage from this estimate to Theorem~\ref{thm:all} is given in Section~\ref{sec:conclusion}.

We reduce the problem to a collection of intervals with
a prescribed bound on their overlap. In the following proposition,
$O_0$ and the good intervals relative to $O$ are defined in
Subsection~\ref{sec:spatial}, and $d_v$ is defined in
\eqref{eq:localdensity}.

\begin{proposition}\label{prop:nx}
Let $N\ge2$ be an integer and $\eps\in(0,10^{-7})$ satisfy
$25\cdot10^N\eps<1/2$. Let $B$ be the least dyadic number
greater than or equal to $Z^{-\eps}$ and let $\Gamma:=B^{10^N}$.
If $Y$ is sufficiently small depending only on $N$ and $\eps$,
then, for any finite collection $\mathcal C$ of standard dyadic
intervals, there exist an open set $O\supseteq O_0$, with
$|O|\le1/4$, and a subcollection $\mathcal X$ of $\mathcal C$
having the following properties.
\begin{enumerate}[\normalfont(i)]
\item Any $I\in\mathcal X$ is good and satisfies
$\min\{d_f(I),d_g(I)\}>Z^2$. Moreover,
\begin{equation}\label{eq:nxoverlap}
 \bigg\|\sum_{I\in\mathcal X}\1_I \bigg\|_{L^{\infty}(\R)}\le Z^{-1}.
\end{equation}
\item For any $|h|\le\1_{H\setminus O}$, we have
\begin{equation}\label{eq:nxres}
 \bigg|\sum_{I\in\mathcal C\setminus\mathcal X}
            \Lambda_I(f,g,h) \bigg|
 \lesssim_{N,\eps}\Gamma^{C_\circ} ZY^{-1/(2N)},
\end{equation}
where $C_\circ$ is an absolute positive constant and the implicit
positive constant depends only on $N$, $\eps$, and the fixed cutoff
functions.
\end{enumerate}
\end{proposition}

Now let us describe the main points in the proof of
Proposition~\ref{prop:nx} and the estimate on $\mathcal X$.

\paragraph*{The sum over $\mathcal C\setminus\mathcal X$.}
For any $i\in\{0,\ldots,N\}$, let $t_i:=Y^{i/(2N)}$.
At the $i$th stage, the top intervals of the resulting collections
have overlap bounded, up to a power of $\Gamma$, by $t_i^{-2}$
(see \eqref{eq:nxdepth}). Estimating the sum separately on each
top would introduce this factor in the final estimate. To avoid this loss, we use the frequency separation
between nested collections to
cancel the linear terms in the expansion of an even moment.
By \eqref{eq:nxmoment}, this gives the square root of the overlap
bound. Combining this estimate with the factor $t_{i-1}$ from
the convolution test at the preceding stage, we obtain the
following bound in \eqref{eq:nxgoal} for the contribution at level $i$,
up to a power of $\Gamma$,
\[
 Z\frac{t_{i-1}}{t_i}=ZY^{-1/(2N)}.
\]
The remaining multiplier is estimated using $t_N=\sqrt Y$
in Lemma~\ref{lem:rem}. Thus, by first choosing $N$ sufficiently
large and then choosing $\eps$ sufficiently small,
we can bound the right-hand side of \eqref{eq:nxres} by
a constant multiple of $Z^{1-\delta}$.

\paragraph*{The sum over $\mathcal X$.}
By \eqref{eq:nxoverlap}, the overlap of $\mathcal X$ may still
be as large as $Z^{-1}$. To see the difficulty, assume for the
moment that all the intervals lie in an interval of length one.
An estimate of the form $|\Lambda_I|\lesssim Z|I|$ would then
give only a constant bound for the sum. We use
Proposition~\ref{prop:recur} to improve this estimate.
At each step, a test by functions of finitely many characters
detects whether an input is concentrated on a smaller set.
When this happens, we apply the induction hypothesis to the
part so obtained, keeping track of the average of a majorant of
its support. For the remaining part we combine the sifting
argument of Kelley and Meka \cite{KM}, as in Bloom and Sisask
\cite{BS}, with the almost-periodicity method of Croot and
Sisask \cite{CS} to obtain a fourth moment estimate.
For an earlier application of arithmetic regularity and counting
lemmas to cancellation for truncated multilinear Hilbert
transforms, we refer to Tao \cite{Tao}.

The role of the sharp constant in Young's inequality can be seen
as follows. For the localized Gaussian $K$ on an $n$-dimensional
torus $G$ in Lemma~\ref{lem:lie-gauss}, let
$\nu:=\int_G K^{4/3}$ and $\Omega:=\|K*K\|_2^2$. Then
\[
 \Omega\sim\left(\frac{4}{3\sqrt{3}}\right)^n\nu^3,
\]
where the positive equivalence constants are independent of $n$.
Proposition~\ref{p:angular} gives exactly the same dimensional
factor in the fourth moment estimate. As a consequence, each
of the two inputs contributes a factor $\Omega^{1/4}$ and the
third function contributes a factor $\Omega^{1/2}$. Their
product cancels the denominator $\Omega$ introduced by
\eqref{eq:jointrepr}. A loss exponential in $n$ at this point
could exceed $Z^{-\delta}$, since $n$ is allowed to grow as a
fixed power of $\log(2/Z)$.

\medskip

The remainder of this article is organized as follows.
In Sections~\ref{sec:select} and~\ref{sec:stable}, we select the
frequencies and determine the collection $\mathcal X$. In
Sections~\ref{sec:near}--\ref{sec:whitney}, we establish the
compact group representation, the convolution estimates, and
a local approximation lemma. Then Proposition~\ref{prop:nx} is proved in Sections~\ref{sec:rest}
and~\ref{sec:nonexc}. In Sections~\ref{sec:sift}
and~\ref{sec:leaves}, we establish the fourth moment estimate
and two localization lemmas needed for the proof of
Proposition~\ref{prop:recur} in Section~\ref{sec:recursive}.
Finally, in Section~\ref{sec:conclusion}, we combine the two
propositions and apply multilinear interpolation.

\paragraph*{Notation.}
Throughout this article, we denote by $\|\cdot\|_p$ the
$L^p$ quasi-norm when the underlying measure space is clear
from the context. We write $\mathbb T:=\R/\Z$ and use the Haar
probability measure on compact groups. For any bounded interval
$D$ of positive length, let $\av_D v:=|D|^{-1}\int_D v(x)\,dx$.
All logarithms without a subscript are natural.
For any two nonnegative quantities $U$ and
$V$, we write $U\lesssim V$ if $U\le CV$ for some positive
constant $C$ independent of the varying quantities, and
$U\sim V$ if $U\lesssim V\lesssim U$. The subscripts indicate
the dependence of the implicit positive constants. All such
constants and the positive equivalence constants may depend on
the fixed smooth cutoffs. In the proof of Proposition~\ref{prop:nx},
they may also depend on $N$ and $\eps$, unless otherwise indicated.
They are independent of the measures of the sets and of the finite
collections of intervals and wave packets.

All dyadic intervals are half-open. Unless otherwise specified,
we use the standard dyadic grid. A dyadic subinterval of an
interval $R$ is any member of this grid contained in $R$, even
when $R$ itself is not dyadic. Collections have no repetitions
unless a multiplicity is specified. For any interval $I$, let
$c_I$ be its center and, for any $L\in(0,\infty)$, let $LI$
be the interval centered at $c_I$ with length $L|I|$.

In Sections~\ref{sec:select}--\ref{sec:nonexc}, the exponent
$C_\circ$ of $\Gamma$ may vary from line to line, but is always
independent of $N$ and $\eps$. In these sections, $p$ and $q$
are auxiliary exponents. We use the following parameters
\begin{align}
 t_i&:=Y^{i/(2N)}\quad(0\le i\le N),\qquad
 B_i:=B^{10^{N+1-i}}\quad(1\le i\le N+1),\notag\\
 k&:=\left\lceil\frac{4}{\eps}\right\rceil,\qquad
 u:=\frac{1}{1-\eps},\qquad q:=u'=\frac{1}{\eps}.
 \label{eq:parameters}
\end{align}
In particular, $B_{N+1}=B$, $B_1=\Gamma$, and $t_i\ge Z$.
After fixing $N$ and $\eps$, we take $Y$ sufficiently small
so that $B\ge\max\{10^6,4k\}$ and the subsequent requirements
on $Y$ are satisfied.

\section{Selecting frequencies on ancestor intervals}\label{sec:select}

In this section, we construct the open set $O$ in
Proposition~\ref{prop:nx}. For any good interval $I$, we wish to
select a finite list of frequencies which accounts for the large
pairings of either input with test functions on \emph{any} ancestor
of $I$. To this end, we first estimate the number of selections
along a chain of intervals. We then show how to use the same list
for ancestors assigned to different dyadic grids.

\subsection{An elementary moment estimate}

In the proof of Lemma~\ref{lem:select} below and in
Section~\ref{sec:nonexc}, we estimate the even moments of a sum
by adding one term at a time. In both cases, frequency separation
implies that the integral of the linear term vanishes before spatial
truncation. The following lemma allows for the error due to this
truncation.

\begin{lemma}\label{lem:power}
Let $p\ge2$ be an even integer and let $W_1,\ldots,W_m\in L^p$
on a given measure space. Let $S_0:=0$ and, for any
$j\in\{1,\ldots,m\}$, let $S_j:=\sum_{l=1}^j W_l$. Assume that
\[
 \max_{1\le h\le m} \bigg|
   \sum_{j=1}^h p\operatorname{Re}
     \int |S_{j-1}|^{p-2}\overline{S_{j-1}}W_j \bigg|\le E.
\]
Then
\[
 \max_{1\le h\le m}\|S_h\|_p
 \lesssim E^{1/p}+\left(\sum_{j=1}^m\|W_j\|_p^2\right)^{1/2},
\]
where the implicit positive constant depends only on $p$.
\end{lemma}
\begin{proof}
Let $D:=\max_{1\le h\le m}\|S_h\|_p$ and
$L^2:=\sum_{j=1}^m\|W_j\|_p^2$. For any $h\in\{1,\ldots,m\}$,
we write
\[
 \int |S_h|^p=\sum_{j=1}^h\int
       \left(|S_{j-1}+W_j|^p-|S_{j-1}|^p\right).
\]
Expanding the integrand, we find that the sum of the terms of degree
at least two in $W_j$ and $\overline W_j$ is bounded in absolute value
by a constant multiple of $|S_{j-1}|^{p-2}|W_j|^2+|W_j|^p$.
By the assumption and H\"older's inequality, we obtain
\[
 D^p\le E+C_p\left(D^{p-2}L^2+L^p\right),
\]
with $C_p$ depending only on $p$. This implies the desired estimate.
\end{proof}

\subsection{The grids and the tests}\label{sec:coarse}

We may assume that $\mathcal C\ne\emptyset$. Let $s$ range over
the dyadic lengths from $\min_{I\in\mathcal C}|I|$ to
$s_{\max}:=\max_{I\in\mathcal C}|I|$. Denote by $\mathcal K_0$
the collection of the initially good intervals in $\mathcal C$
and all their standard dyadic ancestors of length at most $s_{\max}$.
Recall that \eqref{eq:density} holds for any $K\in\mathcal K_0$.

To localize the tests in space, we use the three shifted dyadic
grids of Muscalu, Tao, and Thiele \cite[Definition~4.1]{MTT}. At
length $l_s:=64\Gamma^8s$, the sets of endpoints of the three
grids are
\[
 l_s\left[\Z+(-1)^{\log_2 l_s}\sigma\right],
 \qquad \sigma\in\{0,1/3,2/3\}.
\]
Each grid is nested since the shifts at two consecutive lengths
differ by an integer multiple of the smaller length. The
intervals of length $l_s$ in these grids are called atoms. For any
$K\in\mathcal K_0$ of length $s$, we choose such an atom $D^*(K)$
satisfying
\[
 [c_K-8\Gamma^8s,c_K+8\Gamma^8s]\subseteq D^*(K).
\]
Indeed, the length of the interval on the left-hand side is less
than $l_s/3$, the distance between consecutive endpoints of the
three grids taken together.

For any list $\lambda\in\R^d$ and any nonnegative integer $b$, let
\begin{equation}\label{eq:words}
 W_b(\lambda):=\{v\cdot\lambda:v\in\Z^d,\ \|v\|_\infty\le b\},
 \qquad W_b(\emptyset):=\{0\}.
\end{equation}
The elements of $W_b(\lambda)$ are called words of bound $b$.
Repeated entries of $\lambda$ have distinct indices. For any
$i\in\{1,\ldots,N\}$, with the notation of \eqref{eq:parameters}, let
\begin{align*}
t &:= t_i,\quad L:=B_{i+1},\quad D_t :=\lceil t^{-10}\rceil,
 \quad w_i:=10kD_t,
\\
N_* & := \lceil1000k/\eps\rceil, \quad \text{and} \quad
 \mathcal H_t := \{2^{-j}:j\in\Z,\ t\le 2^{-j}\le1\}.
\end{align*}
The parameter $h_0\in\mathcal H_t$ determines both the number of
frequencies allowed in a test and the upper bound for its pairing
with an input.

\begin{lemma}\label{lem:select}
There exist an open set $O\supseteq O_0$ with $|O|\le1/4$ and,
for any $i\in\{1,\ldots,N\}$ and any atom $D$ of length $l_s$
in the three grids, a list $\gamma_D^i$ of real numbers with
the following properties.
\begin{enumerate}[\normalfont(i)]
\item Each list has at most $\lceil\Gamma^{20}t_i^{-2}\rceil$
entries. In each grid, the list of a parent is an initial segment
of the list of each of its children.
\item Let $I\in\mathcal C$ be good with respect to $O$, and let
$K\supseteq I$ be any standard dyadic ancestor with
$s:=|K|\le s_{\max}$. Fix $i\in\{1,\ldots,N\}$,
$h_0\in\mathcal H_t$, and let $\mathcal W:=W_{w_i}(\gamma^i_{D^*(I)})$.
Assume that $z\in L^1(\R)$ satisfies, for some list $\kappa$ of
real numbers,
\begin{align}
& |z(y)| \le L^8 \left(1+\frac{\dist(y,[c_K-Ls,c_K+Ls])}{s}\right)^{-N_*},
 \label{eq:envelope}
 \\
& \supp\widehat z \subseteq W_{2D_t}(\kappa)+[-L^5/s,L^5/s],
 \quad \#\kappa\le\lceil Lh_0^{-2}\rceil,\label{eq:testwords}
 \\
& \text{and} \quad 
\dist(\supp\widehat z,\mathcal W) > L^6/s.\label{eq:testgap}
\end{align}
Then, for either $(f_*,X_*)=(f,X)$ or $(g,Y)$, we have
\begin{equation}\label{eq:small-test}
 \left|\int_{\R} f_*z \, dx \right|\le (t/h_0)X_*s.
\end{equation}
\end{enumerate}
\end{lemma}

\begin{proof}
We adapt the maximal dissociated set argument used in Chang's
large spectrum estimate \cite[Lemma~3.1]{Chang}. The distinction
between $D^*(K)$ and $D^*(I)$ in \textup{(ii)} is important. We
perform the selection at $D^*(K)$ and, in the last step, transfer
the selected frequencies to the grid containing $D^*(I)$.

\proofstep{1}{Selection in a fixed grid}
Fix $i$, $h_0\in\mathcal H_t$, and one of the two inputs. Let
\[
 \theta:=\frac{t_i}{h_0},\qquad n:=\lceil\Gamma^{19}\theta^{-2}\rceil,
 \quad \text{ and } \quad \delta:=\frac{\theta}{128\Gamma^8L^8}.
\]
Starting with empty lists at the largest length, we consider the
atoms $J$ in decreasing order of length. Each atom first inherits
the list of its parent. For the current list $\lambda$ at $J$,
we test \eqref{eq:small-test} under \eqref{eq:envelope}--\eqref{eq:testgap}
with $\mathcal W:=W_{w_i}(\lambda)$ for any $K\in\mathcal K_0$
such that $D^*(K)=J$. Only the initial set $O_0$ is used here.

Whenever \eqref{eq:small-test} fails, we append the entire list
$\kappa$ of a test witnessing the failure. By \eqref{eq:testwords},
\eqref{eq:testgap}, and $0\in W_{w_i}(\lambda)$, this list is
nonempty. We count this operation as one selection and repeat
the test at $J$ with the enlarged list. We stop at $J$ if all the
tests pass or if the number of selections on the path down to
$J$, including those at $J$, reaches $n$. In the latter case we
mark $J$ and make no further selections in its subtree. Since
$\mathcal K_0$ is finite, the procedure terminates.

For a selection $a$ at $J_a$, its predecessors are the earlier
selections along its path, including those at $J_a$. We claim that
there is a function $v_a$ supported in $J_a$, with
$\|v_a\|_\infty\le1$, such that, for $s=|J_a|/(64\Gamma^8)$,
\begin{equation}\label{eq:test}
 \operatorname{Re}\int_{\R} f_*v_a
 \ge\frac{\theta X_*s}{2L^8}=\delta X_*|J_a|
\end{equation}
and, for any $2k-1$ predecessors $a_\nu$ with repetitions allowed,
\begin{equation}\label{eq:selection-linear}
 \left|\int_{\R} v_a^\#\prod_{\nu=1}^{2k-1}v_{a_\nu}^\#\right|
 \lesssim_{N,\eps} n^{1-2k}|J_a|.
\end{equation}
Here each superscript $\#$ indicates that the corresponding factor
may be replaced by its complex conjugate independently of the others.

Indeed, let $z_a$ be the test $z$ giving rise to $a$, multiplied by
a constant of modulus $L^{-8}$ so that $\int_{\R}f_*z_a>0$, and
let $v_a:=z_a\1_{J_a}$. By \eqref{eq:envelope}, $\|z_a\|_\infty\le1$.
Moreover, since $L\le\Gamma^{1/10}$ and $|y-c_K|\ge8\Gamma^8s$
for $y\notin J_a$, from \eqref{eq:density} and \eqref{eq:envelope}
we obtain, by summing over annuli centered at $c_K$,
\[
 \int_{J_a^c}|z_a|\left(1+\frac{|f_*|}{X_*}\right)
 \lesssim_\eps s\Gamma^{-8(N_*-1)}.
\]
Since $\theta\ge Z\ge\Gamma^{-1/\eps}$ and
$n\le2\Gamma^{19+2/\eps}$, the choice of $N_*$ ensures that
the right-hand side is at most $s\theta/(2L^8)$ and $sn^{1-2k}$
for sufficiently small $Y$. This proves \eqref{eq:test}.

To show \eqref{eq:selection-linear}, we replace each factor $v$
by the corresponding $z$ before truncation. The product is unchanged
on $J_a$ since $J_a\subseteq J_{a_\nu}$, and its absolute value
off $J_a$ is at most $|z_a|$. It remains to show that the integral
of the product before truncation vanishes. Each predecessor has
scale at least $s$, and its list occurs in the list $\lambda$
just before selection $a$. By \eqref{eq:testwords}, the Fourier
support of the product of the predecessor factors is contained in
\[
 W_{w_i}(\lambda)+[-2kL^5/s,2kL^5/s].
\]
Indeed, the coefficient of any entry has modulus at most
$(2k-1)2D_t\le w_i$, even when a predecessor occurs several times.
By \eqref{eq:testgap} and $L\ge4k$, this symmetric set is disjoint
from the Fourier support of $z_a^\#$. This proves the desired
cancellation and hence \eqref{eq:selection-linear}.

\proofstep{2}{Counting the selections}
Let $T:=\sum_a|J_a|$, where each atom is counted as many times as
it is selected. The depth of $a$ is one plus the number of its
predecessors. For any $j\in\{1,\ldots,n\}$, let $V_j$ be the sum
of the $v_a$ of depth $j$. The corresponding atoms at a fixed
depth are pairwise disjoint. Moreover, on an atom $J_a$ of depth
$j$, the sum $\sum_{l<j}V_l$ is precisely the sum of the tests of
the predecessors of $a$.

We now apply Lemma~\ref{lem:power} with $p=2k$. For each $a$,
the expansion of the linear term involves at most $2kn^{2k-1}$
products as in \eqref{eq:selection-linear}, counted with multiplicity.
Thus, we may take $E=C_{N,\eps}T$ in that lemma. By disjointness
at each depth and H\"older's inequality, we have
\[
 \sum_{j=1}^n\|V_j\|_{2k}^2
 \le n^{1-1/k}\left(\sum_{j=1}^n\|V_j\|_{2k}^{2k}\right)^{1/k}
 \le n^{1-1/k}T^{1/k}.
\]
It follows that
\begin{equation}\label{eq:mom}
 \bigg\|\sum_{j=1}^n V_j \bigg\|_{2k}^{2k}
 \lesssim_{N,\eps} n^{k-1}T.
\end{equation}
From \eqref{eq:test}, H\"older's inequality, and \eqref{eq:mom},
we deduce that
\[
 \delta X_*T\le\operatorname{Re}\int_{\R}f_*\sum_{j=1}^n V_j
 \lesssim_{N,\eps}X_*^{1-1/(2k)}(n^{k-1}T)^{1/(2k)}.
\]
Each marked atom is contained in $n$ selection intervals counted
with multiplicity, and the marked atoms are disjoint. Consequently,
\begin{equation}\label{eq:selection-length}
 \sum_{J\ \mathrm{marked}}|J|\le\frac{T}{n}
 \lesssim_{N,\eps}\left[\frac{1}{X_*(\delta\sqrt n)^{2k}}\right]^{1/(2k-1)}
 \lesssim_\eps\Gamma^{-1/2},
\end{equation}
where the last inequality follows from
$\delta\sqrt n\ge\Gamma^{7/10}/128$, $X_*^{-1}\le\Gamma^{1/\eps}$,
and $k\ge4/\eps$.

\proofstep{3}{Combining the three grids}
Fix $i$. For any atom $D$ in any of the grids, we collect all the
entries selected at atoms $J_a$ of the same length as $D$ and
meeting $D$. Here we consider the selections in all three grids,
for both inputs and any $h_0\in\mathcal H_t$. Let $m_i(D)$ denote
the number of these entries counted with multiplicity. Each $J_a$
meets at most two atoms of the same length in each grid, and each
selection adds at most $2Lh_0^{-2}$ entries. By \eqref{eq:selection-length},
we therefore obtain
\begin{equation}\label{eq:nxevents}
 \sum_D |D|m_i(D)
 \lesssim_{N,\eps}\Gamma^{-1/2}\sum_{h_0\in\mathcal H_t} Lh_0^{-2}
                  \Gamma^{19}(h_0/t_i)^2
 \lesssim_{N,\eps}\Gamma^{19}t_i^{-2},
\end{equation}
where we used $L\le\Gamma^{1/10}$ and
$\#\mathcal H_t\lesssim_\eps B\le\Gamma^{1/10}$ in the last inequality.

We construct $\gamma_D^i$ by appending these $m_i(D)$ entries,
in a fixed order, to the list inherited from the parent of $D$,
starting with empty lists above the coarsest atoms. If the length
of the resulting list would exceed $\lceil\Gamma^{20}t_i^{-2}\rceil$, we mark $D$
and keep the inherited list unchanged on $D$ and all its descendants.
This proves \textup{(i)}. For each grid and each $i$, the atoms
marked in this step are disjoint. On their union, the sum
$\sum_D m_i(D)\1_D$ exceeds $\lceil\Gamma^{20}t_i^{-2}\rceil$.
By integration and \eqref{eq:nxevents}, the measure of this union
is at most $C_{N,\eps}\Gamma^{-1}$.

Let $O$ be the union of $O_0$ and the open concentric quadruples
of all atoms marked in Steps~1 and~3. By \eqref{eq:selection-length}
and the bound for $\#\mathcal H_t$, we find that
$|O|\le1/8+C_{N,\eps}\Gamma^{-2/5}\le1/4$ for sufficiently small $Y$.

Finally, if $I$ is good, no marked atom of length at least
$l_{|I|}$ can contain $c_I$, since otherwise
$\dist(c_I,O^c)>2|I|$. For any $K$ as in \textup{(ii)},
$D^*(K)$ contains $c_I$. Hence all the tests at $D^*(K)$ passed.
Each atom on the path to $D^*(K)$ meets the atom of the same length
on the path to $D^*(I)$ at $c_I$. By our construction, all the
entries used in the tests at $D^*(K)$ occur at distinct positions
in $\gamma^i_{D^*(I)}$. Inserting zero coefficients at the remaining
positions preserves every word used in these tests. Thus,
\eqref{eq:testgap} implies the required separation at $D^*(K)$,
which proves \eqref{eq:small-test} and completes the proof.
\end{proof}

\section{Separation of the selected frequencies}\label{sec:stable}

The lists in Lemma~\ref{lem:select} need not have separated
frequencies. In order to use the group representation in
Section~\ref{sec:near}, we shall divide the scales into blocks
and slightly perturb the frequencies on each block. We require
that any two words of a prescribed bound either coincide or are
well separated on the whole block. We shall also estimate the
overlap of the intervals at the scales excluded in this procedure.

\subsection{Two facts about finite sets of frequencies}

Let $G$ be a compact torus equipped with its Haar probability
measure. We also use the notation $W_b(\kappa)$ in \eqref{eq:words}
when $\kappa$ is a list of characters of $G$, with the character
group written additively. The following lemma gives a Fourier
cutoff on $W_c(\kappa)$ whose $L^1(G)$ norm is independent of
the number of characters.

\begin{lemma}\label{lem:wordcut}
Let $M$ be a nonnegative integer, $\kappa$ a list of at most
$M$ characters of $G$, and $c$ a positive integer. Let
$J:=100c(M+1)^2$. Then there exist real even trigonometric
polynomials $P$ and $P_+$ on $G$, both with Fourier support in
$W_{2cJ}(\kappa)$, such that
\[
 |P|\le P_+,\qquad \int_G P_+\le2,\qquad
 0\le\widehat P\le1, \quad \text{ and } \quad 
 \widehat P|_{W_c(\kappa)}=1.
\]
\end{lemma}
\begin{proof}
For any $j\in\{0,\ldots,J\}$, let $\Omega_j:=W_{jc}(\kappa)$.
By the choice of $J$, we have $|\Omega_J|\le(2cJ+1)^M<2^J$.
Since $|\Omega_0|=1$, there exists $j\in\{0,\ldots,J-1\}$ such
that $|\Omega_{j+1}|\le2|\Omega_j|$. Denote by $D_E$ the sum of
the characters in a finite set $E$ and let
\[
 P:=\frac{D_{\Omega_{j+1}}\overline{D_{\Omega_j}}}{|\Omega_j|}
 \quad \text{ and } \quad 
 P_+:=\frac{|D_{\Omega_{j+1}}|^2+|D_{\Omega_j}|^2}{2|\Omega_j|}.
\]
By the symmetry of the sets $\Omega_j$ and $\Omega_{j+1}$, both
polynomials are real and even, with the required Fourier support.
Moreover, $|P|\le P_+$ and, by orthogonality,
$\int_G P_+\le3/2$. For any character $\omega$, we have
\[
 \widehat P(\omega)
 =\frac{|\{\nu\in\Omega_j:\nu+\omega\in\Omega_{j+1}\}|}{|\Omega_j|}.
\]
Since $\Omega_j+W_c(\kappa)\subseteq\Omega_{j+1}$, this proves the lemma.
\end{proof}

Let us next give the perturbation argument. The monotonicity of the
exceptional set in the following lemma allows us to count the
exceptional scales on a path by considering only the last list
on that path.

\begin{lemma}\label{lem:stable}
Let $M$ and $H$ be positive integers and $B\ge2$. For any
$\lambda\in\R^d$ with $0\le d\le M$, there exists a set
$\mathcal E(\lambda)\subseteq 2^\Z$ such that
\begin{equation}\label{eq:count-uniform}
 \#\mathcal E(\lambda)\lesssim M\log^2(2MHB),
\end{equation}
where the implicit positive constant is absolute. For fixed $M$,
$H$, and $B$, the set $\mathcal E(\lambda)$ can only increase when
coordinates, possibly repeated, are inserted in $\lambda$.

For any finite block $[a,b]$ of consecutive dyadic scales outside
$\mathcal E(\lambda)$, there exists $\lambda'\in\R^d$ such that,
for any $v\in\Z^d$ with $\|v\|_\infty\le H$,
\begin{equation}\label{eq:nxsep}
 |v\cdot(\lambda-\lambda')|\le B^{-10}/b
 \quad \text{ and } \quad 
 v\cdot\lambda'=0\quad\text{or}\quad |v\cdot\lambda'|\ge B^{10}/a.
\end{equation}
\end{lemma}
\begin{proof}
Let $H_0:=1+MH$ and $K:=(100MHB)^{20}$. We define
$\mathcal E(\lambda)$ to be the set of those $s\in2^\Z$ for
which there exists $v\in\Z^d$ with $\|v\|_\infty\le H_0$ and $K^{-1}\le s|v\cdot\lambda|\le K$.
The asserted monotonicity follows by inserting zeros in $v$ at
the new coordinates. The case $d=0$ is immediate. In what follows,
we assume that $d\ge1$.

To prove \eqref{eq:count-uniform}, choose a maximal subset $0<u_1<\cdots<u_n$ of the positive
elements of $W_{H_0}(\lambda)$ such that $u_{j+1}\ge4u_j$.
If $n=0$, then $\mathcal E(\lambda)=\emptyset$. Otherwise, by
maximality, the modulus of any nonzero element of
$W_{H_0}(\lambda)$ lies between $u_j/4$ and $4u_j$ for some $j$.
Since each $u_j$ exceeds the sum of its predecessors, the $2^n$
subset sums are distinct. Each of them belongs to
$W_{nH_0}(\lambda)$. Thus,
\[
 2^n\le(2nH_0+1)^d 
 \quad \text{ and } \quad 
 n\lesssim d\log(2dH_0).
\]
Indeed, if $x:=n/d\ge4$, then $x\le\log_2(3dH_0)+\log_2 x$
and $\log_2 x\le x/2$. For any $s\in\mathcal E(\lambda)$, there
exists $j$ such that $(4K)^{-1}\le su_j\le4K$. For each fixed
$j$, this allows at most a constant multiple of $1+\log K$ dyadic
scales. Hence
\[
 \#\mathcal E(\lambda)
 \lesssim d\log(2dH_0)(1+\log K)
 \lesssim M\log^2(2MHB).
\]

To show \eqref{eq:nxsep}, fix a block $[a,b]$ as in the lemma. Since $s|v\cdot\lambda|$
changes by a factor of two between consecutive scales and avoids
$[K^{-1},K]$, for any $v\in\Z^d$ with $\|v\|_\infty\le H_0$ we have
\[
 |v\cdot\lambda|<(Kb)^{-1}
 \quad\text{or}\quad
 |v\cdot\lambda|>K/a.
\]
Let $V$ be the span of those $v\in\Z^d$ with $\|v\|_\infty\le H$
satisfying the first inequality. We take $\lambda'$ to be the
orthogonal projection of $\lambda$ onto $V^\perp$. Thus, every
such $v$ satisfies $v\cdot\lambda'=0$.

To estimate the size of the perturbation, choose a basis
$v_1,\ldots,v_l$ of $V$ from the vectors defining it. We claim
that $\|\lambda-\lambda'\|_2<(M+2)/(Kb)$. Otherwise, since
$(\lambda-\lambda')\cdot\lambda=\|\lambda-\lambda'\|_2^2$, there
is a multiple $u$ of $\lambda-\lambda'$ such that
$\|u\|_2\le1$ and $u\cdot\lambda=(M+2)/(Kb)$. Write
$u=\sum_{r=1}^l\alpha_rv_r$ and let
$w:=\sum_{r=1}^l\lfloor\alpha_r\rfloor v_r$. Since
$0\le\alpha_r-\lfloor\alpha_r\rfloor<1$ and $l\le M$, we obtain
\[
 \|w\|_\infty\le1+MH=H_0 
 \quad \text{ and } \quad
 |(w-u)\cdot\lambda|\le\frac{M}{Kb}.
\]
It follows that $2/(Kb)\le w\cdot\lambda\le(2M+2)/(Kb)<K/a$,
contradicting the two alternatives for $w$. This explains why
we used the larger bound $H_0$ in defining $\mathcal E(\lambda)$.

For any $v\in\Z^d$ with $\|v\|_\infty\le H$, by the claim and
the Cauchy--Schwarz inequality, we have
\[
 |v\cdot(\lambda-\lambda')|
 \le\frac{H\sqrt M(M+2)}{Kb}\le\frac{B^{-10}}{b}.
\]
If $v$ satisfies the second alternative, then
$|v\cdot\lambda'|\ge K/a-B^{-10}/b\ge B^{10}/a$.
This completes the proof of \eqref{eq:nxsep}.
\end{proof}

\subsection{The exceptional intervals and the components}\label{sec:tiers}

We now return to the proof of Proposition~\ref{prop:nx}. Let
$p:=2\lceil(10\eps)^{-1}\rceil$, so that $2p<q$ and $1/p\le5\eps$.
Let $\mathcal D$ consist of the good intervals $I\in\mathcal C$
with $\min\{d_f(I),d_g(I)\}>Z^2$. The remaining good intervals
will be treated in Lemma~\ref{lem:rem}.

\paragraph*{The trees and their exceptional atoms.}
In each of the three grids, we take the maximal elements of
$\{D^*(I):I\in\mathcal D\}$ in that grid as roots. Below each
root we keep the complete tree of atoms down to the smallest
length in Section~\ref{sec:select}. Let $U_0$ be the union of the
roots in a fixed grid. Each root $D^*(I)$ has length
$64\Gamma^8|I|$ and, by \eqref{eq:witness}, satisfies
$\inf_{D^*(I)}\mathcal M f\gtrsim\Gamma^{-8}d_f(I)>\Gamma^{-8}Z^2$.
By the weak type $(1,1)$ estimate for $\mathcal M$ and
$\|f\|_1\le X\le1$, we obtain
\begin{equation}\label{eq:rootlength}
 |U_0|\lesssim \Gamma^8 Z^{-2}.
\end{equation}

For any atom $D$ of length $l_s$, the number $s$ is called its scale parameter.
For each $i\in\{1,\ldots,N\}$, let $\lambda_D^i$ be the concatenation
of the lists $\gamma_D^1,\ldots,\gamma_D^i$ in Lemma~\ref{lem:select}.
We also record the length of each of these lists. Let $D_0:=0$ and
\[
 M_i:=\sum_{j=1}^i\lceil\Gamma^{20}t_j^{-2}\rceil,\qquad
 c_i:=w_i+100D_{i-1},\qquad
 D_i:=c_i[100c_i(M_i+1)^2+1].
\]
Here $M_i$ bounds the length of $\lambda_D^i$ and $D_i$ determines
the Fourier support of the cutoff at level $i$. The term $100D_{i-1}$
in $c_i$ will allow us to compare these cutoffs at different levels.

For a level $j$, we use the exceptional set of Lemma~\ref{lem:stable}
with $(M,H,B)=(M_j,10pD_j,\Gamma^{20})$. An atom $D$ of parameter $s$
is said to be exceptional at level $i$ if $s\in\mathcal E(\lambda_D^j)$
for some $j\le i$, with the parameters of level $j$. Let
\[
 \mathcal X:=\{I\in\mathcal D:D^*(I)\text{ is exceptional at level }N\}.
\]
Thus, if $I\in\mathcal D\setminus\mathcal X$, then $D^*(I)$ is
nonexceptional at every level.

\paragraph*{The components and their overlap.}
At level $i$, we join two nonexceptional atoms in the same tree
if they are parent and child and their lists $\lambda_D^i$ agree,
including the recorded lengths. We denote each connected component
by $C$ and its largest atom by $T_C$.

To estimate the overlap of the $T_C$, consider a path in one of the
trees. For any fixed $j\le i$, the list $\lambda_D^j$ at any atom
on the path can be embedded in the list at the last atom by inserting
coordinates. By the monotonicity in Lemma~\ref{lem:stable}, we need
only count the exceptional scales for this last list. By induction
on $j$, we have $\log(2M_jD_j)\lesssim_{N,\eps}\log(2\Gamma)$.
Thus, by \eqref{eq:count-uniform}, the number of exceptional atoms
at level $i$ on the path is at most
$C_{N,\eps}\Gamma\sum_{j=1}^i M_j$. A new component starts only
at the root, immediately after an exceptional atom, or when at
least one new entry is added. The last possibility occurs at most
$M_i$ times. Since $M_i\lesssim_N\Gamma^{20}t_i^{-2}$, for
sufficiently small $Y$ the overlap of the exceptional atoms and
that of the tops $T_C$ are each at most
\begin{equation}\label{eq:nxdepth}
 M_*:=\lceil\Gamma^{23}t_i^{-2}\rceil.
\end{equation}
Indeed, the atoms in a fixed grid containing a given point lie on
one path. Moreover, the intervals assigned to any one atom are
disjoint and contained in that atom. Taking $i=N$ in
\eqref{eq:nxdepth} and summing over the three grids, we conclude that
\[
 \bigg\|\sum_{I\in\mathcal X}\1_I \bigg\|_{L^{\infty}(\R)}
 \le3\lceil\Gamma^{23}Y^{-1}\rceil\le Z^{-1},
\]
where the last inequality follows from $Y^{-1}\le Z^{-1/2}$,
$\Gamma\le 2^{10^N}Z^{-10^N\eps}$, and $25\cdot10^N\eps<1/2$.
This proves \eqref{eq:nxoverlap}.

\paragraph*{The frequencies on a component.}
We first construct the complete trees and their components as above.
We then write $I\in C$ if $I\in\mathcal D\setminus\mathcal X$ and
$D^*(I)$ belongs to $C$. In the sums below we consider only
components with at least one such interval $I$. Within each of
these components we retain even the atoms to which no such interval
is assigned. This convention will be used in
Section~\ref{sec:nonexc}.

Fix a component $C$ at level $i$ and let $a$ and $b$ be the smallest
and largest lengths of the intervals $I\in C$, respectively.
The path from an atom of parameter $a$ corresponding to such an $I$
to $T_C$ contains every dyadic parameter in $[a,b]$. All its atoms
are nonexceptional and have the same list $\lambda:=\lambda_D^i$.
By \eqref{eq:nxsep}, we obtain a corrected list $\lambda'$ such that
\[
 |v\cdot(\lambda-\lambda')|\le\Gamma^{-200}/b 
 \quad \text{ and } \quad 
 v\cdot\lambda'=0\quad\text{or}\quad |v\cdot\lambda'|\ge\Gamma^{200}/a
\]
for any $v\in\Z^d$ with $\|v\|_\infty\le10pD_i$, where $d$ is
the length of $\lambda$.

Let $\rho(y):=y\lambda'\bmod\Z^d$ and $G:=\overline{\rho(\R)}$.
Then $G$ is a compact torus, possibly trivial. For any
$\omega=v\cdot\lambda'$, the character $\chi_\omega(z):=e(v\cdot z)$
on $G$ is independent of the choice of $v$, since its restriction
to the dense subgroup $\rho(\R)$ is given by
$\chi_\omega(\rho(y))=e(\omega y)$. Thus, we may identify the
characters generated by the coordinate characters with the
corresponding real frequencies. Applying Lemma~\ref{lem:wordcut}
to the coordinate characters with $M=M_i$ and $c=c_i$, we obtain
polynomials $P$ and $P_+$ with spectra in $W_{2D_i}(\lambda')$,
and $c_\omega:=\widehat P(\omega)=1$ for any
$\omega\in W_{c_i}(\lambda')$.

\paragraph*{Comparison of the polynomials.}
For any $j<i$, a level-$i$ component lies in a unique level-$j$
component. Indeed, the definition of an exceptional atom is
cumulative in the level, and equality of the recorded lists at
level $i$ implies equality at level $j$. Using subscripts for the
corresponding levels, we therefore have $a_j\le a_i\le b_i\le b_j$.
We denote the two corrected lists by $\lambda^{j\prime}$ and
$\lambda^{i\prime}$, respectively, and use the subscripts $j$ and
$i$ for the corresponding groups and polynomials.

Let $\mu$ be the sublist of $\lambda^{i\prime}$ in the positions
corresponding to $\lambda^j$. We need to realize the Fourier
coefficients of $P_j$ on $G_i$. For any $v\in\Z^{\#\mu}$ with
$\|v\|_\infty\le10D_j$, inserting zeros in the remaining positions
and applying \eqref{eq:nxsep} at both levels, we obtain
\begin{equation}\label{eq:word-error}
 |v\cdot\mu-v\cdot\lambda^{j\prime}|
 \le B_1^{-200}(b_i^{-1}+b_j^{-1})\le 2B_1^{-200}/b_i,
\end{equation}
where we used $c_i\ge100D_j$ and $B_1=\Gamma$.
If $\|v\|_\infty,\|v'\|_\infty\le2D_j$, then
$\|v-v'\|_\infty\le4D_j$. If exactly one of the two evaluations
of $v-v'$ at $\mu$ and $\lambda^{j\prime}$ were zero, then
\eqref{eq:word-error} and \eqref{eq:nxsep} would imply
\[
 \frac{B_1^{200}}{a_i}
 \le |(v-v')\cdot(\mu-\lambda^{j\prime})|
 \le\frac{2B_1^{-200}}{b_i},
\]
a contradiction. Thus, the correspondence
$v\cdot\lambda^{j\prime}\mapsto v\cdot\mu$ is a well-defined
bijection between the two sets of words of bound $2D_j$.

In the construction of $P_j$ in Lemma~\ref{lem:wordcut}, each
word in the two sets $\Omega_l$ and $\Omega_{l+1}$ has bound
at most $D_j$. Its difference with any other such word has bound
at most $2D_j$.
Thus, the correspondence preserves both the cardinalities of
these sets and the number of representations of each word as a
difference. Using their images on $G_i$ in the same product
formula, with the same index $l$, we obtain a polynomial $P_{ji}$
on $G_i$ satisfying
\begin{equation}\label{eq:transport}
 \|P_{ji}\|_{L^1(\R)} \le 2
 \quad \text{ and } \quad 
 \widehat P_{ji}(v\cdot\mu)=
 \widehat P_j(v\cdot\lambda^{j\prime})
 \quad(\|v\|_{L^{\infty}(\R)}\le2D_j).
\end{equation}
Here the norm estimate follows from character orthogonality on
$G_i$. Moreover, $\supp\widehat P_{ji}\subseteq W_{c_i}(\lambda^{i\prime})$
since $2D_j\le c_i$. In particular, \eqref{eq:transport} uses only
the relations among finitely many characters and requires no
homomorphism between the two tori.

\section{Estimating the part near the selected frequencies}\label{sec:near}

In this section, we give a representation of the part of
\eqref{eq:pieces} near the frequencies selected in Section~\ref{sec:select}.
The point is to sum over the common frequency shifts of the two
inputs before estimating the associated trilinear form. To this end,
we first consider a single component at the last level. We then
show how to take account of all the preceding levels by convolution
on the group associated with the given component.

\subsection{The multipliers on each block}

Let $C$ be a component at level $N$, $I\in C$, and $s:=|I|$.
In this subsection and the next, we write $c:=c_N$ and $B:=B_N$.
Let $[a,b]$, $\lambda'$, $G$, $\rho$, $P$, and $P_+$ be as in
Subsection~\ref{sec:tiers} for this component. In particular, we
may use $B^{-10}/b$ and $B^{10}/a$ as the upper bound for the
error and the lower bound for the separation in \eqref{eq:nxsep},
respectively.

By Fourier inversion, $\Lambda_I(f,g,h)$ is the integral over
$\R^3$ of
\begin{equation}\label{eq:triple}
 \widehat f(\xi)\widehat g(\eta)\widehat h(\zeta)
 \widehat\psi_I(-\xi-\eta-\zeta)m_0[s(\xi-\eta)].
\end{equation}
Here and below, $\xi$, $\eta$, and $\zeta$ are the three independent
variables of integration. To justify this representation, we first
take Schwartz functions. Integrating the absolute value of
\eqref{eq:triple} in $\zeta$ and then making the change of variables
$d=\xi-\eta$, we obtain the bound
\[
 \|\widehat h\|_{L^{\infty}(\R)} \|\widehat\psi\|_{L^1(\R)}
 \int_\R |m_0(sd)|\int_\R
       |\widehat f(\xi)\widehat g(\xi-d)|\,d\xi\,dd
 \lesssim s^{-1}\|f\|_{L^2(\R)} \|g\|_{L^2(\R)} \|h\|_{L^1(\R)}
\]
by the Cauchy--Schwarz inequality and the Plancherel theorem.
Since the inner integral in \eqref{eq:pieces} is bounded in
modulus by $s^{-1}\|K\|_{L^{\infty}(\R)}\|f\|_{L^2(\R)} \|g\|_{L^2(\R)}$, the representation
follows by density in $L^2(\R)\times L^2(\R)\times L^1(\R)$.

Observe that the translation
$(\xi,\eta,\zeta)\mapsto(\xi+\omega,\eta+\omega,\zeta-2\omega)$
leaves the last two factors of \eqref{eq:triple} unchanged.
Accordingly, we localize the three variables at $\omega$, $\omega$,
and $-2\omega$, respectively. Let $\sigma$ be an even smooth
function taking values in $[0,1]$, equal to one on $[-12,12]$ and
vanishing outside $[-20,20]$. With $c_\omega:=\widehat P(\omega)$,
let
\begin{equation}
 Q_s(\xi,\eta,\zeta)
  :=\sum_{\omega} c_\omega^2 c_{-\omega}
   \sigma\left(s[\xi-\omega]/B\right)
   \sigma\left(s[\eta-\omega]/B\right)
   \sigma\left(s[\zeta+2\omega]/B\right),
 \label{eq:q}
\end{equation}
where the sum is taken over $\supp\widehat P$. By \eqref{eq:nxsep},
at most one summand is nonzero at any given point. Thus, all the
derivatives of $Q_s$ in the variables $(s\xi,s\eta,s\zeta)$ are bounded
independently of the number of frequencies.

We claim that, on the support of
$\widehat\psi_I(-\xi-\eta-\zeta)m_0[s(\xi-\eta)]$,
\[
 \dist\left[\xi,W_c(\lambda')\right]\le 5B/s
 \quad\Longrightarrow\quad Q_s(\xi,\eta,\zeta)=1.
\]
Indeed, let $\omega\in W_c(\lambda')$ be such that $s|\xi-\omega|\le5B$.
By the support conditions on $m_0$ and $\widehat\psi$, we have
\[
 s|\eta-\omega|\le 5B+4\cdot10^4 
 \quad \text{ and } \quad 
 s|\zeta+2\omega|\le 10B+4\cdot10^4+1/100 .
\]
Since $B\ge10^6$, these two upper bounds are at most $12B$.
Furthermore, $c_\omega=c_{-\omega}=1$ by Lemma~\ref{lem:wordcut}.
This proves the claim. Let $\Lambda_I^{\mathrm{near}}$ denote
the integral of the product of \eqref{eq:triple} and $Q_s$.
We will use this term at level $N$ in Subsection~\ref{sec:decomp}.

\subsection{The compact group identity}\label{lem:near}

We now express $\Lambda_I^{\mathrm{near}}$ as an integral over
$\R\times G^2$. Throughout this section, integration on $G$ is
with respect to Haar probability measure. Let $\phi\in\mathcal S(\R)$
satisfy $\widehat\phi=1$ on $[-200,200]$ and
$\supp\widehat\phi\subseteq[-400,400]$. For $r:=a/B$, let
$\phi_r(x):=r^{-1}\phi(x/r)$. For any $(x,z)\in\R\times G$, let
\begin{align*}
 U(x,z)&:=\int_\R f(y)\phi_r(x-y)P(z-\rho(y))\,dy,\\
 V(x,z)&:=\int_\R g(y)\phi_r(x-y)P(z-\rho(y))\,dy,\\
 W(x,z)&:=\int_\R h(y)\phi_r(x-y)P(z-2\rho(y))\,dy.
\end{align*}
We first show that
\[
 \|U\|_{L^\infty(\R\times G)}+\|V\|_{L^\infty(\R\times G)}
             +\|W\|_{L^\infty(\R\times G)}\lesssim 1,
\]
where the implicit positive constant is independent of $G$ and $P$.
For this purpose, let $p_0\in L^1(\R)$ be a nonnegative majorant
of $|\phi|$ with $\supp\widehat p_0\subseteq[-1,1]$. Such a
majorant is obtained by multiplying a sufficiently large constant by
$w(x)+w(x-1/2)$, where $w(x):=[\sin(\pi x)/(\pi x)]^2$.
Indeed, this sum is bounded from below by a positive
multiple of $(1+|x|)^{-2}$. For $p_{0,r}(x):=r^{-1}p_0(x/r)$
and $d\in\{1,2\}$, we have
\begin{align*}
 \int p_{0,r}(x-y)P_+(z-d\rho(y))\,dy
 &=\sum_\omega\widehat{P_+}(\omega)\chi_\omega(z)
     e(-d\omega x)\widehat p_0(-rd\omega)\\
 &=\widehat{P_+}(0)\widehat p_0(0)\lesssim 1,
\end{align*}
where the last equality follows from $r|d\omega|\ge B^9$ for
any nonzero $\omega\in\supp\widehat{P_+}$. By $|P|\le P_+$ and
$|f|,|g|,|h|\le1$, this proves the desired estimate.

Let $\chi$ be a smooth function supported in $[-1,1]$ and equal
to one on $[-1/100,1/100]$. For any $(u_1,u_2,u_3)\in\R^3$, let
\[
 b_B(u_1,u_2,u_3):=m_0(u_1-u_2)\chi(u_1+u_2+u_3)
     \prod_{i=1}^3\sigma(u_i/B).
\]
Denote by $\mathcal T_s(U,V,W)(x;z,z')$ the trilinear Fourier
multiplier with symbol $b_B(s\xi,s\eta,s\zeta)$ acting in the
variable $x$ on $U(\cdot,z)$, $V(\cdot,z')$, and $W(\cdot,z+z')$,
with phase $e[x(\xi+\eta+\zeta)]$. We claim that
\begin{equation}\label{eq:lift}
 \Lambda_I^{\mathrm{near}}
 =\int_{\R}\psi_I(x)\int_{G^2}
       \mathcal T_s(U,V,W)(x;z,z')\,dz\,dz'\,dx.
\end{equation}
Indeed, expanding $P$ and taking the Fourier transform in $x$,
we obtain
\[
 \widehat U(\xi,z)=\widehat\phi(r\xi)\sum_\omega
       c_\omega\chi_\omega(z)\widehat f(\xi+\omega).
\]
The corresponding formulas for $V$ and $W$ have the factors
$\widehat g(\eta+\omega)$ and $\widehat h(\zeta+2\omega)$,
respectively. Since $a\le s$, on the support of
$b_B(s\xi,s\eta,s\zeta)$ we have
$r\max\{|\xi|,|\eta|,|\zeta|\}\le20a/s\le20$.
Thus, all three factors involving $\widehat\phi$ are equal to one.

By the finiteness of the sums, the compact support of $b_B$,
and the integrability of $f$, $g$, $h$, and $\psi_I$, we may apply
Fubini's theorem and first integrate the characters on $G^2$.
By orthogonality, we have
\[
 \int_{G^2}\chi_{\omega_1}(z)\chi_{\omega_2}(z')
              \chi_{\omega_3}(z+z')\,dz\,dz'
    =\1_{\{\omega_1+\omega_3=0,\ \omega_2+\omega_3=0\}} .
\]
Consequently, only the triples $(\omega,\omega,-\omega)$ contribute
to the integral, each with coefficient $c_\omega^2c_{-\omega}$.
Making the change of variables
\[
 (\xi',\eta',\zeta')=(\xi+\omega,\eta+\omega,\zeta-2\omega),
\]
we find that $\xi-\eta=\xi'-\eta'$ and
$\xi+\eta+\zeta=\xi'+\eta'+\zeta'$. The integration in $x$
then yields $\widehat\psi_I(-\xi'-\eta'-\zeta')$, on whose
support $\chi[s(\xi'+\eta'+\zeta')]=1$. The remaining three
cutoffs are precisely those in \eqref{eq:q}, which proves
\eqref{eq:lift}.

\subsection{The decomposition at each level}\label{sec:decomp}

We return to the notation of \eqref{eq:parameters}. Fix any
$I\in\mathcal D\setminus\mathcal X$ and let $s:=|I|$.
For each $i\in\{1,\ldots,N\}$, we use the data of the unique
level-$i$ component containing $I$. To keep the multipliers
arising from earlier levels separate in the two inputs, for
$i<N$ we let
\[
 q_{i,s}(\xi):=\sum_\omega c_{i,\omega}^3
             \sigma(s[\xi-\omega]/B_i) 
             \quad \text{ and } \quad
 Q_s^i:=q_{i,s}(\xi)+q_{i,s}(\eta)-q_{i,s}(\xi)q_{i,s}(\eta),
\]
where $c_{i,\omega}:=\widehat P_i(\omega)$ and the sum is taken
over $\supp\widehat P_i$. At level $N$, let $Q_s^N$ be the
multiplier in \eqref{eq:q} corresponding to the last list. Let
\[
 \mathcal R_{0,s}:=1 \quad \text{ and } \quad
 \mathcal R_{i,s}:=\prod_{j\le i}
       (1-q_{j,s}(\xi))(1-q_{j,s}(\eta))\quad(1\le i<N).
\]
Denote by $\Lambda_I[D]$ the integral of \eqref{eq:triple}
multiplied by $D$. Since $\mathcal R_{i-1,s}Q_s^i
=\mathcal R_{i-1,s}-\mathcal R_{i,s}$ for $i<N$, we have
\begin{equation}\label{eq:sumidentity}
 1=\sum_{i=1}^N \mathcal R_{i-1,s}Q_s^i+
                     \mathcal R_{N-1,s}(1-Q_s^N).
\end{equation}
In Section~\ref{sec:rest}, we estimate the contribution of the
last summand over all $I\in\mathcal D\setminus\mathcal X$. To
treat the first $N$ summands in Section~\ref{sec:nonexc}, we
next give the analogue of \eqref{eq:lift} for
$\Lambda_I[\mathcal R_{i-1,s}Q_s^i]$.

\paragraph*{The cutoffs at level $i$.}
Suppose first that $i<N$. If a term in $q_{i,s}(\xi)$ and a term
in $q_{i,s}(\eta)$ are both nonzero on the support of
\eqref{eq:triple}, they must have the same center. Indeed, the
distance between their centers is at most $(40B_i+4\cdot10^4)/s$,
which is smaller than the separation in \eqref{eq:nxsep}.
Moreover, if $s|\xi-\omega|\le20B_i$, then
\[
 s|\eta-\omega|\le20B_i+4\cdot10^4 
 \quad \text{ and } \quad
 s|\zeta+2\omega|\le40B_i+4\cdot10^4+1/100.
\]
Both upper bounds are less than $72B_i$, so the corresponding
cutoffs with $\sigma(\cdot/6)$ in place of $\sigma$ are equal
to one. The same holds with $\xi$ and $\eta$ interchanged.
Thus, we may complete each summand in $Q_s^i$ to a product of
three cutoffs as in \eqref{eq:q}, using $\sigma(\cdot/6)$ in
the missing coordinates. Since $P_i$ is even, the coefficients
in these three sums are $c_{i,\omega}^3$, $c_{i,\omega}^3$, and
$-c_{i,\omega}^6$, respectively. For $i=N$, all three cutoffs
are already present and the coefficient is $c_{N,\omega}^3$.

\paragraph*{The contribution of the preceding levels.}
Let $\omega$ be a center in one of the sums at level $i$.
We claim that, on the associated product of supports, for
any $j<i$,
\[
 q_{j,s}(\xi)=q_{j,s}(\eta)=\widehat P_{ji}(\omega)^3.
\]
Indeed, let $\omega_j$ be a center at level $j$ and
$\widetilde\omega_j$ its image on $G_i$ as in
\eqref{eq:transport}. By \eqref{eq:word-error},
$|\omega_j-\widetilde\omega_j|\le2B_1^{-200}/b_i$. Since
$\omega$ and $\widetilde\omega_j$ belong to
$W_{2D_i}(\lambda^{i\prime})$, it follows from \eqref{eq:nxsep}
and $a_i\le s\le b_i$ that, for $\xi_*\in\{\xi,\eta\}$,
\begin{align*}
 s|\xi_*-\omega_j|
 &\le 120B_i+2B_1^{-200}<12 B_j, \qquad \qquad \quad
     \text{if }\widetilde\omega_j=\omega,\\
 s|\xi_*-\omega_j|
 &\ge B_1^{200}-120B_i-2B_1^{-200}>20 B_j, \qquad \,
     \text{if }\widetilde\omega_j\ne\omega .
\end{align*}
By \eqref{eq:transport}, at most one $\omega_j$ has image $\omega$,
and its coefficient in $P_j$ is $\widehat P_{ji}(\omega)$. If there
is no such center, $\widehat P_{ji}(\omega)=0$. This proves the
claim. In particular, $\mathcal R_{i-1,s}$ is constant on the
product of supports under consideration, with value
$\prod_{j<i}[1-\widehat P_{ji}(\omega)^3]^2$.

\paragraph*{The filtered inputs.}
We now apply the construction of Subsection~\ref{lem:near} with
$G:=G_i$, $a:=a_i$, and $r:=a_i/B_i$. To obtain the coefficient
$c_{i,\omega}^3$ or $c_{i,\omega}^6$, we use $P_i$ or $P_i*P_i$,
respectively, in all three functions, retaining the minus sign
outside the integral in the latter case. In that case,
$P_{i,+}*P_{i,+}$ is a nonnegative majorant of $|P_i*P_i|$ with
integral at most four and spectrum contained in
$\supp\widehat{P_{i,+}}$. In both cases the enlarged cutoffs
satisfy $r\,120B_i/s\le120$. Thus, the three factors involving
$\widehat\phi$ are still equal to one.

Let $U_1,V_1,W$ denote the three functions so obtained. For
convolution $*_G$ in the group variable, let
\begin{equation}\label{eq:filtered}
 U=\prod_{j<i}(1-P_{ji}^{*3}*_G)U_1
 \quad \text{ and } \quad 
 V=\prod_{j<i}(1-P_{ji}^{*3}*_G)V_1 .
\end{equation}
Here $P_{ji}^{*3}$ denotes the third convolution power of $P_{ji}$
and the products denote composition. At frequency $\omega$, each
of the two operators in \eqref{eq:filtered} has multiplier
$\prod_{j<i}[1-\widehat P_{ji}(\omega)^3]$. Together they yield
exactly the factor $\mathcal R_{i-1,s}$ computed above. Thus,
$\Lambda_I[\mathcal R_{i-1,s}Q_s^i]$ is a sum of at most three
integrals of the form \eqref{eq:lift}, with the indicated signs
and cutoffs in $b_{B_i}$. For any $j<i$, the group Fourier
coefficients of both inputs vanish on the transported words
of bound $w_j$ from $\gamma^j$, by \eqref{eq:transport}.

For later use, let $F_C$ denote either filtered input on this
component, with $(f_*,X_*)=(f,X)$ or $(g,Y)$. We write
$G_C:=G_i$, $\rho_C:=\rho_i$, $\lambda_C':=\lambda^{i\prime}$,
$a:=a_i$, and $b:=b_i$. Then
\begin{equation}\label{eq:fc}
 F_C(x,z)=\int_\R f_*(y)\phi_{a/B_i}(x-y) P_C[z-\rho_C(y)]\,dy,
\end{equation}
where $P_C$ is the convolution of $P_i$ or $P_i*P_i$ with
the measure defining the operator in \eqref{eq:filtered}.
This measure is the convolution product of $\delta_0-P_{ji}^{*3}\,dz$
over $j<i$, interpreted as $\delta_0$ if $i=1$. By
\eqref{eq:transport}, its total variation is bounded by
$\prod_{j<i}(1+\|P_{ji}\|_1^3)\le9^{i-1}$.
In particular, $P_C$ is even and $\|P_C\|_1\le4\cdot9^{i-1}$.
Convolving $P_{i,+}$ or $P_{i,+}*P_{i,+}$ with the variation
measure, we obtain a nonnegative polynomial $P_C^+$ such that
\[
 |P_C|\le P_C^+,\qquad
 \|P_C^+\|_1\lesssim_N1, 
 \quad \text{ and } \quad
 \supp\widehat P_C\cup\supp\widehat{P_C^+}
       \subseteq W_{2D_i}(\lambda_C').
\]
By the majorization in Subsection~\ref{lem:near}, the three
functions $U,V,W$ are bounded uniformly in $C$. Furthermore,
by the translation invariance of Haar measure,
$\|F_C(x,\cdot)\|_1\lesssim_N(|f_*|*|\phi_{a/B_i}|)(x)$,
where the implicit positive constant is independent of $G_C$.

\section{Testing convolution at several accuracies}\label{sec:tests}

In order to estimate the filtered inputs in \eqref{eq:fc}, we
need to control the norm of convolution by a function $F$ on
$L^u(G)$. Lemma~\ref{lem:select} only provides estimates for
tests whose spectra are generated by a prescribed number of
frequencies. In Lemma~\ref{lem:multi-dual} below, we reduce
the desired operator norm estimate to such tests by approximating
the functions in the dual pairing at successive accuracies.

\subsection{Approximation by averages of translates}

Let $G$ be a compact torus endowed with Haar probability measure.
For a list of characters of $G$, we use \eqref{eq:words} in the
dual group $\widehat G$. We combine the sampling argument of
Croot and Sisask \cite[Section~3]{CS} with Chang's large spectrum
estimate \cite{Chang}, as in \cite[Appendix~A]{San}. We keep
track of the dependence on $p$ since, in Section~\ref{sec:sift},
the exponent will depend on the desired accuracy.

\begin{lemma}\label{lem:cs}
Let $p\in[2,\infty)$, $v\in L^{p'}(G)$, and $h\in L^p(G)$ with
$\|v\|_{p'}\le1$ and $\|h\|_p\le1$. Let $A:=v*h$. Then, for
any $\delta\in(0,1]$ and any positive integer $m$, there exist
a probability density $\mu$ on $G$ and a list $\kappa$ of at
most $Cp^2(m/\delta)^2$ characters, where $C$ is an absolute
positive constant, such that $A_\delta:=\mu^{*m}*A$ satisfies
\begin{equation}\label{eq:cs}
 \|A-A_\delta\|_p\le\delta
 \quad \text{ and } \quad
 |\widehat\mu(\gamma)|\le1/2, \quad \gamma\notin W_1(\kappa).
\end{equation}
Moreover, $\|A_\delta\|_\infty\le1$ and
$\|\widehat A_\delta\|_{\ell^2(\widehat G\setminus W_1(\kappa))}
\le2^{-m}$.
\end{lemma}

\begin{proof}
We first find a set of translations under which $A$ varies by
at most $\delta/m$ in $L^p(G)$. To allow for complex-valued
$v$, we take a random pair $(Y,\omega)$ in the product of $G$
and the unit circle in $\mathbb C$ with density
\[
 1-\|v\|_1+|v(y)|+\operatorname{Re}(\overline\omega v(y))
\]
with respect to the product Haar probability measure.
Since $\|v\|_1\le1$, this density is nonnegative, has integral
one, and has $L^{p'}$ norm at most three. For $\tau_yh:=h(\cdot-y)$,
integrating first in $\omega$ gives $\mathbb E[2\omega\tau_Yh]=A$.
Let $(Y_j,\omega_j)$, $1\le j\le n$, be independent copies
of $(Y,\omega)$. By symmetrization and Khintchine's inequality,
we obtain
\[
 \left(\mathbb E \bigg\|\frac{2}{n}\sum_{j=1}^n\omega_j\tau_{Y_j}h-A
             \bigg\|_p^p\right)^{1/p}\lesssim\sqrt{p/n},
\]
where we used $\|\sum_{j=1}^n|\tau_{Y_j}h|^2\|_{p/2}\le n$.
Taking $n:=\lceil C_0p(m/\delta)^2\rceil$ with $C_0$ a
sufficiently large absolute positive constant, we find that the
set $\mathcal E$ of tuples for which the $L^p$ error is at most
$\delta/(2m)$ has probability at least $1/2$. Thus, by
H\"older's inequality, $1/2\le3^n|\mathcal E|^{1/p}$, where
$|\mathcal E|$ denotes the product Haar measure of $\mathcal E$.

By the translation invariance of Haar measure and Fubini's theorem,
there exists a fixed tuple $(y_j,\omega_j)_{j=1}^n$ such that
\[
 T:=\{z\in G:(y_j+z,\omega_j)_{j=1}^n\in\mathcal E\}
 \quad\text{satisfies}\quad
 |T|\ge|\mathcal E|\ge(2\cdot3^n)^{-p}.
\]
If $S:=(2/n)\sum_{j=1}^n\omega_j\tau_{y_j}h$, then
$\|\tau_z S-A\|_p\le\delta/(2m)$ for any $z\in T$. Fixing
$z_0\in T$, we deduce that, for any $z\in T$,
\[
 \|\tau_{z-z_0}A-A\|_p
 \le\|A-\tau_{z_0}S\|_p+\|\tau_z S-A\|_p\le\delta/m .
\]
Let $\mu:=\1_{T-z_0}/|T|$. Averaging over $T$ and using the
contractivity of convolution by $\mu$ on $L^p(G)$, we obtain
$\|\mu^{*m}*A-A\|_p\le m\|\mu*A-A\|_p\le\delta$.

By Chang's theorem on compact Abelian groups
\cite[Theorem~2.1]{SanLG} applied to $\1_{T-z_0}$ at relative
threshold $1/2$, the second estimate in \eqref{eq:cs} holds for
a list $\kappa$ with
$\#\kappa\lesssim\log(2/|T|)\lesssim pn$.
Finally, $\|A\|_\infty\le1$ by H\"older's inequality. Thus,
$\|A_\delta\|_\infty\le1$ and, by \eqref{eq:cs} and the
Plancherel theorem,
\[
 \|\widehat A_\delta\|_{\ell^2(\widehat G\setminus W_1(\kappa))}
 \le 2^{-m}\|A\|_2\le 2^{-m},
\]
which completes the proof.
\end{proof}

\subsection{Telescoping the approximations}

Let $q=1/\eps$ and $u=q'$ be as in \eqref{eq:parameters}. For
any $i\in\{1,\ldots,N-1\}$, let $t:=t_i$ and $L:=B_{i+1}$.
For any $h_0\in\mathcal H_t$, denote by $\mathfrak P_{t,h_0}(G)$
the set of all real even trigonometric polynomials $P$ on $G$ such
that $\|P\|_1\le2$ and $\supp\widehat P\subseteq W_{2D_t}(\kappa)$
for some list $\kappa$ of at most $\lceil Lh_0^{-2}\rceil$
characters.

\begin{lemma}\label{lem:multi-dual}
Let $Y$ be sufficiently small depending only on $N$ and $\eps$.
Then, for any $F,v\in L^u(G)$, we have
\begin{equation}\label{eq:multi-dual}
 \|F*v\|_u\lesssim_\eps
 \log(2/t)\|v\|_u
 \left[t\|F\|_u+
 \sup_{h_0\in\mathcal H_t,\ P\in\mathfrak P_{t,h_0}(G)}
                    h_0\|P*F\|_u\right],
\end{equation}
where the implicit positive constant depends only on $\eps$.
\end{lemma}

\begin{proof}
By homogeneity and duality, we may assume that $\|v\|_u=1$ and
estimate $\int_G(F*v)H$ for any $H\in L^q(G)$ with $\|H\|_q=1$.
By Fubini's theorem,
$\int_G(F*v)H=\int_G FA$ with $A:=v(-\cdot)*H$.
Let $m:=\lceil q\log_2(2/t)\rceil$ and
$J:=\lfloor\log_2(1/t)\rfloor$. For $j\in\{0,\ldots,J\}$,
let $h_j:=2^{-j}$ and let $A_j$ be the approximation in
Lemma~\ref{lem:cs} with $p=q$ and $\delta=h_j$.
Writing $A_{-1}:=0$ and $U_j:=A_j-A_{j-1}$, we obtain
\[
 A=A-A_J+\sum_{j=0}^J U_j, \quad
 \|A-A_J\|_q\le2t, \quad 
 \|U_j\|_q\le3h_j, \quad \text{ and } \quad
 \|U_j\|_\infty\le2.
\]

The factor $h_j$ in the estimate for $\|U_j\|_q$ allows us to
use a test with as many as $\lceil Lh_j^{-2}\rceil$ generators.
Indeed, the combined list $\kappa$ for $A_j$ and $A_{j-1}$ has
length $d\lesssim_\eps m^2h_j^{-2}$, where for $j=0$ we use only
the list for $A_0$. Since $m^2\lesssim_\eps\log^2(2/Z)=o(L)$
and $m^4t^{-4}=o(t^{-10})$ as $Y\to0$, we have
$d\le Lh_j^{-2}$ and $100(d+1)^2\le D_t$ for sufficiently small
$Y$. Thus, by Lemma~\ref{lem:wordcut} with $c=1$, there exists
$P\in\mathfrak P_{t,h_j}(G)$ such that $0\le\widehat P\le1$ and
$\widehat P=1$ on $W_1(\kappa)$. From Lemma~\ref{lem:cs} and
$\|P\|_1\le2$, we deduce that
\[
 \|U_j-P*U_j\|_2\le2^{1-m}
 \quad \text{ and } \quad 
 \|U_j-P*U_j\|_\infty\le6.
\]
By interpolation and the choice of $m$, we have
$\|U_j-P*U_j\|_q\lesssim 2^{-2m/q}\le t$. Since $P$ is even,
it follows from H\"older's inequality that
\[
 \left|\int_G FU_j\right|
 \le \left|\int_G(P*F)U_j\right|+\|F\|_u\|U_j-P*U_j\|_q
 \lesssim h_j\|P*F\|_u+t\|F\|_u .
\]
Summing over $j$ and using $|\int_G F(A-A_J)|\le2t\|F\|_u$,
we obtain \eqref{eq:multi-dual}.
\end{proof}

\section{A local polynomial approximation}\label{sec:whitney}

The tests on the ancestors of $I$ control smooth averages of
the input at different scales. In Section~\ref{sec:nonexc}, we
need a single function, independent of the scale, whose convolution
operator on $G$ has small norm. We construct such a function by
matching the local moments of the input. When $G$ is the trivial
group, the same construction also applies to the wave packets in
Section~\ref{sec:rest}.

For a compact torus $G$ and any $A\in L^1(G)$, let
\[
 \mathcal N_u(A):=\sup_{\|v\|_{L^u(G)}\le1}\|A*_G v\|_{L^u(G)} .
\]
In particular, $\mathcal N_u(A)=|A|$ if $G$ is the trivial group.
Fix $\Phi\in\mathcal S(\R)$ such that $\widehat\Phi=1$ on $[-4,4]$
and $\supp\widehat\Phi\subseteq[-8,8]$. Let
$\Phi_r(x):=r^{-1}\Phi(x/r)$.

\begin{lemma}\label{lem:replace}
Let $R$ be an interval, $b\le|R|$ a dyadic length, and
$\mathcal I$ a finite nonempty family of dyadic intervals contained
in $R$ with lengths at most $b$. Let $B\ge Z^{-\eps}$ be
sufficiently large and $L_0\ge Z^{10}$. Assume that $F$ is
bounded by a fixed constant on $\R\times G$ and that, for any
$I\in\mathcal I$ and any dyadic ancestor $K\supseteq I$ of
length $k\le b$,
\begin{equation}\label{eq:whitney-small}
 \mathcal N_u((\Phi_{k/B^4}*_x F)(x,\cdot))\le L_0,
       \qquad |x-c_K|\le Bk.
\end{equation}
Then there exists a function $F^\sharp$ supported in $10BR\times G$ with
\begin{equation}\label{eq:para-sharp}
 \|F^\sharp\|_\infty\lesssim_\eps 1 
 \quad \text{ and } \quad
 \sup_x\mathcal N_u(F^\sharp(x,\cdot))\lesssim_\eps L_0 .
\end{equation}
Moreover, let $n:=\lceil30/\eps\rceil$ and $M:=n+4$. For any
family $\{g_I\}_{I\in\mathcal I}$ of functions on $\R\times G$,
smooth in $y\in\R$ and satisfying, for $s:=|I|$,
\begin{equation}\label{eq:dertest}
 |\partial_y^j g_I(y,z)|\le B^{3+j}s^{-j}(1+|y-c_I|/s)^{-M}, 
                    \qquad j \in \{0, n\},
\end{equation}
we have
\begin{equation}\label{eq:replacement-error}
 \sum_{I\in\mathcal I}\int_G\left|\int_\R
        (F-F^\sharp)(y,z)g_I(y,z)\,dy\right|dz
 \lesssim_\eps Z^{10}|R|,
\end{equation}
where the implicit positive constants in \eqref{eq:para-sharp}
and \eqref{eq:replacement-error} depend only on $\eps$, $\Phi$,
and the fixed bound for $F$. In particular, they are independent
of $G$ and the number of scales in $\mathcal I$.
\end{lemma}

\begin{proof}
\proofstep{1}{Construction of \texorpdfstring{$F^\sharp$}{the approximant}}
For any $y\in\R$, let
\[
 \lambda(y):=\min_{I\in\mathcal I}\left[|I|+100B^{-1}\dist(y,I)\right]
\]
and consider the maximal dyadic intervals $Q$ satisfying
$|Q|\le B^{-2}\inf_Q\lambda$. Since $\lambda$ has a positive lower
bound and Lipschitz constant at most $100/B$, these intervals form
a partition of $\R$. By maximality and the Lipschitz bound, we have
\[
 |Q|\sim B^{-2}\lambda_Q 
\quad \text{ and } \quad
 \lambda(y)\sim\lambda_Q:=\lambda(c_Q), \qquad y \in 2Q.
\]
Thus, any two intersecting doubles have comparable lengths and
the family $\{2Q\}_Q$ has bounded overlap. By normalizing
nonnegative smooth dilates of a fixed cutoff equal to one on $Q$
and supported in $2Q$, we obtain a partition of unity
$\{\omega_Q\}_Q$ with $\omega_Q\gtrsim1$ on $Q$ and
$\|\omega_Q^{(j)}\|_\infty\lesssim_j|Q|^{-j}$.

Let $\Pi_Q$ denote the orthogonal projection in
$L^2(\omega_Q\,dy/|Q|)$ onto the polynomials of degree less
than $n$, acting in the spatial variable. We define
\[
 F^\sharp:=\sum_{\lambda_Q\le2b}\omega_Q\Pi_Q F.
\]
For any $Q$ with $\lambda_Q\le2b$, let $I\in\mathcal I$ attain
the minimum defining $\lambda(c_Q)$ and let $K$ be its dyadic
ancestor of length $k:=\min\{b,2^{\lceil\log_2\lambda_Q\rceil}\}$.
Then $|I|\le k$ and $\lambda_Q/2\le k\le2\lambda_Q$. Moreover,
for any $y\in2Q$, we have
\[
 |y-c_K|\le |Q|+B\lambda_Q/100+k/2\le Bk .
\]
Since $K$ meets $R$ and $k\le b\le|R|$, it follows that
$2Q\subseteq10BR$, which proves the support assertion.

\proofstep{2}{Proof of \texorpdfstring{\eqref{eq:para-sharp}}{(\ref{eq:para-sharp})}}
For $j\in\{0,\ldots,n-1\}$, let $p_j(y):=[(y-c_Q)/|Q|]^j$ and
$v_j:=\omega_Q p_j/|Q|$. Since $\omega_Q\gtrsim1$ on $Q$,
the Gram matrix of $\{p_j\}_{j=0}^{n-1}$ dominates a fixed
positive definite matrix after rescaling $Q$ to unit length.
Thus, each coefficient of $\Pi_Q F$ in this basis is a linear
combination of the functions $\int_\R v_j(y)F(y,\cdot)\,dy$
with coefficients bounded in terms of $n$. Since $\|v_j\|_1$
is bounded uniformly in $Q$ and the doubles have bounded overlap,
this gives the first estimate in \eqref{eq:para-sharp}.

Let $K$ be as in Step~1 and $r:=k/B^4$. To use
\eqref{eq:whitney-small}, we compare the moments of $F$ with
those of $\Phi_r*_x F$. Since $\widehat\Phi=1$ near zero, all
the moments of $\Phi$ of positive order vanish. Thus, by Taylor's
formula and $r/|Q|\lesssim B^{-2}$,
\[
 \|v_j-\Phi_r^\vee*v_j\|_1
 \lesssim_n r^n\|v_j^{(n)}\|_1
 \lesssim_n (r/|Q|)^n\lesssim_n B^{-2n}
 \quad \text{ and } \quad 
 \Phi_r^\vee(x)=\Phi_r(-x).
\]
By Fubini's theorem, the moment of $\Phi_r*_x F$ against $v_j$
equals the moment of $F$ against $\Phi_r^\vee*v_j$. Using
$\mathcal N_u(A)\le\|A\|_1$ for the difference of the two moments
and \eqref{eq:whitney-small} on $2Q$, we find that
\[
 \mathcal N_u\left(\int v_jF\right)
 \le \int_{2Q}|v_j(y)|\mathcal N_u((\Phi_r*_x F)(y,\cdot))\,dy
          +C_n B^{-2n}
 \lesssim_\eps L_0,
\]
where $B^{-2n}\le Z^{60}\le L_0$.
The second estimate in \eqref{eq:para-sharp} now follows from
the coefficient representation and the bounded overlap of the
doubles.

\proofstep{3}{Proof of \texorpdfstring{\eqref{eq:replacement-error}}{(\ref{eq:replacement-error})}}
For $\lambda_Q\le2b$ let $E_Q:=\omega_Q(F-\Pi_Q F)$ and $j:=n$.
Otherwise let $E_Q:=\omega_Q F$ and $j:=0$. Thus,
$F-F^\sharp=\sum_QE_Q$. By \eqref{eq:dertest}, for any $I\in\mathcal I$
with $s=|I|$ and any $z\in G$, we have
\[
 \left|\int_\R E_Q(y,z)g_I(y,z)\,dy\right|
 \lesssim_\eps B^3|Q|\left(\frac{B|Q|}{s}\right)^j
 \left[1+\frac{\dist(2Q,I)}{s}\right]^{-M}.
\]
Indeed, when $j=n$, the moments of $E_Q$ of orders $0,\ldots,n-1$
vanish. We may therefore subtract from $g_I$ its Taylor polynomial
of degree $n-1$ at $c_Q$ before applying \eqref{eq:dertest}.

We first sum in $I$ with $Q$ fixed. If $s\ge\lambda_Q/2$,
then $\lambda_Q\le2b$ and hence $j=n$. By the disjointness
of the intervals $I$ of length $s$ and $|Q|\le2B^{-2}s$,
the sum of the distance weights at this scale is bounded by
a constant depending only on $M$. If $s<\lambda_Q/2$, then
the definition of $\lambda_Q$ implies
\[
 \dist(2Q,I)\ge(B/100)(\lambda_Q-s)-|Q|\ge B\lambda_Q/300.
\]
Thus, by disjointness at this scale, the sum of the distance
weights is bounded by a constant times $[s/(B\lambda_Q)]^{M-1}$.
Since $M-1>n$ and $|Q|\le B^{-2}\lambda_Q$, summing the two
geometric series over $s\le b$ gives
\[
 \sum_{I\in\mathcal I}\int_G\left|\int_\R E_Q(y,z)g_I(y,z)\,dy\right|dz
 \lesssim_\eps |Q|
 \begin{cases}
 B^{3-n}, &\lambda_Q\le 2b,\\
 B^{4-M}(b/\lambda_Q)^{M-1},&\lambda_Q>2b.
 \end{cases}
\]
For any integer $i\ge0$, the intervals $Q$ with
$\lambda_Q\le2^{i+1}b$ lie in a $CB2^ib$-neighborhood of $R$.
By their disjointness and $b\le |R|$, the sum of their lengths
is at most a constant times $B2^i|R|$. Summing first over
$\lambda_Q\le2b$ and then over $2^ib<\lambda_Q\le2^{i+1}b$,
$i\ge1$, we bound the left-hand side of \eqref{eq:replacement-error}
by a constant times $(B^{4-n}+B^{5-M})|R|$. This proves
\eqref{eq:replacement-error} by $B\ge Z^{-\eps}$ and the choice of $n$.
\end{proof}

\subsection{The filtered inputs}\label{sec:application}

We apply Lemma~\ref{lem:replace} to either filtered input $F:=F_C$
in \eqref{eq:fc} on a component $C$ at level $i$. In this
subsection, let $B:=B_i$, $t:=t_{i-1}$, $G:=G_C$, and
$\rho:=\rho_C$. Take $R:=T_C$ and let $\mathcal I$ be the
family of contributing intervals in $C$, with smallest and
largest lengths $a$ and $b$, respectively. Our aim is to verify
\eqref{eq:whitney-small} with
\[
 L_0:=C_{N,\eps}B^6tX_*^{1-\eps},
\]
where $C_{N,\eps}\ge1$ depends only on $N$, $\eps$, and the fixed
cutoffs. In particular, $L_0\ge Z^{10}$ since $t,X_*\ge Z$.

Fix $I\in\mathcal I$ and a dyadic ancestor $K\supseteq I$ of
length $s\le b$. For any $x$ with $|x-c_K|\le Bs$, let
$F_s(x,\cdot):=(\Phi_{s/B^4}*_x F)(x,\cdot)$.
Since $a\le s$, by taking the weighted supremum norm of the
first kernel and the weighted integral norm of the second, we
obtain, for any positive integer $m$,
\[
 |(\Phi_{s/B^4}*\phi_{a/B})(y)|
 \lesssim_m B^4s^{-1}(1+|y|/s)^{-m}.
\]
By \eqref{eq:fc}, $\|P_C\|_1\le4\cdot9^{i-1}$, and
\eqref{eq:density} at $K$, summing over annuli centered at $c_K$
starting with the ball of radius $2Bs$, we find that
$\|F_s(x,\cdot)\|_1\lesssim_N B^5X_*$. Interpolation with
the uniform supremum bound gives
$\|F_s(x,\cdot)\|_u\lesssim_N B^5X_*^{1-\eps}$.
For $i=1$, the desired estimate follows from $t_0=1$ and
$\mathcal N_u(F_s(x,\cdot))\le\|F_s(x,\cdot)\|_1$.

Suppose now that $i\ge2$. In order to gain the factor $t$, we
apply Lemma~\ref{lem:multi-dual} with the parameters of level
$i-1$, so that $L=B_i=B$. We first show that, for any
$h_0\in\mathcal H_t$ and $P\in\mathfrak P_{t,h_0}(G)$,
\begin{equation}\label{eq:claim-project}
   \|P*_G F_s(x,\cdot)\|_1\le (t/h_0)X_* .
\end{equation}

Let $H_0$ be any measurable function on $G$ with
$\|H_0\|_\infty\le1$. By \eqref{eq:fc} and Fubini's theorem,
\[
 \int_G H_0(v)(P*_G F_s)(x,v)\,dv
 =\frac{1}{s}\int_\R f_*(y)z(y)\,dy,
 \]
where
\[
 z(y):=s(\Phi_{s/B^4}*\phi_{a/B})(x-y)\,L_1[\rho(y)],
\]
with $L_1:=H_0*_G(P*_G P_C)^\vee$ and $A^\vee(v):=A(-v)$.
Since $P$ and $P_C$ are even, we have
\[
 \|L_1\|_\infty\le2\|P_C\|_1 
 \quad \text{ and } \quad
 \supp\widehat{L_1}\subseteq
      \supp\widehat P\cap\supp\widehat P_C .
\]
The first spectrum controls the number of generators in
\eqref{eq:testwords}, whereas the second ensures the separation
in \eqref{eq:testgap}. We verify the three assumptions of
Lemma~\ref{lem:select} in turn.

By the kernel bound with $m=N_*$ and $|x-c_K|\le Bs$,
\[
 |z(y)|\lesssim_{N,\eps} B^4
      (1+|x-y|/s)^{-N_*},
\]
which implies \eqref{eq:envelope} for sufficiently large $B$.
For any character $\gamma$ of $G$, the restriction along
$\rho$ has the form $\gamma(\rho(y))=e(\omega_\gamma y)$ for a
unique $\omega_\gamma\in\R$. The map $\gamma\mapsto\omega_\gamma$
is additive and injective by the density of $\rho(\R)$.
Thus, the list representing $\supp\widehat P$ gives a real
list of at most $\lceil Bh_0^{-2}\rceil$ generators with the
same word bound $2D_t$. Since the spatial factor in $z$ has
Fourier support in $[-8B^4/s,8B^4/s]$ and $8B^4\le B^5$,
this proves \eqref{eq:testwords}.

Finally, let $\mathcal W:=W_{w_{i-1}}(\gamma^{i-1}_{D^*(I)})$.
By \eqref{eq:filtered}, $\widehat P_C$ vanishes on the
corrected images of all words in $\mathcal W$. Each image
is within $B^{-200}/b$ of its original frequency by
\eqref{eq:nxsep} at the current level. Any frequency in
$\supp\widehat P_C$ is separated from these images by at
least $B^{10}/a$. Hence
\[
 \dist(\supp\widehat z,\mathcal W)
 \ge \frac{B^{10}}{a}-\frac{B^{-200}}{b}-\frac{8B^4}{s}
 \ge \frac{B^{10}-B^{-200}-8B^4}{s}>\frac{B^6}{s},
\]
which proves \eqref{eq:testgap}. By \eqref{eq:small-test},
$|\int_\R f_*z|\le(t/h_0)X_*s$. Dividing by $s$ and taking
the supremum over $H_0$, we obtain \eqref{eq:claim-project}.

Interpolating \eqref{eq:claim-project} with the uniform supremum
bound and using $t^{-\eps}\le Z^{-\eps}\le B$, we find that
\[
 h_0\|P*_G F_s(x,\cdot)\|_u
 \lesssim_N h_0^\eps (t X_*)^{1-\eps}
 \le B t X_*^{1-\eps}.
\]
By Lemma~\ref{lem:multi-dual} and $\log(2/t)\lesssim_\eps B$,
we conclude that
\[
 \mathcal N_u(F_s(x,\cdot))
 \lesssim_{N,\eps} \log(2/t)(B^5+B)tX_*^{1-\eps}
 \lesssim_{N,\eps} B^6tX_*^{1-\eps}.
\]
This verifies \eqref{eq:whitney-small}. Thus, Lemma~\ref{lem:replace}
provides a single $F^\sharp$ satisfying \eqref{eq:para-sharp}
and \eqref{eq:replacement-error} for the entire component $C$.

\section{A wave packet estimate for the remaining terms}\label{sec:rest}

In this section, we estimate two sums occurring in the proof of
Proposition~\ref{prop:nx}. For a good interval outside $\mathcal D$,
one of the two local densities is small. For an interval in
$\mathcal D\setminus\mathcal X$, the last term in \eqref{eq:sumidentity}
vanishes near the selected frequencies. We show that, in either case,
Lemma~\ref{lem:replace} yields a suitable bound for the size of one
of the two inputs. In particular, we can estimate the last term in
\eqref{eq:sumidentity} simultaneously over all the components.

\begin{lemma}\label{lem:rem}
Under the assumptions of Proposition~\ref{prop:nx}, let $\mathcal L$
be the family of all good intervals in $\mathcal C\setminus\mathcal D$.
For any $I\in\mathcal D\setminus\mathcal X$, let $s=|I|$ and
$\Lambda_I^{\mathrm{rem}}=\Lambda_I[\mathcal R_{N-1,s}(1-Q_s^N)]$.
Then
\[
 \bigg|\sum_{I\in\mathcal L}\Lambda_I \bigg|
 + \bigg|\sum_{I\in\mathcal D\setminus\mathcal X}
                  \Lambda_I^{\mathrm{rem}} \bigg|
 \lesssim_{N,\eps}\Gamma^{C_\circ} Z ,
\]
where $C_\circ$ is an absolute positive constant and the implicit
positive constant is independent of $\mathcal C$, $X$, and $Y$.
\end{lemma}

\subsection{The wave packet decomposition}\label{sec:packet-start}

Let $f_1=f$, $f_2=g$, $f_3=h$, and
$(\xi_1,\xi_2,\xi_3)=(\xi,\eta,\zeta)$. For any $I$ of length $s$,
the multiplier in \eqref{eq:triple}, including the factor corresponding
to the spatial localization, takes the form
$s e(c_I\sum_{j=1}^3\xi_j)D_I(s\xi_1,s\xi_2,s\xi_3)$, where
\[
 D_I(u)=\widehat\psi(-u_1-u_2-u_3)m_0(u_1-u_2)D_I^0(u).
\]
For $\Lambda_I$ we take $D_I^0=1$, while for
$\Lambda_I^{\mathrm{rem}}$ we take
\[
 D_I^0(u)=[1-Q_s^N(u/s)]\mathcal R_{N-1,s}(u_1/s,u_2/s).
\]
By \eqref{eq:nxsep}, the translates occurring in each cutoff have
pairwise disjoint supports. Thus, for any fixed multi-index $\alpha$,
$\|\partial^\alpha D_I\|_\infty$ is bounded independently of $I$
and of the number of frequencies in each list.

\paragraph*{The frequency boxes.}
Let $\beta\in C_c^\infty((-2/5,2/5))$ satisfy
$\sum_{k\in\Z}\beta(u-k/2)=1$, as in Subsection~\ref{sec:terminal-aux}.
For any $\mathbf k\in\Z^3$, we retain the pair $P=(I,\mathbf k)$
if there exists a point $u$ such that
\[
 D_I(u)\prod_{j=1}^3\beta(u_j-k_j/2)\ne0 .
\]
An interval for which no pair is retained contributes zero.
For any retained $P$, let
\[
 I_P=I, \quad 
 s_P=s, \quad 
 w_P=s^{-1}, \quad
 \tau_{Pj}=k_jw_P/2, 
 \quad \text{ and } \quad 
 \rho_{Pj}=\tau_{Pj}/b_j,
\]
where $(b_1,b_2,b_3)=(1,1,-2)$. The frequency box of $P$ is the
cube of side length $w_P$ centered at
$(\tau_{P1},\tau_{P2},\tau_{P3})$. The normalization by $b_j$ puts
the three centers on the same frequency axis. Indeed, at the point
$u$ chosen above, we have
\[
 10^4\le |u_1-u_2|\le4\cdot10^4, \quad
 |u_1+u_2+u_3|\le1/100,
 \quad \text{ and } \quad 
 |u_j-k_j/2|<2/5.
\]
Since the distance from $-u_3/2$ to $(u_1+u_2)/2$ is at most
$1/200$, we conclude that
\begin{equation}\label{eq:geometry}
 4000w_P\le|\rho_{Pi}-\rho_{Pj}|\le 50000w_P\qquad(i\ne j).
\end{equation}

We divide the pairs into a fixed finite number of classes according
to the residues of $\log_2 w_P$ modulo $50$ and of each $k_j$ modulo
$2^{50}$. Within each class, $w_Q>w_P$ implies $w_Q\ge2^{50}w_P$. Moreover,
if two frequency boxes of the same width $w$ are distinct, then
the corresponding normalized centers differ by at least $2^{48}w$
in some coordinate. By \eqref{eq:geometry}, they differ by at least
$(2^{48}-10^5)w$ in each coordinate.

\paragraph*{The Fourier series expansion.}
Let $\chi\in C_c^\infty((-1/2,1/2)^3)$ be equal to one on
$[-2/5,2/5]^3$. For each $P=(I,\mathbf k)$, we expand
$\chi(v)D_I(v+\mathbf k/2)$ in a Fourier series on $[-1/2,1/2]^3$
with respect to the basis $\{e(n\cdot v)\}_{n\in\Z^3}$.
Denote the coefficients by $c_{P,n}$. By the derivative bounds
for $D_I$, for any $M>0$ we have
$|c_{P,n}|\lesssim_{M,N}(1+|n|)^{-M}$ uniformly in $P$.
Let $q_\beta=\mathcal F^{-1}(\overline\beta)$ and
$d_n=(\sup_P|c_{P,n}|)^{1/6}$, where the supremum is taken over
all the retained pairs in the sum under consideration. For $d_n>0$,
define
\[
 \phi_{Pj,n}(x)=d_ns^{-1/2}e(\tau_{Pj}(x-c_I))\,
                 q_\beta\left(\frac{x-c_I}{s}-n_j\right).
\]
Then, with $v_j=s(\xi_j-\tau_{Pj})$, we have
$\overline{\widehat\phi_{Pj,n}(\xi_j)}
=d_n\sqrt s\,e(c_I\xi_j+n_jv_j)\beta(v_j)$.
Multiplying the Fourier series by $\prod_{j=1}^3\beta(v_j)$ and
using the partition of unity, we obtain
\begin{equation}\label{eq:packet-series}
 \sum_I\Lambda_I[D_I^0(s\,\cdot)]
 =\sum_{n\in\Z^3}\sum_P
      \frac{c_{P,n}}{d_n^3\sqrt{s_P}}
           \prod_{j=1}^3\langle f_j,\phi_{Pj,n}\rangle ,
\end{equation}
where terms with $d_n=0$ are omitted and the inner product is
linear in its first argument.

To justify \eqref{eq:packet-series}, fix $I$. The boxes have bounded
overlap and, on each box, the point $(s\xi_1,s\xi_2,s\xi_3)$ differs
in each coordinate by less than one from the point $u$ used in
the choice of $P$. Thus, the sum of the absolute values of the
integrands is bounded by a constant times
$s\prod_{j=1}^3|\widehat f_j(\xi_j)|$ on the region
\[
 |s(\xi_1-\xi_2)|\le40002 
 \quad \text{ and } \quad
 |s(\xi_1+\xi_2+\xi_3)|\le3 ,
\]
and vanishes elsewhere. By the argument following \eqref{eq:triple},
this majorant is integrable. Since the family of intervals is
finite, the desired identity follows.

The choice of $d_n$ serves two purposes: (i) $|c_{P,n}|/d_n^3\le d_n^3$ and $\sum_n d_n^3\lesssim_N1$; (ii) its rapid decay absorbs the polynomial growth in $n$ of each Schwartz seminorm of $q_\beta(\cdot-n_j)$. Hence, writing
$\phi_{Pj}=\phi_{Pj,n}$, we have
\[
 \supp\widehat\phi_{Pj}\subseteq
 [\tau_{Pj}-0.4w_P,\tau_{Pj}+0.4w_P],
\]
and the packets satisfy uniform Schwartz estimates after centering,
rescaling, and demodulating. It therefore suffices to estimate the
sum of the absolute packet products with weight $s_P^{-1/2}$,
uniformly in $n$ and in the choice of the class.

\subsection{Tree selection and the Gram matrix}\label{sec:direct}

We follow the frequency ordering of Lacey and Thiele
\cite[Section~5, (34)--(39)]{LT2} and the size and energy argument
of Muscalu, Tao, and Thiele
\cite[Definition~5.2, Proposition~6.5, and Section~12]{MTT}.
The numbering in this citation follows arXiv:math/0102084v1.
We give the details for trees defined by a
common real frequency. In particular, we distinguish the estimate
for the absolute sum of the entries of the weighted Gram matrix
from the subsequent application of duality. We use the former in Subsection~\ref{sec:terminal-aux}
and Section~\ref{sec:recursive}, where the input may vary with
the time interval.

Fix $n$ and a finite subcollection $\mathcal P$ of a single class.
Let $a_{Pj}=\langle f_j,\phi_{Pj}\rangle$ for $j\in\{1,2,3\}$.
For any $\mathcal A\subseteq\mathcal P$, dyadic interval $J$,
$\nu\in\R$, and $\sigma\in\{-1,1\}$, let
\begin{align*}
 D_{\mathcal A}(J,\nu)
   &=\{P\in\mathcal A:I_P\subseteq J,\ 
            \max_i |\rho_{Pi}-\nu|\le 10^5 w_P\},\\
 L^{\sigma}_{j,\mathcal A}(J,\nu)
   &=\{P\in D_{\mathcal A}(J,\nu):
                  \sigma(\rho_{Pj}-\nu)\ge 10^3 w_P\}.
\end{align*}
The set $D_{\mathcal A}(J,\nu)$ is called the tree with top
interval $J$ and frequency $\nu$. Its subset
$L^\sigma_{j,\mathcal A}(J,\nu)$ is called the signed portion
corresponding to $j$ and $\sigma$.
By the separation of the centers at a fixed width, a tree
contains at most one pair for each time interval. Define
\[
 S_j(\mathcal A)=\sup_{J,\nu,\sigma}
       \left[\frac{1}{|J|}\sum_{P\in L^{\sigma}_{j,\mathcal A}(J,\nu)}
                                  |a_{Pj}|^2\right]^{1/2},
\]
where the supremum is taken over all the above choices of $J$,
$\nu$, and $\sigma$. Clearly, $S_j(\mathcal A)$ is nondecreasing
with respect to inclusion of $\mathcal A$. We claim that
\begin{equation}\label{eq:mtt}
 \sum_{P\in\mathcal P}s_P^{-1/2}\prod_{j=1}^3|a_{Pj}|
 \lesssim\sum_{t\in2^\Z} t^{-1}
   \min\{S_1(\mathcal P),t\sqrt X\}\min\{S_2(\mathcal P),t\sqrt Y\},
\end{equation}
where the implicit positive constant depends only on the uniform
packet bounds and the fixed separation constants.

\begin{proof}[Proof of \eqref{eq:mtt}]
We first estimate the sum on a tree, and then select trees so as to reduce one size at a time and control the sum of the
lengths of their top intervals.

\proofstep{1}{The estimate on a single tree}
For any $P\in\mathcal A$ and any $j\in\{1,2,3\}$, let $J=I_P$ and
$\nu=\rho_{Pi}$ for some $i\ne j$. By \eqref{eq:geometry}, $P$
belongs to $L^\sigma_{j,\mathcal A}(J,\nu)$ for one of the two
signs $\sigma$. Hence,
\begin{equation}\label{eq:single}
       |a_{Pj}|\le S_j(\mathcal A)\sqrt{s_P}.
\end{equation}
For any given $\nu$, at most one of the three centers $\rho_{Pj}$
can be within $10^3w_P$ of $\nu$. Thus, any tree
$D_{\mathcal A}(J,\nu)$ is covered by the intersections of two
signed portions corresponding to distinct coordinates. On each
intersection, applying the Cauchy--Schwarz inequality to these two
coordinates and \eqref{eq:single} to the remaining one, we obtain
\begin{equation}\label{eq:one-tree}
 \sum_{P\in D_{\mathcal A}(J,\nu)}
     s_P^{-1/2}\prod_{j=1}^3 |a_{Pj}|
    \lesssim |J|\prod_{j=1}^3 S_j(\mathcal A).
\end{equation}

\proofstep{2}{Reduction of one size}
Suppose that $S_j(\mathcal A)\le\lambda$ for some $\lambda>0$.
Our aim is to remove a family of trees so that the remaining
$j$-size is at most $\lambda/2$ and the top intervals of the
removed trees satisfy
\begin{equation}\label{eq:packing}
                  \sum_T |J_T|\lesssim \lambda^{-2}\|f_j\|_2^2 .
\end{equation}
We carry out the selection separately for the two signs, always
starting the second selection with the pairs left by the first.
The selection for a fixed sign $\sigma$ is called a signed pass.

Let $\mathcal B$ denote the collection of pairs that remain at a
given stage. Among all $(J,\nu)$ satisfying
\begin{equation}\label{eq:qualify}
       \sum_{P\in L^\sigma_{j,\mathcal B}(J,\nu)}|a_{Pj}|^2
                   \ge \lambda^2 |J|/4,
\end{equation}
we choose a pair $(J_T,\nu_T)$ maximizing $\sigma\nu$. If no such
pair exists, the pass ends. Otherwise, by \eqref{eq:qualify},
$|J|\le4\lambda^{-2}\sum_{P\in\mathcal B}|a_{Pj}|^2$ and $J$
contains some $I_P$. Thus, there are only finitely many possible
dyadic intervals $J$. For each of them, the admissible frequencies
form a finite union of compact sets, since membership in each
signed portion is defined by closed inequalities in $\nu$.
This proves the existence of a maximizing pair.

We record only $T=L^\sigma_{j,\mathcal B}(J_T,\nu_T)$, but remove
the entire tree $D_{\mathcal B}(J_T,\nu_T)$. As at least one pair
is removed each time, this procedure terminates. Moreover, the
set of admissible pairs $(J,\nu)$ can only decrease. Thus,
$\sigma\nu_T$ is nonincreasing in the order of selection, and
the desired size bound holds at the end of the two passes.
Let us next prove \eqref{eq:packing} for each pass separately.

\proofstep{3}{Separation of the recorded portions}
Let $P\in T$ and $Q\in T'$ be recorded in the same signed pass.
We claim that
\begin{equation}\label{eq:disjoint}
 w_Q>w_P,\quad |\rho_{Qj}-\rho_{Pj}|\le w_Q
       \quad\Longrightarrow\quad I_Q\cap J_T=\emptyset .
\end{equation}
Indeed, under the assumptions on the left-hand side of
\eqref{eq:disjoint}, we have
\[
 \sigma(\nu_T-\nu_{T'})
 \ge 10^3w_Q-w_Q-10^5w_P>0
\]
by $w_Q\ge2^{50}w_P$. Hence $T$ was recorded before $T'$.
If $I_Q$ met $J_T$, then $I_Q\subseteq J_T$ by dyadic nesting,
since $|I_Q|<|I_P|\le|J_T|$. By \eqref{eq:geometry},
\[
 \max_i|\rho_{Qi}-\nu_T|\le 50000w_Q+w_Q+10^5w_P<10^5w_Q .
\]
It follows that $Q$ would have been removed with the full tree
at $(J_T,\nu_T)$, contradicting the choice of $T'$.

For a fixed $P\in T$, consider all recorded $Q$ with $w_Q>w_P$
for which $\widehat\phi_{Qj}$ and $\widehat\phi_{Pj}$ have intersecting
supports. For any such $Q$, we have
\[
 |\rho_{Qj}-\rho_{Pj}|\le\frac{0.4(w_Q+w_P)}{|b_j|}<w_Q/2.
\]
By \eqref{eq:disjoint}, all the intervals $I_Q$ lie outside $J_T$.
Furthermore, these intervals are pairwise disjoint. Indeed, for
a fixed width, the separation of the centers allows only one
frequency box. For $w_{Q'}>w_Q$, we have
$|\rho_{Q'j}-\rho_{Qj}|<(w_{Q'}+w_Q)/2<w_{Q'}$, so
\eqref{eq:disjoint} applies to $Q$ and $Q'$.

\proofstep{4}{The absolute Gram sum and the packing estimate}
For the fixed pass, let $V=\sum_T\sum_{P\in T}a_{Pj}\phi_{Pj}$.
By \eqref{eq:qualify}, we have
\begin{equation}\label{eq:dual-lower}
 \frac{\lambda^2}{4}\sum_T |J_T|\le
 \mathcal E:=\sum_T\sum_{P\in T}|a_{Pj}|^2=\langle f_j,V\rangle .
\end{equation}
Moreover, $\sum_{P\in T}|a_{Pj}|^2\le\lambda^2|J_T|$ by the initial
size bound. We first control the Gram sum using only these bounds,
\eqref{eq:single}, and the separation in Step~3.

For $s_Q\le s_P$, integrating the Schwartz estimates at the smaller
scale and retaining twelve powers of spatial decay, we obtain
\[
 |\langle\phi_{Pj},\phi_{Qj}\rangle|
 \lesssim \left(\frac{s_Q}{s_P}\right)^{1/2}
       \left[1+\frac{\dist(I_P,I_Q)}{s_P}\right]^{-12}.
\]
If $s_Q=s_P$, only pairs with the same frequency box can contribute.
Since the time intervals of this length form a grid, the absolute
row and column sums of the corresponding Gram matrix are uniformly
bounded. Hence the sum of the equal-scale terms, with weights
$|a_{Pj}a_{Qj}|$, is dominated by a constant times $\mathcal E$.

Now fix $P\in T$ and sum over all recorded $Q$ with $s_Q<s_P$ and intersecting Fourier supports in coordinate $j$. Since $|a_{Pj}a_{Qj}|\le\lambda^2\sqrt{s_Ps_Q}$ by \eqref{eq:single}, it follows from {\bf Step~3} that
\begin{align*}
 \sum_Q |a_{Pj}a_{Qj}|\,|\langle\phi_{Pj},\phi_{Qj}\rangle|
 &\lesssim\lambda^2\sum_Q s_Q
       \left[1+\frac{\dist(I_P,I_Q)}{s_P}\right]^{-12}
       \\
 &\lesssim\lambda^2\int_{J_T^c}
       \left[1+\frac{\dist(I_P,x)}{s_P}\right]^{-12}\,dx
       \\
 &\lesssim\lambda^2s_P
       \left[1+\frac{\dist(I_P,J_T^c)}{s_P}\right]^{-11},
\end{align*}
where the second inequality used the pairwise disjointness of the
$I_Q$ and the fact that the distance to $I_P$ varies by at most
$s_P$ on each $I_Q$. At any given length $s\le |J_T|$, there are
at most two intervals $I_P$ in $T$ at each distance from $J_T^c$
measured in units of $s$. Summing first over these distances and
then over dyadic $s\le |J_T|$, we obtain a bound of order
$\lambda^2|J_T|$ for the sum over $P\in T$.

Consequently, by symmetry and \eqref{eq:dual-lower}, we have
\[
 \|V\|_2^2
 \le\sum_{P,Q}|a_{Pj}a_{Qj}|\,|\langle\phi_{Pj},\phi_{Qj}\rangle|
 \lesssim\mathcal E+\lambda^2\sum_T|J_T|
 \lesssim\mathcal E,
\]
where the sum is taken over all recorded pairs in the fixed pass.
Restricting both $P$ and $Q$ to a single $T$ in the same argument
gives the bound $\lesssim\lambda^2|J_T|$. These are precisely the
absolute Gram estimates used in \eqref{eq:abgram}. Finally, by
\eqref{eq:dual-lower} and the Cauchy--Schwarz inequality,
$\mathcal E\le\|f_j\|_2\|V\|_2\lesssim\|f_j\|_2\sqrt{\mathcal E}$.
This proves \eqref{eq:packing} upon summing over the two signs.

\proofstep{5}{Summation over the sizes}
Let $(F_1,F_2,F_3)=(\sqrt X,\sqrt Y,1)$. By the assumptions on the
inputs, $\|f_j\|_2\le F_j$ for $j\in\{1,2,3\}$. Starting with a
dyadic $t$ large enough that $S_j(\mathcal P)\le tF_j$ for each
$j$, we apply Step~2 successively to the three coordinates with
$\lambda=tF_j$. By monotonicity, after these three reductions
each size is at most $tF_j/2$, so we may repeat with $t/2$.

At level $t$, by \eqref{eq:packing}, the sum of the top lengths
is $\lesssim t^{-2}$. At the time of each removal, the $j$-size
is at most $\min\{S_j(\mathcal P),tF_j\}$. Thus, using $t$ as the
bound for the third size in \eqref{eq:one-tree}, we obtain
\eqref{eq:mtt} by summing over $t\in2^\Z$. Indeed, by
\eqref{eq:single}, every pair with a nonzero product of
coefficients is eventually removed.
\end{proof}

\subsection{The scalar application of Lemma~\ref{lem:replace}}

\begin{proof}[Proof of Lemma~\ref{lem:rem}]
By \eqref{eq:packet-series} and \eqref{eq:mtt}, it remains to estimate $S_1$ and $S_2$. In what follows, write $B=B_{N+1}$ as in \eqref{eq:parameters}.

\proofstep{1}{Reduction to averages on the ancestor intervals}
For $j\in\{1,2\}$, fix a nonempty signed portion with top $(J,\nu)$
and let $b$ be the maximum of the lengths $s_P$ in this portion.
Let
\[
 F=e(-\nu\,\cdot)f_j 
 \quad \text{ and } \quad
 \widetilde\phi_P=e(-\nu\,\cdot)\phi_{Pj}.
\]
Then $a_{Pj}=\langle F,\widetilde\phi_P\rangle$. Since $b_j=1$,
the definition of the signed portion gives
$10^3\le s_P|\tau_{Pj}-\nu|\le10^5$. Thus, the packets
$\widetilde\phi_P$ satisfy uniform Schwartz estimates after
centering and rescaling. They also satisfy Bessel's inequality
with a uniform constant. Indeed, their Fourier supports at distinct
lengths are disjoint by the factor $2^{50}$ separating the scales.
At a fixed length, the absolute row sums of the Gram matrix are
bounded by spatial decay, since there is at most one packet per
time interval.

We apply Lemma~\ref{lem:replace} with $G=\{0\}$, $R=J$, and
$\mathcal I$ the family of time intervals of this signed portion. On the trivial group,
$\mathcal N_u$ is the absolute value. We claim that, whenever
\eqref{eq:whitney-small} holds with $L_0\ge Z^{10}$,
\begin{equation}\label{eq:sizefromreplace}
 \sum_P |a_{Pj}|^2\lesssim_\eps (BL_0^2+Z^{10})|J|.
\end{equation}
In fact, by Bessel's inequality, \eqref{eq:para-sharp}, and
$\supp F^\sharp\subseteq10BJ$, we obtain
\[
 \sum_P|\langle F^\sharp,\widetilde\phi_P\rangle|^2
 \lesssim\|F^\sharp\|_2^2\lesssim_\eps BL_0^2|J|.
\]
Let $e_P=\langle F-F^\sharp,\widetilde\phi_P\rangle$.
By the uniform supremum bounds for $F$ and $F^\sharp$, we have
$|e_P|\lesssim_\eps\sqrt{s_P}$. Moreover,
$g_{I_P}=\sqrt{s_P}\,\overline{\widetilde\phi_P}$ satisfies
\eqref{eq:dertest} up to a fixed constant. Hence, by
\eqref{eq:replacement-error},
\[
 \sum_P|e_P|^2\lesssim_\eps\sum_P\sqrt{s_P}|e_P|
       \lesssim_\eps Z^{10}|J|.
\]
This proves \eqref{eq:sizefromreplace} with an implicit positive
constant independent of the number of scales.

\proofstep{2}{The intervals of small density}
Let $X_1=X$ and $X_2=Y$. Suppose that $d_{f_j}(I_P)\le d$ throughout
the signed portion, where $d\ge Z^2$. By \eqref{eq:localdensity},
$d_{f_j}(K)\le2d$ for any ancestor $K$ in \eqref{eq:whitney-small}.
Writing $k=|K|$, we obtain, for $|x-c_K|\le Bk$,
\[
 |(\Phi_{k/B^4}*F)(x)|
 \lesssim \frac{B^4}{k}\int_\R
       \left(1+\frac{|x-y|}{k}\right)^{-3}|f_j(y)|\,dy
 \lesssim B^5d,
\]
where the last inequality follows by summing over annuli centered
at $c_K$ starting with the interval of radius $2Bk$. Thus, we
may take $L_0=CB^5d$ in \eqref{eq:sizefromreplace}.

We partition $\mathcal L$ into two families according to which
of $d_f(I)$ and $d_g(I)$ is at most $Z^2$, assigning ties to the
first family. By \eqref{eq:density} and \eqref{eq:sizefromreplace},
in either family $S_j\lesssim_\eps B^6X_j$ for $j\in\{1,2\}$,
with the improved bound $S_j\lesssim_\eps B^6 Z^2$ for the
coordinate defining the family.

\proofstep{3}{The gain for the remaining multiplier}
For $\Lambda_I^{\mathrm{rem}}$, Step~2 gives $S_2\lesssim_\eps B^6Y$.
To obtain the factor $t_N$ in the estimate of $S_1$, fix $j=1$ in
Step~1. Let $K$ be any ancestor in \eqref{eq:whitney-small},
$k=|K|$, and $I_P\subseteq K$ a time interval of the given portion.
We claim that
\[
 \dist(\nu,W_{w_N}(\gamma^N_{D^*(I_P)}))>2B^6/k .
\]
Otherwise, choose a word at distance at most $2B^6/k$ from $\nu$.
On the level-$N$ component $C$ of $I_P$, let $\omega$ be the
corresponding corrected frequency. Since $w_N\le c_N$, this
frequency belongs to $W_{c_N}(\lambda_C')$. At the point $u$
used to retain $P$ in Subsection~\ref{sec:packet-start}, by
\eqref{eq:nxsep} and the definition of the signed portion we have,
with $s=s_P$,
\[
 s|u_1/s-\omega|
 \le 0.4+10^5+2B^6+\Gamma^{-200}<5B_N ,
\]
where $b_C$ is the largest contributing length in $C$ and we
used $s\le k$, $s\le b_C$, and $B_N=B^{10}$.
By the property of \eqref{eq:q} on the support of
$\widehat\psi(-\sum_j u_j)m_0(u_1-u_2)$, this implies
$Q_s^N(u/s)=1$, contrary to $D_I(u)\ne0$ for $I=I_P$.

For $|x-c_K|\le Bk$, let
\[
 z(y)=k\Phi_{k/B^4}(x-y)e(-\nu y).
\]
At level $N$, we take $h_0=1$, $L=B$, and $\kappa=(-\nu)$ in
Lemma~\ref{lem:select}. The Schwartz decay of $\Phi$ gives
\eqref{eq:envelope} for $B$ sufficiently large, and
$\supp\widehat z\subseteq-\nu+[-8B^4/k,8B^4/k]$ gives
\eqref{eq:testwords}. Since $8B^4<B^6$ and the word set is
symmetric, the claim also gives \eqref{eq:testgap}. It follows from \eqref{eq:small-test} that
\[
 |(\Phi_{k/B^4}*F)(x)|=\frac1k\left|\int_\R f(y)z(y)\,dy\right|
 \le t_NX .
\]
Thus, we may take $L_0=t_NX\ge Z^2$ in \eqref{eq:sizefromreplace},
which yields $S_1\lesssim_\eps B^6t_NX$.

\proofstep{4}{Conclusion}
For each family, write the bounds obtained in Steps~2 and~3 as
$S_j\lesssim_\eps B^6d_j$ for $j\in\{1,2\}$. Let
\[
 a=\min_{j=1,2}\frac{d_j}{\sqrt{X_j}}
 \quad \text{ and } \quad
 b'=\max_{j=1,2}\frac{d_j}{\sqrt{X_j}} .
\]
After extracting the factor $\sqrt Z$ in \eqref{eq:mtt}, the summand
is bounded, up to an implicit positive constant, by $t$ for
$t\le B^6a$, by $B^6a$ for $B^6a<t\le B^6b'$, and by
$B^{12}ab'/t$ for $t>B^6b'$. Summing these three bounds yields
\[
 \sum_{P\in\mathcal P}s_P^{-1/2}\prod_{j=1}^3|a_{Pj}|
 \lesssim_\eps B^6\sqrt Z\,a[1+\log(b'/a)] .
\]
For the two families in Step~2, $\sqrt Z\,a\le Z^2$. For the
remaining multiplier, $\sqrt Z\,a\le t_N X\sqrt Y=Z$ by
\eqref{eq:parameters}. Moreover, since $Z^2\le d_j\le1$ and
$X_j\ge Z$, we have $1+\log(b'/a)\lesssim_\eps B$.
The implicit positive constants are independent of the finite
subcollection $\mathcal P$. Taking the supremum over all such
subcollections and summing over the finitely many classes and
the weights $d_n^3$ in \eqref{eq:packet-series}, we obtain the
desired estimate from $B\le\Gamma$.
\end{proof}

\section{Summing over nested components}\label{sec:nonexc}

In this section, we estimate the first $N$ terms in \eqref{eq:sumidentity}.
By Lemma~\ref{lem:rem}, these are the remaining terms in the proof of
Proposition~\ref{prop:nx}.

We fix a level $i\in\{1,\ldots,N\}$ and one of the three grids in
Section~\ref{sec:select}. We shall prove that
\begin{equation}\label{eq:nxgoal}
 \sum_C\left|\sum_{I\in C}\Lambda_I[\mathcal R_{i-1,s}Q_s^i]\right|
 \lesssim_{N,\eps}\Gamma^{C_\circ} Zt_{i-1}t_i^{-1}.
\end{equation}
Here and below, the sum over $C$ is taken over the components at
level $i$ in the fixed grid, and $s=|I|$ in each summand.

\subsection{A moment estimate on the component trees}

In this subsection, we bound the sum of the square-function norms
weighted by top lengths and the total length of tops whose norms exceed
a threshold.

Let $(f_*,X_*)$ be either $(f,X)$ or $(g,Y)$, and let $F_C$ be
the corresponding function in \eqref{eq:fc}. Let
$T_0=\lceil\frac{10^6}{\eps^2}\rceil$.
For any component $C$, we consider a kernel $K$ of the form
\begin{align}
 K(v)&=K^0(v+\ell),\qquad |\ell|\le\Gamma^2,\qquad
 \supp\widehat K^0\subseteq\{w:1\le|w|\le200B_i\},\notag\\
 &\max_{0\le j\le2}\sup_{v\in\R}(1+|v|)^{2T_0}
                   |(K^0)^{(j)}(v)|\le1,\label{eq:nxkern}
\end{align}
where $K^0\in\mathcal S(\R)$. Both $K^0$ and $\ell$ may depend on
$C$, and are fixed throughout the scales of $C$. Let
$K_s(x)=s^{-1}K(x/s)$ and, for any $s\in2^\Z$, let
\[
 E_{C,s}=\bigcup_{\genfrac{}{}{0pt}{}{I\in C}{|I|=s}}
              \{x\in\R:|x-c_I|\le3\Gamma^2s\}.
\]
We define
\begin{equation}\label{eq:nxalpha}
 \alpha_C=|T_C|^{-1/u}
 \left\|\left(\sum_s\1_{E_{C,s}}|K_s*_x F_C|^2\right)^{1/2}
       \right\|_{L^u(dx\,dz)}.
\end{equation}
Here $dz$ denotes the Haar probability measure on $G_C$.

We may replace any component by a collection of pairwise disjoint
subtrees, each consisting of a node and all its descendants in
that component.
On each subtree we keep the original function $F_C$, the corrected
list, and the two lengths $a_C$ and $b_C$. Here $a_C$ and
$b_C$ are the smallest and largest lengths, respectively, of
the contributing intervals in the original component $C$.
In \eqref{eq:nxalpha} we use the top of the subtree and only the
intervals $I$ assigned to its nodes. We omit subtrees without
contributing intervals. Since the new tops in any one component
are disjoint, \eqref{eq:nxdepth} still holds. Moreover, the lists
along each path are still nested before correction.

\begin{lemma}\label{lem:nxsquare}
Let $(f_*,X_*)$ be either $(f,X)$ or $(g,Y)$, and let $\alpha_C$ be
given by \eqref{eq:nxalpha} for a collection of components or
subtrees as above. Then the following estimates hold.
\begin{enumerate}[\normalfont(i)]
\item
\begin{equation}\label{eq:nxsquare}
 \sum_C |T_C|\alpha_C\lesssim_{N,\eps}
       \Gamma^{C_\circ}t_i^{-1}X_* .
\end{equation}
\item For any $\lambda\in[\Gamma^{-T_0},\infty)$,
\begin{equation}\label{eq:nxsub}
 \lambda^2\sum_{C:\,\alpha_C\ge\lambda}|T_C|
 \lesssim_{N,\eps}\Gamma^{C_\circ} X_*^2 .
\end{equation}
\end{enumerate}
The implicit positive constants depend only on $N$, $\eps$, and the
fixed cutoffs, and $C_\circ$ is an absolute positive constant.
\end{lemma}

\begin{proof}
Recall that $p=2\lceil\frac{1}{10\eps}\rceil$, $u=\frac{1}{1-\eps}$,
and $q=u'=\frac{1}{\eps}$, so that $2p<q$.

\proofstep{1}{Square functions and duality}
Let $L$ be a kernel on $\R$ such that
$\int_\R L=0$ and $|L^{(j)}(x)|\le A_L(1+|x|)^{-6}$ for
$j\in\{0,1,2\}$. Let $L_s(x)=s^{-1}L(x/s)$. For any
$v\in(1,\infty)$, any compact torus $G$, and any
$U\in L^v(\R\times G)$, we have
\begin{equation}\label{eq:mixed-global}
 \left\|\left(\sum_s|L_s*_x U|^2\right)^{1/2}\right\|_v
       \lesssim_v A_L\|U\|_v
\end{equation}
with the implicit positive constant independent of $G$ and of the
set of dyadic scales. By homogeneity, we may assume $A_L=1$.
For any finite set of dyadic scales and signs $\epsilon_s\in\{-1,1\}$,
the decay bounds for $L$ give
\[
 \left|\sum_s\epsilon_s L_s^{(j)}(x)\right|
 \lesssim\sum_{s\le|x|}\frac{s^{5-j}}{|x|^6}
       +\sum_{s>|x|}s^{-1-j}
 \lesssim |x|^{-1-j}
 \qquad(x\ne0,\ j\in\{0,1\}).
\]
By cancellation and integration by parts, we obtain
$|\widehat L(\xi)|\lesssim\min\{|\xi|,|\xi|^{-1}\}$ for $\xi\ne0$.
Thus, for $\xi\ne0$ the multiplier of the signed sum satisfies
\[
 \left|\sum_s\epsilon_s\widehat L(s\xi)\right|
 \lesssim\sum_{s|\xi|\le1}s|\xi|
        +\sum_{s|\xi|\in(1,\infty)}\frac{1}{s|\xi|}
 \lesssim 1.
\]
For $\xi=0$, the multiplier vanishes by cancellation. By
Plancherel's theorem and the Calder\'on--Zygmund theorem on
$\R$, the signed convolutions are uniformly bounded on $L^v(\R)$.
Using Khintchine's inequality and Fubini's theorem, we obtain
\eqref{eq:mixed-global}.

For any interval $J$ and any bounded $U$ on $\R\times G$, we
also have
\begin{equation}\label{eq:boundedlocal}
 \left\|\1_J\left(\sum_{s\le|J|}|L_s*_x U|^2\right)^{1/2}\right\|_v
 \lesssim_v A_L\|U\|_\infty |J|^{1/v}.
\end{equation}
By \eqref{eq:mixed-global} with $\1_{3J}U$, we obtain
\[
 \left\|\left(\sum_s|L_s*_x(\1_{3J}U)|^2\right)^{\frac{1}{2}}\right\|_v
 \lesssim_v A_L\|U\|_\infty |J|^{\frac{1}{v}}.
\]
For $x\in J$ and $s\le|J|$, the decay bound for $L_s$ gives
\[
 |L_s*_x(\1_{(3J)^c}U)(x,z)|
 \le \frac{A_L\|U\|_\infty}{s}
      \int_{|x-y|\ge|J|}\left(1+\frac{|x-y|}{s}\right)^{-6}\,dy
 \lesssim A_L\|U\|_\infty\left(\frac{s}{|J|}\right)^5.
\]
By $\sum_{s\le|J|}(\frac{s}{|J|})^{10}\lesssim1$ and the bound
for $\1_{3J}U$, we obtain \eqref{eq:boundedlocal}. By \eqref{eq:nxkern}, we
obtain the kernel bounds for $L=K$ with
$A_L\lesssim(1+|\ell|)^6\lesssim\Gamma^{12}$.
Since $E_{C,s}\subseteq T_C$ and $\|F_C\|_\infty\lesssim_N1$,
from \eqref{eq:boundedlocal} with $J=T_C$ and $v=u$ it follows
that $\alpha_C\lesssim_{N,\eps}\Gamma^{12}$.

Fix $C$ and write $T=T_C$ and $a=a_C$. By the duality of
$L^u(\R\times G_C;\ell^2)$ and $L^q(\R\times G_C;\ell^2)$,
there exist functions $a_s$ supported in $E_{C,s}\times G_C$
such that
\begin{align*}
 \left\|\left(\sum_s|a_s|^2\right)^{1/2}\right\|_q
       &\le |T|^{1/q},\\
 \sum_s\int_\R\int_{G_C}a_s(x,z)(K_s*_x F_C)(x,z)\,dz\,dx
       &=\alpha_C|T|.
\end{align*}
For any $s$ with $a_s\ne0$, we have $s\ge a$. Hence, by
\eqref{eq:nxkern} and $\widehat\phi=1$ on $[-200,200]$, we have
$K_s*\phi_{a/B_i}=K_s$. Let
\[
 J_s(y,z)=\int K_s(x-y)a_s(x,z)\,dx,\qquad
 Z_{C,s}(y)=\int_{G_C}J_s(y,z)P_C(z-\rho_C(y))\,dz .
\]
Using \eqref{eq:fc} and Fubini's theorem, we conclude that
\[
 \alpha_C|T_C|=\int_\R f_*(y)\sum_s Z_{C,s}(y)\,dy.
\]
For almost every $z\in G_C$, the Fourier transform of
$J_s(\cdot,z)$ is supported in $\{\xi:1/s\le|\xi|\le200\Gamma/s\}$.
Expanding $P_C$ and using the symmetry of $W_{2D_i}(\lambda_C')$,
we therefore obtain
\begin{equation}\label{eq:nxspec}
 \supp\widehat Z_{C,s}
 \subseteq W_{2D_i}(\lambda_C')+
           \{\xi:1/s\le|\xi|\le200\Gamma/s\}.
\end{equation}

\proofstep{2}{Maximal partial sums within one component}
We order the scales from the largest to the smallest and claim
that
\begin{equation}\label{eq:nxmax}
 \left\|\sup_{s_0}\left|\sum_{s\ge s_0}Z_{C,s}\right|\right\|_q
 \lesssim_{N,\eps}\Gamma^{C_\circ} |T|^{1/q}.
\end{equation}
By \eqref{eq:mixed-global} and duality,
\[
 \left\|\sum_s\epsilon_sJ_s\right\|_q
 \lesssim_\eps\Gamma^{12}|T|^{1/q}
 \quad\text{for any choice of signs }\epsilon_s\in\{-1,1\}.
\]
By Khintchine's inequality, the same bound holds for the $L^q$
norm of the square function of $J_s$. To estimate the partial sum
over $s\ge s_0$, we apply to $\sum_sJ_s$ a smooth Fourier cutoff
in the first variable which equals one on $|\xi|\le200\Gamma/s_0$
and vanishes for $|\xi|\ge400\Gamma/s_0$. By the Fourier support
of $J_s(\cdot,z)$, the cutoff reproduces every term with $s\ge s_0$.
The only other terms which can contribute satisfy
$s_0/(400\Gamma)\le s<s_0$. Since the cutoff is a dilation of a
fixed function, we have
\[
 \sup_{s_0}\left|\sum_{s\ge s_0}J_s\right|
 \lesssim\mathcal M\left(\left|\sum_sJ_s\right|\right)
        +\log(2\Gamma)\mathcal M\left(\sup_s|J_s|\right),
\]
where $\mathcal M$ acts on the first variable. It follows from
the maximal inequality that the $L^q$ norm of the left-hand side
is $\lesssim_\eps\Gamma^{12}\log(2\Gamma)|T|^{1/q}$.

To pass from $J_s$ to $Z_{C,s}$, we use the following observation.
For any finite family $b_j$ whose Fourier transforms in the first
variable are supported in $[-200\Gamma/a,200\Gamma/a]$, we have
\begin{equation}\label{eq:nxeval}
 \left\|\int P_C^+(z-\rho_C(y))\sup_j|b_j(y,z)|\,dz\right\|_{L^q_y}
 \lesssim_{N,q} \|\sup_j|b_j|\|_{L^q(dy\,dz)}.
\end{equation}
Let $r=\frac{a}{200\Gamma}$ and $p_{0,r}(x)=r^{-1}p_0(\frac{x}{r})$,
where $p_0$ is the multiple of $w(x)+w(x-\frac12)$ constructed in
Subsection~\ref{lem:near}. Since $p_0(x)\gtrsim(1+|x|)^{-2}$, the
absolute value of a fixed Schwartz reproducing kernel at scale
$r$ for the $b_j$ is bounded by a constant times $p_{0,r}$.
Taking the supremum over $j$ after convolution, we obtain
\[
 \left(\sup_j|b_j|\right)^q\lesssim_q
 p_{0,r}*_y\left(\sup_j|b_j|\right)^q.
\]
Since $\int_{G_C}P_C^+\lesssim_N1$, using this convolution bound
and Fubini's theorem, we obtain that the $q$th power of the
left-hand side of \eqref{eq:nxeval} is bounded by a constant
depending only on $N$ and $q$ times
\[
 \int_\R\int_{G_C} \left(\sup_j|b_j(x,z)|\right)^q
 \left[\int_\R p_{0,r}(y-x)P_C^+(z-\rho_C(y))\,dy\right]dz\,dx.
\]
By \eqref{eq:nxsep}, the inner integral reduces to the contribution
of the constant character, since $r\Gamma^{200}/a>1$.
This proves \eqref{eq:nxeval}. Applying \eqref{eq:nxeval} to
$b_{s_0}=\sum_{s\ge s_0}J_s$ and using $|P_C|\le P_C^+$, we obtain
\eqref{eq:nxmax} with $\Gamma^{14}$ in place of
$\Gamma^{C_\circ}$.

\proofstep{3}{The error of spatial localization}
For any scale between the top and the bottom of $C$, let
$A_{C,s}$ be the union of \emph{all} atoms of $C$ at
parameter $s$. In particular, we include the atoms to which no
interval is assigned, so that $A_{C,\frac{s}{2}}\subseteq A_{C,s}$.

Recall that $l_s=64\Gamma^8s$. For any $s$, let
\[
    w_s(y)=\sum_{\xi\in\partial A_{C,s}}(1+|y-\xi|/l_s)^{-4}.
\]
We claim that
\begin{equation}\label{eq:nxboundary}
           \left\|\sum_s w_s\right\|_v\lesssim_v |T|^{1/v}
                  \qquad (1<v<\infty).
\end{equation}
Indeed, for any $\xi\in\partial A_{C,s}$ in the interior of $T$,
consider the adjacent atom of length $l_s$ on the side of $\xi$
outside $A_{C,s}$. Let $J$ be its largest ancestor in $T$ missing
from the component. This $J$ cannot contain an atom of $A_{C,s}$,
since $J$ would then lie on the path from that atom to $T$.
Thus, $\xi$ is also an endpoint of $J$. Let $J_{s,\xi}$ be
the subinterval of $J$ consisting of points at distances between
$l_s/4$ and $l_s/2$ from $\xi$. The intervals $J_{s,\xi}$ are
pairwise disjoint up to their endpoints. In fact, the maximal
missing atoms are disjoint, the two endpoints of a fixed $J$ use
different halves of $J$, and the distance intervals for a fixed
endpoint have disjoint interiors. For the endpoints of $T$, we
obtain a second such family by taking $J=T$.

For any $x\in J_{s,\xi}$, the interval centered at $\xi$
of radius $2^k l_s$ is contained in the interval centered at $x$
of radius $2^{k+1}l_s$, for $k\ge0$. By this containment and
$|J_{s,\xi}|=\frac{l_s}{4}$, for any nonnegative $g_0\in L^{v'}(\R)$
we obtain
\begin{align*}
 \int_\R\left(1+\frac{|y-\xi|}{l_s}\right)^{-4}g_0(y)\,dy
 &\lesssim\sum_{k\ge0}2^{-4k}
                \int_{|y-\xi|\le2^k l_s}g_0(y)\,dy\\
 &\lesssim l_s\sum_{k\ge0}2^{-3k}\inf_{J_{s,\xi}}\mathcal M g_0
 \lesssim\int_{J_{s,\xi}}\mathcal M g_0(x)\,dx .
\end{align*}
Summing over the two families and applying H\"older's inequality
and the maximal inequality, we obtain
\eqref{eq:nxboundary} by duality.

For $y\notin A_{C,s}$ and $x\in E_{C,s}$, let
$R=1+\frac{|x-y|}{s}$, and let $\xi$ be a point of
$\partial A_{C,s}$ nearest to $y$. By the choice of $D^*(I)$
in Section~\ref{sec:select}, $R\ge4\Gamma^8$. Since
$|y-\xi|\le|x-y|$ and $l_s\ge s$, and since $x\in T$ and $s\le |T|$,
we obtain
\begin{align*}
 R^{-4}&\le\left(1+\frac{|y-\xi|}{l_s}\right)^{-4}\le w_s(y),\\
 R^{-4}&\le\left(1+\frac{\dist(y,T)}{|T|}\right)^{-4},\\
 R^{10-2T_0}&\le(4\Gamma^8)^{10-2T_0}\le\Gamma^{-3T_0}.
\end{align*}
Since $R\ge4\Gamma^8$ and $|\ell|\le\Gamma^2$, we have
$1+|\frac{x-y}{s}+\ell|\ge\frac{R}{2}$. By \eqref{eq:nxkern}
and the preceding inequalities, we obtain
\[
 |K_s(x-y)|\lesssim_\eps \frac{R^{-2T_0}}{s}
 \le \Gamma^{-3T_0}w_s(y)
       \left(1+\frac{\dist(y,T)}{|T|}\right)^{-4}\frac{R^{-2}}{s}.
\]

Let $\mathcal M_{\ge a}$ denote the centered maximal operator with
radii at least $a$, and let
$\mathfrak b(y,z)=\mathcal M_{\ge a}(\sup_j|a_j(\cdot,z)|)(y)$.
For a scale $s\ge a$, by summing over the annuli about $y$ we obtain
\[
 \int_{E_{C,s}}\frac{R^{-2}}{s}|a_s(x,z)|\,dx
 \lesssim\sum_{k\ge0}\frac{2^{-k}}{2^{k+1}s}
                   \int_{|x-y|\le2^ks}|a_s(x,z)|\,dx
 \lesssim\mathfrak b(y,z).
\]
Using these two estimates in the definitions of $J_s$ and
$Z_{C,s}$, and using $|P_C|\le P_C^+$, we obtain
\[
 \1_{A_{C,s}^c}(y)|Z_{C,s}(y)|
 \lesssim_{N,\eps}\Gamma^{-3T_0}w_s(y)
 \left(1+\frac{\dist(y,T)}{|T|}\right)^{-4}
 \int_{G_C}P_C^+(z-\rho_C(y))\mathfrak b(y,z)\,dz .
\]

Since $r\le a$, we have $\mathfrak b(y,z)\le2\mathfrak b(x,z)$
whenever $|y-x|\le r$. Thus,
$\mathfrak b^q\lesssim_q p_{0,r}*_y\mathfrak b^q$. Using this
convolution bound in the proof of \eqref{eq:nxeval}, we obtain
\[
 \left\|\int_{G_C}P_C^+(z-\rho_C(y))\mathfrak b(y,z)\,dz\right\|_{L^q_y}
 \lesssim_{N,q}\|\mathfrak b\|_{L^q(dy\,dz)}
 \lesssim_{N,\eps}|T|^{\frac1q},
\]
where the last inequality used the maximal inequality and the
choice of $a_s$.
For $y\in2^{j+1}T\setminus2^jT$ with $j\ge1$, we have
$\dist(y,T)\ge\frac{2^j-1}{2}|T|$, so
$(1+\frac{\dist(y,T)}{|T|})^{-4}\lesssim 2^{-4j}$.
By H\"older's inequality and \eqref{eq:nxboundary}, with
$\frac{1}{v}=\frac{1}{2p}-\frac{1}{q}$ for the $L^{2p}$ bounds
and $v=q'$ for the $L^1$ bound, we obtain
\begin{align}
 \left\|\sum_s\1_{A_{C,s}^c}|Z_{C,s}|\right\|_{2p}
 &\lesssim_{N,\eps}\Gamma^{-3T_0}|T|^{\frac{1}{2p}},\notag\\
 \left\|\sum_s\1_{A_{C,s}^c}|Z_{C,s}|\right\|_1
 &\lesssim_{N,\eps}\Gamma^{-3T_0}|T|,\notag\\
 \left\|\sum_s\1_{A_{C,s}^c}|Z_{C,s}|\right\|_{L^{2p}(2^{j+1}T\setminus2^jT)}
 &\lesssim_{N,\eps}2^{-4j}\Gamma^{-3T_0}|T|^{\frac{1}{2p}}
 \qquad(j\ge1).
 \label{eq:nxtail}
\end{align}
Since $A_{C,s}\subseteq T$, on these annuli we have
$\sup_{s_0}|\sum_{s\ge s_0}Z_{C,s}|
\le\sum_s\1_{A_{C,s}^c}|Z_{C,s}|$. Thus, the last estimate in
\eqref{eq:nxtail} also bounds the maximal sum in \eqref{eq:nxmax}.

\proofstep{4}{Cancellation between nested components}
Let $\mathcal A$ be a subfamily whose tops lie in a given atom
$T'$ and have overlap at most $m$, where $1\le m\le M_*$.
We now prove that
\begin{equation}\label{eq:nxmoment}
 \left\|\sum_{C\in\mathcal A}\sum_s
             \1_{A_{C,s}}Z_{C,s}\right\|_p
       \lesssim_{N,\eps}\Gamma^{C_\circ} \sqrt m\, |T'|^{1/p}.
\end{equation}
We group the dyadic scales by the residue of $\log_2 s$ modulo
$\lceil\log_2(1000p\Gamma)\rceil$. Thus, any two distinct scales
in the same class differ by a factor of at least $1000p\Gamma$.
We first restrict the sum to one class. The estimates in
Steps~2 and~3 still hold after setting $a_s=0$ at the omitted scales.

We order the tops in $\mathcal A$ by inclusion and call the
number of tops containing $T_C$, including $T_C$ itself, the
depth of $C$. The depth is at most $m$, and the tops at any
given depth are disjoint. Let $S_0=0$ and
\[
 W_C=\sum_s\1_{A_{C,s}}Z_{C,s},\qquad
 W_j=\sum_{\mathrm{depth}(C)=j}W_C,\qquad S_j=\sum_{k\le j}W_k .
\]
At any point of $T_C$ the nesting of $A_{C,s}$ implies that
the retained scales form an initial segment in decreasing order.
Hence, by \eqref{eq:nxmax}, H\"older's inequality, and disjointness
at depth $j$, we obtain
\[
 \|W_j\|_p^p=\sum_{\mathrm{depth}(C)=j}\|W_C\|_p^p
 \lesssim_{N,\eps}\Gamma^{14p}\sum_{\mathrm{depth}(C)=j}|T_C|
 \le \Gamma^{14p}|T'|.
\]
To apply Lemma~\ref{lem:power}, it remains to control the terms
linear in $W_j$ in the expansion of
$|S_{j-1}+W_j|^p-|S_{j-1}|^p$.

Fix $C$ at depth $j$. An atom of a strict ancestor component
meeting $T_C$ must strictly contain $T_C$. Indeed, the path to
an atom contained in $T_C$ would pass through $T_C$, which
belongs to $C$.
Thus, for any strict ancestor $C'$ in $\mathcal A$, the scales
$\tau$ with $T_C\subseteq A_{C',\tau}$ form a single initial
segment independent of the point in $T_C$. Define on $\R$
\[
 V_C=\sum_{\genfrac{}{}{0pt}{}{C'\in\mathcal A}{T_C\subsetneqq T_{C'}}}
          \ \sum_{\tau:\,T_C\subseteq A_{C',\tau}} Z_{C',\tau}.
\]
Then $S_{j-1}=V_C$ on $T_C$.

Since the ancestor atoms strictly contain $T_C$, it follows that
any scale $\tau$ in $V_C$ is larger than any scale $s$ contributing
to $W_C$. By the separation within the residue class, we obtain
$\tau\ge1000p\Gamma s$. At such a scale, $Z_{C',\tau}$ may also
involve intervals on other branches of $C'$. All these branches
use the same corrected list, and $\tau\le b_{C'}$ whenever
$Z_{C',\tau}\ne0$. Terms with $E_{C',\tau}=\emptyset$ vanish.

We claim that
\[
 \int_\R |V_C(y)|^{p-2}\overline{V_C(y)}Z_{C,s}(y)\,dy=0 .
\]
Since $p$ is even, the integrand is a product of $Z_{C,s}$ and
$p-1$ factors equal to $V_C$ or $\overline{V_C}$. By expanding
these factors into their individual scales and using \eqref{eq:nxspec},
we find that any frequency in a term of the expansion is a sum
of $p$ centers and $p$ offsets.
By \eqref{eq:nxsep} on $C'$,
replacing an earlier center in $W_{2D_i}(\lambda_{C'}')$ by
the corresponding uncorrected word introduces an error of at
most $\Gamma^{-200}/\tau$. For the current center the analogous
error is at most $\Gamma^{-200}/s$. By insertion of zeros, each
uncorrected list along the path embeds in the uncorrected list
of $C$. Hence, the signed sum of the uncorrected words is a
single word with coefficients bounded in modulus by $2pD_i$.
Correcting this word on $C$ introduces an additional error of
at most $\Gamma^{-200}/s$. By \eqref{eq:nxsep}, the resulting
word is zero or has modulus at least $\Gamma^{200}/a_C$.

Using $\tau\ge1000p\Gamma s$ in these estimates, we obtain
\[
 \frac{(p+1)\Gamma^{-200}}{s}
 \quad\text{and}\quad
 \frac{1}{5s}
\]
as upper bounds for the total error in the centers and the modulus
of the sum of the earlier offsets, respectively.
If the corrected word is zero, the current offset has modulus
at least $1/s$, which exceeds the sum of these two bounds.
If the word is nonzero, its modulus is at least
$\Gamma^{200}/s$, whereas the sum of all offsets has modulus
at most $(200\Gamma+1)/s$. In either case, the Fourier support
of the product excludes zero. This proves the claim, since all
the functions involved are finite sums of modulations of
Schwartz convolutions of compactly supported integrable functions.

\proofstep{5}{Summation of the localization errors}
Since $S_{j-1}=V_C$ on $A_{C,s}\subseteq T_C$, the preceding
vanishing integral gives
\[
 \int_{A_{C,s}} |S_{j-1}|^{p-2}\overline{S_{j-1}} Z_{C,s}
 =-\int_{A_{C,s}^c}|V_C|^{p-2}\overline{V_C} Z_{C,s}.
\]
To estimate the integral over the complement, let
\[
 O_1=\sum_{C\in\mathcal A}\sup_{s_0}
                       \left|\sum_{s\ge s_0}Z_{C,s}\right|,\qquad
 O_2=\sum_{C\in\mathcal A}\sum_s\1_{A_{C,s}^c}|Z_{C,s}|.
\]
Then $|V_C|\le O_1$ on $\R$. We claim that
\begin{equation}\label{eq:nxerrors}
  \|O_1\|_p\lesssim\Gamma^{C_\circ} m|T'|^{1/p},\qquad
  \|O_2\|_p\lesssim\Gamma^{-3T_0}m|T'|^{1/p}.
\end{equation}
Indeed, let $h_C$ denote the summand corresponding to $C$ in
either $O_1$ or $O_2$, with $A=\Gamma^{14}$ or
$A=\Gamma^{-3T_0}$, respectively. By \eqref{eq:nxmax} and
\eqref{eq:nxtail}, we obtain
\begin{align*}
 \|h_C\|_{L^{2p}(2T_C)}
 &\lesssim_{N,\eps} A|T_C|^{\frac{1}{2p}},\\
 \|h_C\|_{L^{2p}(2^{k+1}T_C\setminus2^kT_C)}
 &\lesssim_{N,\eps} 2^{-4k}A|T_C|^{\frac{1}{2p}}
 \qquad(k\ge1).
\end{align*} For any nonnegative
$g_0\in L^{p'}(\R)$, by H\"older's inequality on these sets,
we conclude that
\[
 \int_\R h_C g_0
 \lesssim_{N,\eps} A\sum_{k\ge0} 2^{-4k+\frac{k}{(2p)'}}
    \int_{T_C}[\mathcal M(g_0^{(2p)'})]^{\frac{1}{(2p)'}}
 \lesssim A\int_{T_C}[\mathcal M(g_0^{(2p)'})]^{\frac{1}{(2p)'}}.
\]
Since $(2p)'<p'$, by the maximal inequality and the disjointness
of the tops at any given depth, the sum of the left-hand sides
at that depth is $\lesssim_{N,\eps} A|T'|^{1/p}\|g_0\|_{p'}$.
Summing over at most $m$ depths proves \eqref{eq:nxerrors}.

Consequently, for any $h\le m$, by H\"older's inequality we have
\begin{align*}
 \left|\sum_{j=1}^h p\,\operatorname{Re}
      \int_\R |S_{j-1}|^{p-2}\overline{S_{j-1}} W_j\right|
 &\le p\int_\R O_2 O_1^{p-1}\\
 &\lesssim_{N,\eps}\Gamma^{-3T_0+14(p-1)}m^p|T'|
 \lesssim_{N,\eps}|T'|.
\end{align*}
In the last inequality we used
$m\le M_*\lesssim\Gamma^{23+2/\eps}$,
$p=2\lceil(10\eps)^{-1}\rceil$, and $T_0=\lceil10^6/\eps^2\rceil$.
Applying Lemma~\ref{lem:power} together with the bound for
$\|W_j\|_p$ in Step~4, we obtain
\[
 \left\|\sum_j W_j\right\|_p
 \lesssim_{N,\eps}(1+\Gamma^{14}\sqrt m)|T'|^{1/p}.
\]
Summing over the $O_\eps(\log(2\Gamma))$ residue classes gives
\eqref{eq:nxmoment}.

\proofstep{6}{The two estimates for the tops}
For a subfamily $\mathcal A$ of overlap at most $m$, let $U$
be the union of its maximal tops and let
$L=\sum_{C\in\mathcal A}|T_C|$. Applying \eqref{eq:nxmoment}
under each maximal top and summing the $p$th powers, we obtain
the same estimate with $|U|$ in place of $|T'|$. The sum in
\eqref{eq:nxmoment} is supported in $U$. By the pairing in
Step~1, H\"older's inequality, $|f_*|\le1$, and the $L^1$
estimate in \eqref{eq:nxtail}, we conclude that
\begin{equation}\label{eq:pairtops}
 \sum_{C\in\mathcal A}\alpha_C|T_C|
 \lesssim_{N,\eps}\Gamma^{C_\circ}\sqrt m
       \left(\int_U|f_*|\right)^{1-1/p}|U|^{1/p}
       +\Gamma^{-3T_0}L .
\end{equation}
To prove \textup{(i)}, we take the whole family in
\eqref{eq:pairtops}. Then $m=M_*$, $L\le M_*|U_0|$, and
$\int_U|f_*|\le X_*$. Since $X_*\ge Z$, $1/p\le5\eps$, and
$\Gamma\ge Z^{-\eps}$, by \eqref{eq:rootlength}, we have
\[
 (|U_0|/X_*)^{1/p}\lesssim(\Gamma^8 Z^{-3})^{1/p}
 \lesssim\Gamma^{C_\circ}.
\]
Using $\sqrt{M_*}\lesssim\Gamma^{23/2}t_i^{-1}$ and
$\Gamma^{-3T_0}M_*|U_0|\lesssim X_*$, we now obtain
\eqref{eq:nxsquare}.

To prove \textup{(ii)}, retain only the members with $\alpha_C\ge\lambda$.
We may assume that the resulting family is nonempty. Let
\[
 D_\lambda=\max_{T'}\frac1{|T'|}\sum_{T_C\subseteq T'} |T_C|,
 \qquad m=\min(M_*,\lceil 2D_\lambda\rceil),
\]
where the maximum is taken over all tops of the family.

In the whole family or in the family under any given top, we
count the depths starting at one at the respective maximal tops.
In either case, retaining the first $m$ depths preserves at least
half of the total length $L$ of the family under consideration.
Indeed, if depth $m+1$ occurs, then $m=\lceil2D_\lambda\rceil$.
By counting the ancestors of its disjoint tops, we see that their
total length is at most $L/(m+1)$. Hence, by the definition of
$D_\lambda$, the sum of the lengths omitted is at most
$D_\lambda L/(m+1)\le L/2$.

Let $T'$ be a maximizing top. Since at least one good interval
contributes to its component, by \eqref{eq:witness} and
\eqref{eq:density} we have $\int_{T'}|f_*|\lesssim X_*|T'|$.
Applying \eqref{eq:pairtops} to the retained depths under $T'$
and using $\Gamma^{-3T_0}\le\lambda\Gamma^{-2T_0}$, we find that
\[
 \lambda D_\lambda |T'|
 \lesssim_{N,\eps}\Gamma^{C_\circ}\sqrt m\,X_*^{1-1/p}|T'|.
\]
Since $1\le D_\lambda$ and $m\le3D_\lambda$, this gives
$\lambda\sqrt{D_\lambda}\lesssim_{N,\eps}
\Gamma^{C_\circ}X_*^{1-1/p}$. For the retained depths in the
whole family, using $\int_U|f_*|\le X_*$ in \eqref{eq:pairtops}
instead, we obtain
\[
 \lambda\sum_C|T_C|\lesssim_{N,\eps}
 \Gamma^{C_\circ}\sqrt{D_\lambda}\,X_*^{1-1/p}|U_0|^{1/p}.
\]
Multiplying by $\lambda$ and using the bound for
$\lambda\sqrt{D_\lambda}$, we obtain \eqref{eq:nxsub}, since
$(|U_0|/X_*^2)^{1/p}\lesssim\Gamma^{C_\circ}$ by
\eqref{eq:rootlength}. This finishes the proof.
\end{proof}

\subsection{Two high input frequencies}

In this subsection, we use \eqref{eq:nxsub} for two high frequencies
to bound the sum over scales of the squared spatial $L^2$ norms after
taking the $L^1$ norm on the group. Let
\[
 E^0_{C,s}=\bigcup_{\genfrac{}{}{0pt}{}{I\in C}{|I|=s}}
           \{x\in\R:|x-c_I|\le\Gamma^2s\}.
\]

\begin{lemma}\label{lem:spatial}
Suppose that $K$ and its derivative $K'$ satisfy
\eqref{eq:nxkern} with $\ell=0$. Then
\begin{equation}\label{eq:nxspatial}
 \sum_C\sum_s\int_{E^0_{C,s}}
     \|(K_s*_x F_C)(x,\cdot)\|_{L^1(G_C)}^2\,dx
      \lesssim_{N,\eps}\Gamma^{C_\circ} X_*^2 ,
\end{equation}
where the implicit positive constant depends only on $N$, $\eps$,
and the fixed cutoffs, and $C_\circ$ is absolute.
\end{lemma}

\begin{proof}
For a fixed $C$, write $v_s(x)=\|(K_s*_x F_C)(x,\cdot)\|_{L^1(G_C)}$.
For any node $D$ in $C$, let $s=s(D)=\frac{|D|}{64\Gamma^8}$ and
\[
 b_D=\frac{1}{|D|}\int_{D\cap E_{C,s}}v_s(x)\,dx .
\]
Let $\widetilde b_D$ be defined in the same way, with $K$ replaced
by $K'$. For any $x\in E^0_{C,s}\cap D$, the choice of the
assigned atom implies $[x-s,x+s]\subseteq E_{C,s}\cap D$.
By the identity $s\partial_x(K_s*_x F_C)=(K')_s*_x F_C$,
the fundamental theorem of calculus, and averaging over
$[x-s,x+s]$, we obtain
\[
 v_s(x)\lesssim \frac{|D|}{s}(b_D+\widetilde b_D).
\]
Hence, in view of $|D|/s=64\Gamma^8$, it suffices to prove
\[
 \sum_C\sum_{D\in C}|D|b_D^2
 \lesssim_{N,\eps}\Gamma^{C_\circ}X_*^2
\]
for any kernel satisfying \eqref{eq:nxkern} with $\ell=0$.
Here $D\in C$ means that $D$ is a node of the component.

For any node $S$ in $C$ let $\alpha_S$ be the quantity in
\eqref{eq:nxalpha} for the subtree of $C$ with top $S$, with
the convention that $\alpha_S=0$ if this subtree has no
contributing intervals. We group the nodes $D$ according to
\[
 \max_{S\in C,\,S\supseteq D}\alpha_S .
\]
First, we consider the nodes for which this maximum belongs to
$[\lambda,2\lambda)$, where $\lambda=2^j\Gamma^{-T_0}$ and
$j\ge0$ is an integer. In each component let $T$ run over the
maximal nodes satisfying $\alpha_T\ge\lambda$. The resulting
subtrees are disjoint within any one component.

Fix one of these tops $T$ and let $\mathcal B$ consist of the
nodes in the given group contained in $T$ and belonging to the
same component $C$. We claim that the sum over $\mathcal B$
is $\lesssim_q\lambda^2|T|$. To see this, let
\[
 M=\max_{S\subseteq T,\,S\in C}
 \frac1{|S|}\sum_{D\in\mathcal B,\,D\subseteq S}|D|b_D^2 .
\]
We may assume $M>0$ and choose a maximizing $S$. Then
$\alpha_S<2\lambda$, since otherwise none of the descendants of
$S$, including $S$ itself, would belong to $\mathcal B$. Let
$H=\sum_{D\in\mathcal B,\,D\subseteq S} b_D^2\1_D$.
For any integer $k\ge1$, by expanding $H^k$ and ordering
intersecting dyadic intervals by inclusion, we obtain
\[
 \int_S H^k\le k!
 \sum_{\genfrac{}{}{0pt}{}{D_1\subseteq\cdots\subseteq D_k\subseteq S}
                          {D_1,\ldots,D_k\in\mathcal B}}
     |D_1|\prod_{l=1}^k b_{D_l}^2
 \le k!M^k|S|.
\]
Indeed, the sum in $D_1$ is at most $M|D_2|$ when $k\ge2$,
and we continue in this way up to the sum in $D_k$.
Taking $k=\lceil q/2\rceil$ and using H\"older's inequality on
$S$, we find that $\|\sqrt H\|_q\lesssim_q\sqrt M |S|^{1/q}$.
At each scale, the sets $D\cap E_{C,s(D)}$ in this sum only
involve intervals assigned to the subtree with top $S$.
Consequently, by the Cauchy--Schwarz inequality in the scale
and H\"older's inequality in the space and group variables,
\begin{align*}
 M|S|&=\sum_{\genfrac{}{}{0pt}{}{D\in\mathcal B}{D\subseteq S}}
         b_D\int_{D\cap E_{C,s(D)}}v_{s(D)}(x)\,dx\\
 &\le \alpha_S|S|^{1/u}\|\sqrt H\|_q
 \lesssim_q \lambda\sqrt M |S|.
\end{align*}
Thus, $M\lesssim_q\lambda^2$, as claimed.

Using \eqref{eq:nxsub} for this collection of subtrees, we obtain
a bound of $\lesssim_{N,\eps}\Gamma^{C_\circ}X_*^2$ for the sum
over $T$ at the given $\lambda$.
Since $\alpha_S\lesssim_{N,\eps}\Gamma^{12}$, there are at most
$O_{N,\eps}(\log(2\Gamma))$ nonempty groups of this type. For
the remaining nodes, the maximum is less than $\Gamma^{-T_0}$.
Applying the same calculation with $T=T_C$ and
$\lambda=\Gamma^{-T_0}$, we obtain a total bound of
$\lesssim_q\Gamma^{-2T_0}M_*|U_0|$. By \eqref{eq:rootlength}
and \eqref{eq:nxdepth}, this proves \eqref{eq:nxspatial}.
\end{proof}

\subsection{Using the square estimate in the lifted forms}

\begin{proof}[Proof of Proposition~\ref{prop:nx}]
In this subsection, we prove \eqref{eq:nxgoal} for the lifted forms.
By Subsection~\ref{sec:decomp}, it suffices to treat the at most three
symbols $b$ in \eqref{eq:lift}.

\proofstep{1}{The high and low frequencies}
Let $\theta_0$ be a smooth cutoff equal to one on $[-2,2]$ and
vanishing outside $[-4,4]$. In each coordinate of $b$ we insert
$1=\theta_0+(1-\theta_0)$. For any of the resulting pieces $b_0$,
a coordinate is said to be \emph{high} if its factor is $1-\theta_0$,
and \emph{low} otherwise. Since
\[
 |w_1-w_2|\ge10^4\quad\text{and}\quad |w_1+w_2+w_3|\le1
 \qquad\text{on }\supp b,
\]
at least two coordinates have modulus greater than four. Thus,
either both inputs are high, or one input and the output are high
and the other input is low.

When one of $U,V$ is low, by symmetry we may assume that it is $V$.
By Lemma~\ref{lem:replace} and Subsection~\ref{sec:application}, we
obtain the replacement $V^\sharp$ in \eqref{eq:para-sharp} with
$B=B_i$, for which
\[
 \sup_x\mathcal N_u(V^\sharp(x,\cdot))
      \lesssim_{N,\eps}\Gamma^6 t_{i-1}Y^{1-\eps}.
\]
By integration by parts, we obtain
\[
 |\partial^\alpha\check b_0(y)|\lesssim_{\alpha,m}
 B_i^{3+|\alpha|}(1+|y|)^{-m}
\]
for any fixed $m\ge0$. In \eqref{eq:lift}, we fix the group
variable $z$ of $U$ and use the group variable $z'$ of $V$ in
\eqref{eq:replacement-error}. After dilation, differentiating in
the spatial variable of $V$ introduces the factor $s^{-j}$ for a
derivative of order $j$. Integrating against the two remaining
bounded functions and $\psi_I(x)$ cancels the factor $s^{-3}$ of
the kernel and gives the decay in \eqref{eq:dertest} about $c_I$,
provided that $m$ is sufficiently large. Using
\eqref{eq:replacement-error} and integrating in $z$, we obtain
a bound of $\lesssim_{N,\eps}Z^{10}|T_C|$ for the sum of the
absolute values of the replacement errors in $C$, where we used
that the bounds in \eqref{eq:dertest} are uniform in $z$.

\proofstep{2}{Separation of the three variables}
Let $\theta_1$ be smooth, equal to one on $[-1,1]$, and
supported in $[-2,2]$.
Let $\eta_0$ be smooth, equal to one on $[-120,120]$, and
supported in $[-200,200]$. For any $j\in\{1,2,3\}$, let
\[
 a_j(w)=\begin{cases}
       \theta_1(w/8),&\text{in a low coordinate},\\
       \eta_0(w/B_i)(1-\theta_1(w)),&\text{in a high coordinate}.
 \end{cases}
\]
Since $\prod_{j=1}^3 a_j(w_j)=1$ on $\supp b_0$, Fourier
inversion gives
\[
 b_0(w)=\int_{\R^3}\check b_0(y)\prod_{j=1}^3
                  a_j(w_j)e(-y_jw_j)\,dy .
\]
The bound for $\check b_0$ in Step~1 implies
$\int_{\R^3}|\check b_0(y)|(1+|y|)^m\,dy\lesssim_m B_i^3$
for any fixed $m\ge0$. Moreover, for a high coordinate we have
$\eta_0(w/B_i)\theta_1(w)=\theta_1(w)$. Thus, the inverse
Fourier transform of $a_j(w_j)e(-y_jw_j)$ is a translate of
a fixed Schwartz function in a low coordinate and a translate
of $B_i\check\eta_0(B_i\,\cdot)-\check\theta_1$ in a high
coordinate. It follows that the weighted seminorm in
\eqref{eq:nxkern}, with $j\le3$ in place of $j\le2$ and before
the shift by $\ell$, is bounded by
$C_\eps B_i^4(1+|y|)^{2T_0}$. Here $C_\eps$ depends only on
$\eps$ and the cutoffs.

Dividing the three kernels by this bound, we obtain normalized
kernels whose weighted seminorms are at most one. In a high
coordinate, both the normalized kernel and its derivative
satisfy \eqref{eq:nxkern} with $\ell=0$. The integral of the
three normalization factors against $|\check b_0(y)|\,dy$ is
$\lesssim_\eps \Gamma^{15}$.

\proofstep{3}{Spatial localization}
For a fixed $y$, we use the corresponding normalized kernels
on all components. Let
$\Psi_s=\sum_{I\in C,\,|I|=s}\psi_I$. We may replace
$\Psi_s$ by $\Psi_s\1_{E^0_{C,s}}$ with an error
$\lesssim_{N,\eps}\Gamma^{-T_0}|T_C|$ after summing over $s$.
Indeed, by the rapid decay of $\psi$ and disjointness at
each length,
\[
 \1_{(E^0_{C,s})^c}|\Psi_s|
 \le C_{T_0}\sum_{2^j\ge\Gamma^2}2^{-2T_0j}
      \1_{\cup_{I\in C,\,|I|=s}2^{j+2}I}.
\]
The dilates on the right lie in $2^{j+4}T_C$, and the remaining
convolution is uniformly bounded. Using \eqref{eq:boundedlocal}
with $v=2$ on $2^{j+4}T_C$ for the two high factors and the
Cauchy--Schwarz inequality in scale, space, and the group
variables, we obtain a bound of $\lesssim_{N,\eps}2^j|T_C|$
for the $j$th term before multiplication by $2^{-2T_0j}$.
Summation over $2^j\ge\Gamma^2$ gives the asserted error estimate.

\proofcase{1}{Both inputs are high}
Let $U_s$ and $V_s$ be the two normalized convolutions of the
inputs at scale $s$. Since the output convolution is uniformly
bounded and $0\le\Psi_s\le1$, the sum of the absolute values
of the component contributions is bounded by
\[
 C_N\sum_C\sum_s\int_{E^0_{C,s}}
        \|U_s(x,\cdot)\|_1\|V_s(x,\cdot)\|_1\,dx .
\]
By the Cauchy--Schwarz inequality and \eqref{eq:nxspatial} for
both high factors, we obtain a bound of
$\lesssim_{N,\eps}\Gamma^{C_\circ}XY$, where we used the
normalization through order three in Step~2. Since $t_{i-1}\ge t_i$,
this proves \eqref{eq:nxgoal} in this case.

\proofcase{2}{Exactly one input is high}
By symmetry, we may assume that $U$ is high and $V$ is low.
Then the output is high. For functions on $G=G_C$, let
$[V,U,W]=\int_G(V*U)(z)W(z)\,dz$. By the
Marcinkiewicz--Zygmund argument \cite{MZ}, we have
\begin{equation}\label{eq:para-vector}
 \left|\sum_s[V,U_s,W_s]\right|
 \lesssim_u\mathcal N_u(V)
      \left\|\left(\sum_s|U_s|^2\right)^{1/2}\right\|_u
      \left\|\left(\sum_s|W_s|^2\right)^{1/2}\right\|_q .
\end{equation}
Indeed, let $\{\varepsilon_s\}_s$ be independent Rademacher
signs. We use the same sign $\varepsilon_s$ for $U_s$ and $W_s$,
sum separately in the last two entries, and take expectations. Then \eqref{eq:para-vector} follows from the
definition of $\mathcal N_u$, H\"older's inequality, and
Khintchine's inequality.

To use \eqref{eq:para-vector}, the first argument of the bracket
must be independent of $s$. Let $L$ denote the normalized spatial
kernel acting on $V^\sharp$. Expanding its convolution and
changing the spatial variable from $x$ to $x+s\ell$ at scale $s$,
we express the contribution of $C$ as
\[
 \int L(\ell)\sum_s\int
   (\Psi_s\1_{E^0_{C,s}})(x+s\ell)
   [V^\sharp(x), U_s(x+s\ell), W_s(x+s\ell)]\,dx\,d\ell .
\]
Here $U_s$ and $W_s$ denote the two high convolutions.
Fix $\ell$ with $|\ell|\le\Gamma^2$. Then $x\in E_{C,s}$
whenever $x+s\ell\in E^0_{C,s}$. We use $\alpha_C$ in
\eqref{eq:nxalpha} with $f_*=f$ and the translated kernel acting
on $U$, which satisfies \eqref{eq:nxkern}.

Applying \eqref{eq:para-vector} at $x$ with common first argument
$V^\sharp(x,\cdot)$, we include the bounded weight in the
second argument. By \eqref{eq:nxalpha}, the $L^u(dx\,dz)$
norm of the resulting square function of the high input is
bounded by $|T_C|^{1/u}\alpha_C$. By
\eqref{eq:boundedlocal}, the $L^q$ norm of the output square
function on $T_C\times G_C$ is
$\lesssim_{N,\eps}\Gamma^{12}|T_C|^{1/q}$. From H\"older's
inequality in $x$, the bound for $\mathcal N_u(V^\sharp)$ in
Step~1, and \eqref{eq:nxsquare}, we deduce that, for this
$\ell$, the sum over all components is bounded by
\[
 C_{N,\eps}\Gamma^{C_\circ}t_{i-1}Y^{1-\eps}
            \sum_C |T_C|\alpha_C
 \lesssim_{N,\eps}\Gamma^{C_\circ} Zt_{i-1}t_i^{-1},
\]
where the implicit positive constants are independent of $\ell$
and the last inequality used $Y^{-\eps}\le\Gamma$. Thus,
integration against $|L(\ell)|\,d\ell$ preserves this estimate.
If $|\ell|>\Gamma^2$, we keep the original spatial variable and use
$\|V^\sharp\|_\infty\lesssim_{N,\eps}1$ to bound
$V^\sharp(x-s\ell,\cdot)$. Applying \eqref{eq:boundedlocal}
on $T_C$ to the two unshifted high convolutions and using the
decay of $L$, we obtain an error
$\lesssim_{N,\eps}\Gamma^{-T_0}|T_C|$.

Finally, by \eqref{eq:rootlength} and \eqref{eq:nxdepth}, we have
$\sum_C|T_C|\le M_*|U_0|\lesssim\Gamma^{31}Z^{-4}$.
Consequently, the sum of all errors, including the normalization
in Step~2, is bounded by a constant depending only on $N$, $\eps$,
and the cutoffs times
\[
 (Z^{10}+\Gamma^{15-T_0})\Gamma^{31}Z^{-4}
 \lesssim \Gamma^{C_\circ}Z .
\]
Integrating the estimates for the normalized products against
the weight in Step~2 and adding the errors, we obtain \eqref{eq:nxgoal}.
Summing over the grids and the levels and using
$t_{i-1}/t_i=Y^{-1/(2N)}$, we obtain
\eqref{eq:nxres} from \eqref{eq:sumidentity},
Lemma~\ref{lem:rem}, and the estimate for bad intervals following
\eqref{eq:phys}. Together with \eqref{eq:nxoverlap}, proved in
Subsection~\ref{sec:tiers}, this completes the proof of
Proposition~\ref{prop:nx}.
\end{proof}

\section{A fourth moment estimate for convolutions on the circle}\label{sec:sift}

In this section, we control correlations on the circle and prove the
fourth moment estimate needed in Lemma~\ref{lem:cleanangular} to treat
the contribution of $\mathcal X$ in Proposition~\ref{prop:nx}.

Throughout this section, $G:=\R/\Z$ carries Haar probability measure,
and $\check u(x):=u(-x)$ for any $x\in G$.

\subsection{A correlation estimate}

In this subsection, we bound correlations using Lemma~\ref{lem:cs}
and the sifting argument of Kelley and Meka \cite{KM}, in the form
of Bloom and Sisask
\cite[Subsection~2.2, Lemma~10 in arXiv:2302.07211v3]{BS}. Here
$W_1(\kappa)$ is as in \eqref{eq:words}, with $\kappa$ a list of integers.

\begin{lemma}\label{l:drc}
Let $b\colon G\to[0,1]$ be measurable, $c\in(0,1]$, and
$\eta\in(0,\frac{1}{100})$. Assume that
\begin{equation}\label{eq:sift-test}
 \int_G bQ\le c\int_G Q+\eta
\end{equation}
for any trigonometric polynomial $Q$ taking values in $[0,1]$
with $\supp\widehat Q\subseteq W_1(\kappa)$ for some list
$\kappa$ of at most $C[\log(\frac{2}{\eta})]^8$ integers, where $C$ is
a sufficiently large absolute positive constant. Then, for any
measurable function $u\colon G\to[0,1]$, the estimate
\begin{equation}\label{eq:sift-correlation}
 \int_G b(x)u(x)b(x+t)\,dx\le64\left(c\int_G bu+\eta\right)
\end{equation}
holds for any $t\in G$ outside a set of measure at most $\eta$.
\end{lemma}

\begin{proof}
Let $F(t):=\int_G b(x)u(x)b(x+t)\,dx$ and $L:=\log(\frac{2}{\eta})$.
Suppose that the set on which \eqref{eq:sift-correlation} fails has
measure greater than $\eta$. Let $p:=\lceil4L\rceil$ and $A:=\|F\|_p$.
Since $\eta^{\frac{1}{p}}\ge\frac{1}{2}$, it follows that
\[
 A\ge32\left(c\int_G bu+\eta\right).
\]

\proofstep{1}{Averages of translates}
Let $S:=\{t\in G:F(t)\ge A/4\}$. Let $z_1,\ldots,z_p$ be
independent random variables uniformly distributed on $G$, and
define
\[
 U(x):=\prod_{j=1}^p(bu)(x+z_j),\qquad
 V(y):=\prod_{j=1}^p b(y+z_j).
\]
By the independence of $z_1,\ldots,z_p$ and the translation
invariance of Haar measure, we obtain $\mathbb E[U(x)V(y)]=F(y-x)^p$.
Consequently,
\begin{align*}
 &\mathbb E\int_{G^2} U(x)V(y)
                   \left[\1_S(y-x)-\frac{1}{2}\right]\,dx\,dy\\
 &\quad=\frac{1}{2}A^p-\int_{G\setminus S}F(t)^p\,dt
       \ge\left(\frac{1}{2}-4^{-p}\right)A^p>\frac{1}{4}A^p.
\end{align*}
We fix a realization for which the integral exceeds $A^p/4$.
Since the expression in brackets is at most $1/2$, we have
$\|U\|_1\|V\|_1>A^p/2$. In particular, both norms are greater
than $A^p/2$, since each is at most one. Let
$\sigma_1:=U/\|U\|_1$, $\sigma_2:=V/\|V\|_1$, and $D:=10L^2$.
Then
\begin{equation}\label{eq:sift-densities}
 \int_G\sigma_2(\sigma_1*\1_S)\ge\frac{1}{2},\qquad
 \|\sigma_i\|_\infty\le2A^{-p}\le e^D,\quad i\in\{1,2\},
\end{equation}
where the last inequality follows from $A\ge32\eta$.

\proofstep{2}{Construction of the test polynomial}
Let $q:=\lceil D\rceil$ and $k:=2q$. By \eqref{eq:sift-densities},
$\|\sigma_i\|_{q'}\le\|\sigma_i\|_\infty^{1/q}\le e$ for $i\in\{1,2\}$.
We apply Lemma~\ref{lem:cs} to $(\sigma_1/e)*\1_S$ with
exponent $q$, accuracy $1/(8e^2)$, and convolution power $k$.
Let $\mu$ and $\kappa$ be as in that lemma. Pairing the error
in \eqref{eq:cs} with $e\sigma_2$ gives an error at most $1/8$.
Thus, by \eqref{eq:sift-densities} and Fubini's theorem, the
probability density $w_0:=\check\mu^{*k}*\sigma_2*\check\sigma_1$
satisfies
\[
 \int_S w_0
 =\int_G\sigma_2(\mu^{*k}*\sigma_1*\1_S)\ge\frac{3}{8},
 \qquad \#\kappa\lesssim q^2k^2\lesssim L^8.
\]
Let $Q_0:=(bu)*w_0$. Since $0\le bu\le1$, we have
$0\le Q_0\le1$, $\int_G Q_0=\int_G bu$, and
\begin{equation}\label{eq:sift-large}
 \int_G bQ_0=\int_G Fw_0\ge\frac{A}{4}\int_S w_0
 \ge\frac{3A}{32}.
\end{equation}

Let $T$ be the sum of the Fourier series of $Q_0$ over
$W_1(\kappa)$. This set is symmetric and contains zero.
Hence $T$ is real-valued and $\int_G T=\int_G bu$. For any
$\gamma\notin W_1(\kappa)$, the factor
$|\widehat\mu(\gamma)|^k$ is at most $2^{-k}$ by \eqref{eq:cs}.
By the Cauchy--Schwarz inequality and Plancherel's theorem,
\begin{align*}
 \|Q_0-T\|_\infty
 &\le 2^{-k}\sum_{\gamma\in\widehat G}
         |\widehat{bu}(\gamma)||\widehat{\sigma_2}(\gamma)|\\
 &\le 2^{-k}\|bu\|_2\|\sigma_2\|_2
 \le 2^{-k}e^{D/2}\le\eta .
\end{align*}
It follows that $Q:=(T+\eta)/(1+2\eta)$ is an admissible test
in \eqref{eq:sift-test}. Since $Q_0\le T+\eta$, by
\eqref{eq:sift-large} we obtain
\begin{align*}
 \frac{3A}{32}&\le(1+2\eta)\int_G bQ\\
 &\le c\left(\int_G bu+\eta\right)+(1+2\eta)\eta
 <3\left(c\int_G bu+\eta\right),
\end{align*}
which contradicts the lower bound for $A$.
\end{proof}

\subsection{The dimensional factor in the fourth moment estimate}

In this subsection, we prove the fourth moment estimate
\eqref{eq:angular-fourth}, including the factor $C_Y^n$. For $U\ge0$,
the fourth moment $\|U*U\|_2^2$ is an integral over quadruples with
$x_1+x_2=x_3+x_4$.
For the relation between entropy and convolution inequalities, see
Carlen and Cordero-Erausquin \cite{CCE} and Cordero-Erausquin and
Ledoux \cite{CL}.

Let $n\ge1$ be an integer and $E\subseteq G$ be measurable. Let
$b\colon G\to[0,1]$ and $S\colon E\to[0,1]^n$ be measurable, and let
$k\colon[0,1]^n\to[0,1]$ be Lipschitz with respect to the maximum norm.
Define $U(x):=b(x)k(S(x))$ on $E$ and $U(x):=0$ off $E$.

\begin{proposition}\label{p:angular}
Let $\theta\in(0,\frac{1}{100})$, $\alpha\in(0,1]$, and $D_0\ge1$.
Suppose that $|E|\le\alpha$ and that, for any $(x_1,x_2,x_3,x_4)\in E^4$,
\[
 x_1+x_2=x_3+x_4\ \text{in }G
 \quad\Longrightarrow\quad
 S(x_1)+S(x_2)=S(x_3)+S(x_4)\ \text{in }\R^n.
\]
Let $M\ge100n$ be a power of two, $N\ge100(1+\log D_0+n)$ be an integer,
and
$R_N\in(0,\frac{\theta M^{-2N}}{100[1+\operatorname{Lip}(k)]}]$.
Assume that the following statements hold.
\begin{enumerate}[\normalfont(i)]
\item For any axis-parallel cube $B$ of side length $R_N$,
\[
 |\{x\in E:S(x)\in B\}|\le D_0\theta\alpha R_N^n.
\]
\item The function $b$ satisfies the testing condition
\eqref{eq:sift-test} of Lemma~\ref{l:drc} with $c\in(0,1]$ and
$0<\eta\le\frac{c\theta\alpha^3}{1000N}(\frac{R_N}{3})^n$.
\end{enumerate}
Then
\begin{equation}\label{eq:angular-fourth}
 \|U*U\|_2^2\le Cc C_Y^n\left(\int_E b\,k(S)^{\frac{4}{3}}\right)^3
 +\theta\alpha^3,\qquad C_Y:=\frac{4}{3\sqrt{3}},
\end{equation}
where $C$ is an absolute positive constant.
\end{proposition}

\begin{proof}
Let $x_4:=x_1+x_2-x_3$ and write
\[
 J:=\|U*U\|_2^2=\int_{G^3}\prod_{i=1}^4 U(x_i)\,dx_1\,dx_2\,dx_3 .
\]
We may assume that $J>\theta\alpha^3$. Let
$m_k:=\int_E b\,k(S)^{\frac{4}{3}}$. Since $0\le U\le1$,
by H\"older's inequality and $b^{4/3}\le b$, we obtain
\[
 \theta\alpha^3<J\le\left(\int_G U\right)^3
 \le\alpha^{3/4}m_k^{9/4}.
\]
In particular, $m_k>\theta\alpha$.

\proofstep{1}{A probability measure common to all scales}
For any $j\in\{0,\ldots,N\}$, let $R_j=R_N M^{2(N-j)}$ and
partition $\R^n$ into the half-open cubes $R_j(v+[0,1)^n)$, $v\in\Z^n$.
These partitions are nested, and at each level at most
$B_*:=(\frac{3}{R_N})^n$ cubes meet $[0,1]^n$.
For any such cube $B$ at levels $1,\ldots,N$, let
\[
 u_B:=\1_{\{x\in E:S(x)\in B\}},\qquad m(B):=\int_G bu_B.
\]
By Lemma~\ref{l:drc}, for each $B$ there exists a set $A_B$
of measure at most $\eta$ such that
\[
 \int_G b(x)u_B(x)b(x+t)\,dx\le64[cm(B)+\eta],
 \qquad t\in G\setminus A_B .
\]

We pair $1$ with $3$ and $2$ with $4$, and write $i(a)$ for the index
paired with $a$. By the identity $x_1-x_3=x_4-x_2$, we find that the difference
$x_a-x_{i(a)}$ is determined by the other two coordinates and equals
$\pm(x_1-x_3)$. Since $x_1$ and $x_3$ are independent and uniform under
Haar probability measure on $G^3$, it follows that the set on which
$x_a-x_{i(a)}\in A_B$ has Haar probability $|A_B|\le\eta$.

We discard the union of these sets over the four indices $a$ and the
at most $NB_*$ cubes $B$ at levels $1,\ldots,N$. By the bound
$0\le\prod_{j=1}^4 U(x_j)\le1$, we obtain that the discarded mass is at most
\[
 \sum_{a=1}^4\sum_B |A_B|\le4NB_*\eta
 \le\frac{c\theta\alpha^3}{250}<\frac{J}{2},
\]
where the second inequality used \textup{(ii)} and the last one used
$c\le1$ and $J>\theta\alpha^3$. Thus, the remaining mass
\[
 J':=\int_{G^3}\prod_{j=1}^4 U(x_j)
       \prod_{a=1}^4\prod_B \1_{G\setminus A_B}(x_a-x_{i(a)})
       \,dx_1\,dx_2\,dx_3
\]
satisfies $J'>\frac{J}{2}$, where the product over $B$ is taken over
all cubes at levels $1,\ldots,N$ that meet $[0,1]^n$. At any scale,
we use the probability measure $\Pi$ whose density with respect to
Haar probability measure on $G^3$ is the above integrand divided by $J'$.

\proofstep{2}{Choice of two consecutive scales}
Since $U$ vanishes off $E$, it follows that $x_i\in E$ for
$i\in\{1,2,3,4\}$, $\Pi$-almost everywhere, where $x_4=x_1+x_2-x_3$.
Let $S_i:=S(x_i)$. For $s\in\{R_0,\ldots,R_N\}$, the \emph{Shannon entropy}
(see \cite[Section~6]{Shannon}) of the cube of side length $s$ containing $S_i$ is
\[
 H_s(S_i):=-\sum_B\Pi(S_i\in B)\log\Pi(S_i\in B),
\]
where the sum is taken over the half-open cubes $B=s(v+[0,1)^n)$
with $v\in\Z^n$. We use natural logarithms and the convention
$0\log0:=0$.
For any cube $B$ of side length $R_N$,
\begin{align*}
 \Pi(S_i\in B)
 &\le\frac{1}{J'}\int_{\{x\in E:S(x)\in B\}}\int_{E^2}1\,dy\,dz\,dx\\
 &=\frac{|E|^2}{J'}|\{x\in E:S(x)\in B\}|
 \le2D_0 R_N^n,
\end{align*}
where the first inequality used $x=x_i$ and two other coordinates
$y,z$ as free variables with product Haar measure, as well as
$0\le U\le\1_E$, and the last inequality used \textup{(i)},
$|E|\le\alpha$, and $J'>\frac{1}{2}\theta\alpha^3$. 
Combining this with the number of cubes at level zero, we obtain
\[
 H_{R_N}(S_i)\ge n\log(1/R_N)-\log(2D_0),
 \qquad H_{R_0}(S_i)\le n\log(3/R_0).
\]
For any two consecutive side lengths $R=R_j$ and $r=R_{j+1}$,
let
\[
 \delta_i(j):=n\log(R/r)+H_R(S_i)-H_r(S_i).
\]
Given $S_i\in B$ for a cube $B$ of side length $R$ with positive
probability, the probability that $S_i$ lies in a subcube $B'$ of side
length $r$ is $\frac{\Pi(S_i\in B')}{\Pi(S_i\in B)}$. Since $B$ contains
exactly $(\frac{R}{r})^n$ such subcubes, it follows that the entropy of
these probabilities is at most $n\log(\frac{R}{r})$. By averaging over
$B$ with weights $\Pi(S_i\in B)$, we obtain
\[
 H_r(S_i)-H_R(S_i)
 =-\sum_B\sum_{B'\subseteq B}\Pi(S_i\in B')
     \log\frac{\Pi(S_i\in B')}{\Pi(S_i\in B)}
 \le n\log\left(\frac{R}{r}\right),
\]
where the outer sum is taken over cubes $B$ of side length $R$ with
positive probability and the inner sum is taken over their subcubes
of side length $r$. Thus, $\delta_i(j)\ge0$. By telescoping, we further have
\[
 \sum_{j=0}^{N-1}\sum_{i=1}^4\delta_i(j)
 \le4[n\log3+\log(2D_0)]\le N.
\]
We fix $j$ such that $\sum_{i=1}^4\delta_i(j)\le1$ and write
$\delta_i:=\delta_i(j)$ for simplicity.

\proofstep{3}{Reduction to an entropy inequality}
Let $B_i$ be the cube of side length $r$ containing $S_i$. For
any cube $B$ of this partition meeting $[0,1]^n$, let $k_B^+$
be the supremum of $k$ over the points of $[0,1]^n$ whose
distance from $B$ in the maximum norm is at most $4r$.
For any $a\in\{1,2,3,4\}$, write $S_{-a}=(S_j)_{j\ne a}$ and
$B_{-a}=(B_j)_{j\ne a}$. The \emph{joint probability} and
\emph{joint entropy} of the three cube indices are given by
\begin{align*}
 \Pi(B_{-a})&:=\Pi\left(\bigcap_{j\ne a}\{S_j\in B_j\}\right),\\
 H_r(S_{-a})&:=-\sum_{B_{-a}}\Pi(B_{-a})\log\Pi(B_{-a}),
\end{align*}
where the sum is taken over triples of half-open cubes of side
length $r$. For any remaining quadruple in $E^4$, we claim that
\begin{equation}\label{eq:three-boxes}
 J'\Pi(B_{-a})\le64c
 \prod_{j\ne a}\left[m(B_j)+\frac{\eta}{c}\right]
 \prod_{j=1}^4 k_{B_j}^+ .
\end{equation}
Using the change of variables in Step~2, we obtain
\[
 J'\Pi(B_{-a})=
 \int_{\genfrac{}{}{0pt}{}{\text{retained quadruples in }E^4}{S(x_j)\in B_j,\ j\ne a}}
 \prod_{j=1}^4 U(x_j)\,\prod_{j\ne a}dx_j .
\]
We write $(y_j)_{j=1}^4$ for the retained quadruple defining the cubes
$B_1,\ldots,B_4$. By subtracting the additive relations for
$(S(x_j))_{j=1}^4$ and $(S(y_j))_{j=1}^4$, we obtain
\[
 \operatorname{dist}_\infty(S(x_a),B_a)
 \le\|S(x_a)-S(y_a)\|_\infty
 \le\sum_{j\ne a}\|S(x_j)-S(y_j)\|_\infty\le3r
\]
for any quadruple in the integral, where the last inequality used
$S(x_j),S(y_j)\in B_j$ for $j\ne a$. Thus, $k(S(x_a))\le k_{B_a}^+$.
Next, for $i=i(a)$, we fix the two coordinates outside $\{i,a\}$, which determines
$t=x_a-x_i$ by $x_1-x_3=x_4-x_2$. If $t\in A_{B_i}$, the remaining set of
quadruples for these two variables is empty. Otherwise, after
dropping the restriction at $x_a$, the integral with respect
to $x_i$ is bounded by $64[cm(B_i)+\eta]$ by
\eqref{eq:sift-correlation}. Integrating in the other two
variables gives the corresponding two masses. This proves
\eqref{eq:three-boxes}.

Let $w_B:=[m(B)+\eta/c](k_B^+)^{4/3}$. By the Lipschitz
condition on $k$ and the bound $|(t^{4/3})'|\le4/3$ for
$t\in[0,1]$, we find that
\[
 \sum_B w_B\le m_k+7\operatorname{Lip}(k)r\alpha+B_*\frac{\eta}{c}\le2m_k,
\]
where we used $r\le R_0$, \textup{(ii)}, and $m_k>\theta\alpha$.
For $\Pi$-almost every quadruple, all the triple probabilities
$\Pi(B_{-a})$ and all the factors $k_{B_i}^+$ are positive.
Using Gibbs' inequality \cite[Eq.~(2.4)]{CCE} with the distribution
of $B_i$ and the weights $w_B$, we obtain
\[
 \mathbb E_\Pi\log w_{B_i}+H_r(S_i)\le\log\left(\sum_B w_B\right)
 \le\log(2m_k).
\]
Taking logarithms in \eqref{eq:three-boxes}, integrating with
respect to $\Pi$, and averaging over $a$, we obtain
\begin{align}
 \log\frac{J'}{64c}
 &\le\frac{1}{4}\sum_{a=1}^4 H_r(S_{-a})
      +\frac{3}{4}\sum_{i=1}^4\mathbb E_\Pi\log w_{B_i}\notag\\
 &\le 3\log(2m_k)+\frac{1}{4}\sum_{a=1}^4 H_r(S_{-a})
                -\frac{3}{4}\sum_{i=1}^4 H_r(S_i).
 \label{eq:entropy-reduction}
\end{align}

\proofstep{4}{Application of the sharp Young inequality}
In view of \eqref{eq:entropy-reduction}, it suffices to show that,
for any $a\in\{1,2,3,4\}$,
\begin{equation}\label{eq:entropy-sharp}
 H_r(S_{-a})-\frac{3}{4}\sum_{i=1}^4H_r(S_i)\le n\log C_Y+1 .
\end{equation}
Fix $a$. Conditionally on the quadruple, we choose the three
vectors $Y_i$, $i\ne a$, independently and uniformly in $B_i$.
We then determine $Y_a$ by $Y_1+Y_2=Y_3+Y_4$. This construction
is made separately for each $a$. By the assumption on $S$, we
have $\|Y_i-S_i\|_\infty\le3r$ for any $i\in\{1,2,3,4\}$.
The density $p$ of $Y_{-a}$ is constant on each product of
three fine cubes, with value $\Pi(B_{-a})/r^{3n}$. Consequently,
\begin{equation}\label{eq:entropy-fine}
 -\mathbb E\log p(Y_{-a})=H_r(S_{-a})+3n\log r .
\end{equation}
For any cube $B$ of side length $R$, denote by $B^*$ the
concentric cube of side length $R+6r$. For $i\in\{1,2,3,4\}$,
define the probability density
\[
 g_i(y):=\sum_{B}\frac{\Pi(S_i\in B)}{(R+6r)^n}\1_{B^*}(y),
 \qquad y\in\R^n,
\]
where the sum is taken over the cubes in the partition at scale $R$.
Since $S_i\in B$ implies $Y_i\in B^*$ almost surely, we obtain
\begin{equation}\label{eq:entropy-coarse}
 \mathbb E\log g_i(Y_i)\ge-H_R(S_i)-n\log(R+6r).
\end{equation}
On the other hand, letting $G_i:=g_i^{3/4}$, we have
$\|G_i\|_{4/3}=1$. By Jensen's inequality, the Cauchy--Schwarz
inequality, and the sharp Young inequality \cite{BL} with
exponents $(4/3,4/3,2)$, we conclude that
\begin{align*}
 \mathbb E\log\frac{\prod_{i=1}^4G_i(Y_i)}{p(Y_{-a})}
 &\le\log\int_{(\R^n)^3}\prod_{i=1}^4G_i(y_i)\,dy_{-a}\\
 &=\log\int_{\R^n}(G_1*G_2)(z)(G_3*G_4)(z)\,dz\\
 &\le\log\left[\|G_1*G_2\|_2\|G_3*G_4\|_2\right]\\
 &\le2n\log\left(\frac{2}{3^{3/4}}\right)=n\log C_Y,
\end{align*}
where $y_a$ in the first integral is determined by
$y_1+y_2=y_3+y_4$ and $dy_{-a}:=\prod_{i\ne a}dy_i$.
Combining this estimate with \eqref{eq:entropy-fine} and
\eqref{eq:entropy-coarse}, and using the definition of $\delta_i$,
we deduce that
\begin{align*}
 H_r(S_{-a})-\frac{3}{4}\sum_{i=1}^4 H_r(S_i)
 &\le n\log C_Y+\frac{3}{4}\sum_{i=1}^4\delta_i
         +3n\log\left(1+\frac{6r}{R}\right)\\
 &\le n\log C_Y+\frac{3}{4}+\frac{18n}{M^2}<n\log C_Y+1 .
\end{align*}
This proves \eqref{eq:entropy-sharp}. By
\eqref{eq:entropy-reduction}, we then have
$J\le2J'\le128ec(2m_k)^3 C_Y^n$, which completes the proof
of \eqref{eq:angular-fourth}.
\end{proof}

\section{Localization on the torus and on the real line}\label{sec:leaves}

In this section, we obtain the localization estimates needed to use
Proposition~\ref{p:angular} for the forms in \eqref{eq:pieces}.

\subsection{Stable frequencies and a localized Gaussian}
\label{sec:lie-gauss}

In this subsection, we compare line averages with integrals on a
single subtorus for each block of scales. As in Lemma~\ref{lem:stable},
a block $[a,b]$ is the set $[a,b]\cap2^\Z$, where $a$ and $b$ are
dyadic scales.

Here $P$ is a large real parameter. The notation $P^{O_{A,C}(1)}$
denotes a power of $P$ whose exponent depends only on $A$ and $C$
and may vary from one occurrence to another. We write $|\cdot|_G$
for Haar probability measure on a compact group $G$. We use
Euclidean distance modulo $\Z^d$ on $\mathbb T^d$. A \emph{box} in a
subspace of $\R^d$ is a Cartesian product of intervals in
orthonormal coordinates on that subspace. When concatenating
frequency lists, we extend each function independently of the
added coordinates.

\begin{lemma}\label{lem:lie-gauss}
Let $A,C\in[1,\infty)$, let $P$ be sufficiently large depending only
on $A$ and $C$, and let $\lambda\in\R^d$ with $1\le d\le P^A$.
Then any finite interval of dyadic scales can be partitioned into at most
$P^{O_{A,C}(1)}$ consecutive blocks and at most $P^{O_{A,C}(1)}$
exceptional scales.

On any block $[a,b]$ of this partition, there exist a connected
$n$-dimensional subtorus $G\subseteq\mathbb T^d$, a continuous
homomorphism $\rho\colon\R\to G$, and
$\sigma\in(0,\exp(-2P^A)]$ with $\log(\frac{1}{\sigma})\le P^{O_{A,C}(1)}$
such that \textup{(i)}--\textup{(iii)} hold for $W:=100(d+1)$.
\begin{enumerate}[\normalfont(i)]
\item
For any $\exp(P^A)$-Lipschitz function $Q\colon\mathbb T^d\to[0,1]$,
$z\in\mathbb T^d$, and interval $T$ with $|T|\le e^P b$, define
\[
 Q_T(v):=Q\left[z+c_T\lambda-\rho(c_T)+v\right]
 \qquad(v\in\mathbb T^d).
\]
Then
\begin{equation}\label{eq:lie-shift}
 \sup_{x\in T}|Q_T(\rho(x))-Q(z+x\lambda)|\le\exp(-3P^A-P^C).
\end{equation}
For any subinterval $U\subseteq T$ with $|U|\ge\frac{a}{4}$,
\begin{equation}\label{eq:lie-mask}
 \frac{1}{|U|}\int_U Q(z+x\lambda)\,dx+\exp(-2P^A-P^C)
 \sim\int_G Q_T+\exp(-2P^A-P^C).
\end{equation}

\item
The quotient map identifies the balls of radius $10\sqrt d\,W\sigma$
centered at zero in the Lie algebra and in $G$ isometrically. The
Gaussian $K(u):=e^{-\frac{|u|^2}{2\sigma^2}}\1_{\{|u|\le W\sigma\}}$
in these coordinates, extended by zero to $G$, satisfies
\begin{equation}\label{eq:lie-ratio}
 \int_G K^{\frac{4}{3}}\ge\exp(-P^{O_{A,C}(1)}),\qquad
 \|K*K\|_2^2\sim C_Y^n\left(\int_G K^{\frac{4}{3}}\right)^3,
\end{equation}
where $C_Y$ is as in \eqref{eq:angular-fourth}.

\item
For any interval $I$ with $|I|\ge\frac{a}{4}$, $u\in G$, $m\in\{1,2\}$,
and rectangular box $E$ in the local coordinates of \textup{(ii)}
contained in the ball of radius $5\sqrt d\,W\sigma$ with side lengths
at least $\sigma\exp(-P^C)$,
\begin{equation}\label{eq:lie-box}
 \frac{1}{|I|}\int_I \1_E(u-m\rho(x))\,dx\lesssim |E|_G.
\end{equation}
\end{enumerate}
The implicit positive constants and the positive equivalence constants
in \eqref{eq:lie-mask}--\eqref{eq:lie-box} are absolute.
\end{lemma}

\begin{proof}
\proofstep{1}{The choice of the subtorus and the local coordinates}
Let
\[
 D:=10(A+C+2),\qquad R_j:=\left\lceil\exp[(j+1)P^D]\right\rceil
 \quad(0\le j\le d+1),\qquad H:=R_{d+1}.
\]
Applying Lemma~\ref{lem:stable} with $M=d$ and $B=H^{d+10}$, we
obtain an exceptional set $\mathcal E(\lambda)$ with
$\#\mathcal E(\lambda)\le P^{O_{A,C}(1)}$ by \eqref{eq:count-uniform}
and $\log(2dHB)\lesssim(d+2)^2P^D$. Removing $\mathcal E(\lambda)$
from the given finite interval of dyadic scales leaves at most
$\#\mathcal E(\lambda)+1$ maximal consecutive blocks.

On a fixed block $[a,b]$, let
$\lambda_*$ be the corrected vector from \eqref{eq:nxsep}, so that
\[
 \|\lambda-\lambda_*\|_\infty\le\frac{B^{-10}}{b},\qquad
 |k\cdot\lambda_*|\ge\frac{B^{10}}{a}
 \quad\text{if }k\in\Z^d,\ \|k\|_\infty\le H,\ \text{and }k\cdot\lambda_*\ne0 .
\]

For any $j\in\{0,\ldots,d+1\}$, let
\[
 V_j:=\operatorname{span}_{\R}
     \{k\in\Z^d:\|k\|_\infty\le R_j,\ k\cdot\lambda_*=0\}.
\]
Since $V_0\subseteq\cdots\subseteq V_{d+1}\subseteq\R^d$, there
exists a $j\in\{0,\ldots,d\}$ such that $V_j=V_{j+1}$.
Let $V:=V_j^\perp$ and let $G$ be the image of $V$ modulo $\Z^d$.
The rationality of $V$ ensures that $G$ is a closed connected
subgroup. Since $\lambda_*\in V$, it follows that
$\rho(x):=x\lambda_*\bmod\Z^d$ defines a continuous homomorphism
into $G$. If $k\in\Z^d$ satisfies
$\|k\|_\infty\le R_{j+1}$ and $k\cdot\lambda_*=0$, then
$k\in V_{j+1}=V^\perp$. Thus, the character $v\mapsto e(k\cdot v)$
is constant on $G$.

We take $\sigma:=[10^6(d+1)^4R_j]^{-1}$. By $R_j\ge\exp(P^D)$ and
$\log R_j\le\log H$, we obtain the two bounds on $\sigma$ in the
statement. If a point of $G$ has a representative $y$ with
$|y|\le10\sqrt d\,W\sigma$, then for
any generating relation $k$ of $V_j$ we have
$k\cdot y\in\Z$ and $|k\cdot y|\le10W\sigma dR_j<1$. Hence
$y\in V$. Since the diameter of this ball is less than $1/2$,
the quotient map preserves distances there. By translation
invariance, Haar measure in these coordinates is $c_G\,dy$,
where $dy$ denotes the Euclidean volume measure on $V$.

For any $x\in T$, the two arguments of $Q$ in \eqref{eq:lie-shift}
differ by $(x-c_T)(\lambda_*-\lambda)$ modulo $\Z^d$, a displacement
of length at most $\sqrt d\,e^PB^{-10}$. By this bound and
the Lipschitz bound $\exp(P^A)$, we obtain \eqref{eq:lie-shift}.

\proofstep{2}{Averages of nonnegative polynomials}
Let $\mathcal P$ be the restriction to $G$ of a trigonometric
polynomial of degree at most $R_{j+1}$ in each coordinate, with
$\mathcal P\ge0$ on $G$. For any $u\in G$ and $m\in\{\pm1,\pm2\}$,
\begin{equation}\label{eq:lie-poly}
 \frac{1}{|I|}\int_I \mathcal P(u-m\rho(x))\,dx\sim\int_G\mathcal P
 \qquad \left(|I|\ge \frac{a}{4}\right),
\end{equation}
where the positive equivalence constants are absolute.
Indeed, the expansion of $\mathcal P$ in distinct characters of
$G$ has at most $(2R_{j+1}+1)^d$ terms. By nonnegativity, the
modulus of any coefficient is at most $\int_G\mathcal P$. By
Step~1 and \eqref{eq:nxsep}, each nonconstant character evaluated at
$u-m\rho(x)$ is an exponential with frequency of modulus at least
$\frac{B^{10}}{a}$. By direct integration, its average on
$I$ has modulus $\lesssim B^{-10}$, since $|I|\ge\frac{a}{4}$.
Summing over the nonconstant characters, we obtain
\[
 \left|\frac{1}{|I|}\int_I\mathcal P(u-m\rho(x))\,dx-\int_G\mathcal P\right|
 \lesssim (2R_{j+1}+1)^dB^{-10}\int_G\mathcal P
 \le H^{-10}\int_G\mathcal P .
\]
Since $H$ is sufficiently large, it follows that \eqref{eq:lie-poly}
holds with lower and upper constants $\frac{1}{2}$ and $2$,
respectively.

Let $F_{N_*}$ be the one-dimensional Fej\'er kernel of order
$N_*:=\lceil\exp(\frac{P^D}{2})\rceil$, normalized to have integral one.
For $v\in\mathbb T^d$, define
\[
 \widetilde Q_T(v):=\int_{\mathbb T^d} Q_T(v-y)
                       \prod_{\ell=1}^d F_{N_*}(y_\ell)\,dy,
\]
where $y=(y_1,\ldots,y_d)$ and $dy$ is Haar probability measure
on $\mathbb T^d$. Since the product kernel is a nonnegative
trigonometric polynomial of degree at most $N_*$ in each coordinate
and $Q_T\ge0$, it follows that $\widetilde Q_T$ is a nonnegative
trigonometric polynomial of degree at most $N_*\le R_{j+1}$ in each
coordinate.
Using $F_{N_*}(t)\le\min\{N_*,\frac{1}{4N_*|t|^2}\}$ for
$|t|\in(0,\frac{1}{2}]$ and splitting the integral at
$|t|=\frac{1}{N_*}$, we obtain
\[
 \int_{-\frac{1}{2}}^{\frac{1}{2}}|t|F_{N_*}(t)\,dt
 \le 2N_*\int_0^{\frac{1}{N_*}}t\,dt
       +\frac{1}{2N_*}\int_{\frac{1}{N_*}}^{\frac{1}{2}}\frac{dt}{t}
 \lesssim \frac{\log(2N_*)}{N_*}.
\]
Since $|Q_T(v-y)-Q_T(v)|\le \exp(P^A)|y|$ for
$y\in[-\frac{1}{2},\frac{1}{2}]^d$, it follows that
\begin{align*}
 \sup_{v\in\mathbb T^d}|\widetilde Q_T(v)-Q_T(v)|
 &\le \exp(P^A)\int_{[-\frac{1}{2},\frac{1}{2}]^d}
              |y|\prod_{\ell=1}^d F_{N_*}(y_\ell)\,dy\\
 &\le d\exp(P^A)\int_{-\frac{1}{2}}^{\frac{1}{2}}|t|F_{N_*}(t)\,dt
 \lesssim\frac{d\exp(P^A)\log(2N_*)}{N_*}
 \le\exp(-3P^A-P^C),
\end{align*}
where the first inequality used that the product kernel has
integral one, the second inequality used $|y|\le\sum_{\ell=1}^d|y_\ell|$
and $\int_{\mathbb T}F_{N_*}=1$, and the last inequality used
$d\le P^A$ and the choices of $D$ and $N_*$. By \eqref{eq:lie-poly}
with $\mathcal P=\widetilde Q_T|_G$, $I=U$, $u=0$, and $m=-1$,
we obtain
\[
 \frac{1}{2}\int_G\widetilde Q_T(v)\,dv
 \le \frac{1}{|U|}\int_U\widetilde Q_T(\rho(x))\,dx
 \le 2\int_G\widetilde Q_T(v)\,dv.
\]
By the bound $|\widetilde Q_T(v)-Q_T(v)|\le\exp(-3P^A-P^C)$
on $\mathbb T^d$ and \eqref{eq:lie-shift}, we obtain
\begin{align*}
 \left|\frac{1}{|U|}\int_U\left[\widetilde Q_T(\rho(x))
                    -Q(z+x\lambda)\right]\,dx\right|
 &\le 2\exp(-3P^A-P^C),\\
 \left|\int_G\left[\widetilde Q_T(v)-Q_T(v)\right]\,dv\right|
 &\le \exp(-3P^A-P^C).
\end{align*}
Since $2\exp(-3P^A-P^C)\le\frac{1}{2}\exp(-2P^A-P^C)$, it follows
that adding $\exp(-2P^A-P^C)$ to the averages of $Q(z+x\lambda)$
on $U$ and $Q_T$ on $G$ gives \eqref{eq:lie-mask}.

\proofstep{3}{Line averages over boxes}
If $n=0$, then $G=\{0\}$, $c_G=1$, and $K(0)=1$, so
\textup{(ii)} and \textup{(iii)} are immediate. We now assume
that $n\ge1$.
For any $r\in(0,1)$,
\begin{equation}\label{eq:lie-ball-volume}
 |B_G(0,r)|_G\ge\left(\frac{r}{4\sqrt d}\right)^d .
\end{equation}
Indeed, partitioning $\mathbb T^d$ into at most $(4\sqrt d/r)^d$
cubes of diameter at most $r$, we can translate the intersection of
$G$ and a cube of largest Haar measure into $B_G(0,r)$.

To apply \eqref{eq:lie-poly} to a majorant of $\1_E$, we let
\[
 \Delta:=\frac{\sigma\exp(-P^C)}{100(d+1)^2},\quad
 N:=\left\lceil\frac{10\sqrt d}{\Delta}\right\rceil,\quad
 k_0:=\left\lceil100(d+1)^2\log^2(2N)\right\rceil .
\]
For $v\in G\subseteq\mathbb T^d$, let $(v_1,\ldots,v_d)$ be
the representative of $v$ modulo $\Z^d$ in
$[-\frac{1}{2},\frac{1}{2})^d$. Define
\[
 U_0(v):=\prod_{i=1}^d
      \left|\frac{1}{N}\sum_{s=0}^{N-1}e(sv_i)\right|^{2k_0},
 \qquad q:=\frac{U_0}{\int_G U_0}.
\]
We claim that $\int_{B_G(0,\Delta)}q\ge\frac{1}{2}$. If
$v\notin B_G(0,\Delta)$, then $\sum_{i=1}^d |v_i|^2\ge\Delta^2$,
so some coordinate $v_i$ of $v$ satisfies
$|v_i|\ge\frac{\Delta}{\sqrt d}$. For this $i$, multiplying
$\sum_{s=0}^{N-1}e(sv_i)$ by $1-e(v_i)$ gives $1-e(Nv_i)$. Thus,
\[
 \left|\frac{1}{N}\sum_{s=0}^{N-1}e(sv_i)\right|
 =\frac{|1-e(Nv_i)|}{N|1-e(v_i)|}
 \le\frac{1}{2N|v_i|}
 \le\frac{\sqrt d}{2N\Delta}
 \le\frac{1}{20},
\]
where the first inequality used $|1-e(Nv_i)|\le2$ and
$|1-e(v_i)|=2|\sin(\pi v_i)|\ge4|v_i|$. For any other coordinate
$v_j$, the triangle inequality gives
$\left|\frac{1}{N}\sum_{s=0}^{N-1}e(sv_j)\right|\le1$.
Thus, $U_0(v)\le20^{-2k_0}$ for $v\notin B_G(0,\Delta)$.
For $v\in B_G(0,(100Nk_0d)^{-1})$, the estimate
$|e(sv_i)-1|\le2\pi s|v_i|$ yields $U_0(v)\ge\frac{1}{2}$.
By \eqref{eq:lie-ball-volume} with $r=(100Nk_0d)^{-1}$, we obtain
\[
 \int_G U_0\ge\frac{1}{2}(400Nk_0d^2)^{-d}\ge 2\cdot20^{-2k_0},
\]
where the last inequality follows from the choice of $k_0$.
This proves the claim. Moreover, since $d\le P^A$ and
$\sigma^{-1}=10^6(d+1)^4R_j$,
\[
 \log\left(\frac{k_0N}{R_j}\right)
 \le P^C+O_{A,C}(\log P)<\frac{P^D}{2}.
\]
In particular, $k_0N\le R_{j+1}$, so that the degree bound
in \eqref{eq:lie-poly} holds independently of the choice of $j$.

Let $E^+$ be the box obtained by extending each side of $E$ by
$\Delta$ at both ends. The enlarged box $E^+$ lies in the local
coordinate ball, and
\[
 |E^+|_G\le\left(1+\frac{2\Delta}{\sigma\exp(-P^C)}\right)^n|E|_G
 \le2|E|_G.
\]
Since $\1_{E^+}*q\ge1/2$ on $E$ and its Fourier support is contained
in that of $q$, applying \eqref{eq:lie-poly} to this convolution
gives \eqref{eq:lie-box}.

\proofstep{4}{The Gaussian integrals and the dependence on the dimension}
Since $K$ is supported in the ball of radius $W\sigma$, it follows
that $K*K$ is supported in the ball of radius $2W\sigma$ and that
the sums of the contributing vectors lie in the local coordinate
ball. Using the Haar density $c_G$ and completing the square, we
obtain, for $v\in V$ with $|v|\le2W\sigma$,
\[
 (K*K)(v)=c_G\exp\left(-\frac{|v|^2}{4\sigma^2}\right)
 \int_{\{u\in V:\,|u|\le W\sigma,\ |v-u|\le W\sigma\}}
 \exp\left(-\frac{|u-\frac{v}{2}|^2}{\sigma^2}\right)\,du,
\]
where $du$ denotes Euclidean volume on $V$. Integrating the Gaussian
over all of $V$ gives the upper bound $(\pi\sigma^2)^{\frac{n}{2}}$
for the integral on the right. Since the integration domain contains
$\{u\in V:|u-\frac{v}{2}|\le\frac{W\sigma}{2}\}$ when $|v|\le W\sigma$,
it follows from the second moment estimate that the integral on the
right is at least $(1-\frac{2n}{W^2})(\pi\sigma^2)^{\frac{n}{2}}$ in
this range.

Using these bounds for $K*K$ and the second moment estimates for the
Gaussian integrals outside the ball of radius $W\sigma$, we obtain
\begin{equation}\label{eq:lie-gaussian-integrals}
 \int_G K^{\frac{4}{3}}\sim c_G\left(\frac{3\pi\sigma^2}{2}\right)^{\frac{n}{2}},
 \qquad
 \|K*K\|_2^2\sim c_G^3(\pi\sigma^2)^n(2\pi\sigma^2)^{\frac{n}{2}},
\end{equation}
where the positive equivalence constants are absolute.
Consequently,
\[
 \frac{\|K*K\|_2^2}{(\int_G K^{4/3})^3}
 \sim \frac{(\pi\sigma^2)^n(2\pi\sigma^2)^{n/2}}
            {(3\pi\sigma^2/2)^{3n/2}}
 =\left(\frac{4}{3\sqrt3}\right)^n .
\]
The lower bound for $\int_G K^{4/3}$ in \eqref{eq:lie-ratio}
follows by restricting the integral to $B_G(0,\sigma)$ and using
\eqref{eq:lie-ball-volume} with $r=\sigma$.
\end{proof}

\subsection{Terminal intervals for inputs of large height}
\label{sec:terminal-aux}

In this subsection, we use fourth moments on terminal intervals to
replace the packing bound \eqref{eq:packing} when the function paired
with a wave packet can depend on $I_P$. Here $P$ denotes a packet index
as in Subsection~\ref{sec:packet-start}.

\paragraph*{Choice of profiles.}
For the original forms \eqref{eq:pieces}, we choose the cutoffs
so that the profiles $v_P(x):=d_nq_\beta(x-n_j)$ in the $j$th
coordinate of \eqref{eq:packet-series} satisfy
\begin{equation}\label{eq:termgevrey}
       |v_P(x)|\le C\exp(-c\sqrt{|x|}),
\end{equation}
where $C,c>0$ depend only on the fixed cutoffs. To this end,
we choose $\vartheta,\widehat\psi,\beta$, and $\chi$ of \emph{Gevrey
order two}; that is, with all derivatives of total order $m$
bounded in absolute value by $C^{m+1}(m!)^2$ for a constant $C$
independent of $m$. Indeed, for the function
$\exp[-\frac{1}{1-x^2}]\1_{(-1,1)}(x)$, Cauchy's estimate on the
complex disk centered at $x$ with radius $c(1-|x|)$ bounds the
$m$th derivative in $(-1,1)$ by
\[
 m![c(1-|x|)]^{-m}\exp\left(-\frac{c'}{1-|x|}\right).
\]
Maximizing in $1-|x|$ gives the required bound (see, for instance,
\cite[proof of Lemma~A.3]{MarSau} for this argument). By convolving
interval indicators with fixed dilates of the bump normalized to
have integral one, we obtain $\vartheta$ as in
Subsection~\ref{sec:spatial} and a one-dimensional cutoff equal to
one on $[-\frac{2}{5},\frac{2}{5}]$ and supported in
$(-\frac{1}{2},\frac{1}{2})$. We take $\chi$ to be the product
of three copies of this cutoff, one in each coordinate. Convolving
$\1_{[-1/4,1/4]}$ with a probability bump supported in
$(-1/10,1/10)$ gives $\beta$ with the required half-periodic
sum. For $\psi$ we take the normalized squared modulus of the
inverse Fourier transform of a bump supported in $(-1/200,1/200)$.

The derivative bounds are preserved under these convolutions,
fixed linear substitutions, and finite products. Integrating by
parts $\lfloor c\sqrt{|x|}\rfloor$ times, we obtain the decay
in \eqref{eq:termgevrey} for $q_\beta$. For the original symbol
$\widehat\psi(-\sum_j u_j)m_0(u_1-u_2)$, applying the same argument
in a coordinate maximizing $|n_j|$ gives
$|c_{P,n}|\le C\exp(-c\sqrt{|n|})$. By the definition of $d_n$
and $\sqrt{|x|}\le\sqrt{|x-n_j|}+\sqrt{|n|}$, we obtain
\eqref{eq:termgevrey} uniformly in $n$.

\paragraph*{Assignments and packets.}
To each standard time interval $I$ we assign a label $c(I)$ and
an interval $D_I$ from a single shifted dyadic grid such that
\begin{equation}\label{eq:leafass}
        |D_I|=A_0|I|,\qquad |c_I-c_{D_I}|\le\frac{|D_I|}{18}.
\end{equation}
For any label $c$, let $\mathcal J_c$ be a family of pairwise
disjoint intervals of this grid such that any $D_I$ with $c(I)=c$
is the union of those $J\in\mathcal J_c$ contained in $D_I$.
These $J$ are called the \emph{terminal intervals} for $c$. The families
for different labels need not be disjoint.

For the original forms \eqref{eq:pieces}, we fix one class and
one index $n$ in Subsection~\ref{sec:packet-start} and one
coordinate $i\in\{1,2\}$. Let $\mathcal T$ be the collection
recorded in a single signed pass of Subsection~\ref{sec:direct}
with initial size at most $\lambda$ and threshold $\lambda$.
We write $T$ for a recorded family and also for its top interval,
$\nu_T$ for its frequency, and
\[
 s_P:=|I_P|,\qquad D_P:=D_{I_P},\qquad c(P):=c(I_P),\qquad
 \phi_P:=\phi_{Pi},\qquad a_P:=a_{Pi}.
\]
For $M:=\sum_{T\in\mathcal T}|T|$, the argument in
Subsection~\ref{sec:direct} gives
\begin{align}
 \sum_P |a_P|^2&\sim \lambda^2 M,\notag\\
 \sum_{P,Q}|a_Pa_Q|\,|\langle\phi_P,\phi_Q\rangle|
             &\lesssim \lambda^2 M,\notag\\
 \sum_{P,Q\in T}|a_Pa_Q|\,|\langle\phi_P,\phi_Q\rangle|
           +\sum_{P\in T}|a_P|^2&\lesssim \lambda^2|T|
                  \qquad(T\in\mathcal T).\label{eq:abgram}
\end{align}
Here the first two sums are over the recorded packets and all
implicit positive constants and positive equivalence constants
depend only on the fixed packet bounds. Indeed,
the size and \eqref{eq:qualify} give the two bounds for the
squared coefficient mass. The proof of the absolute Gram sum
estimate uses only the scalar coefficients and the separation
within the pass. Therefore, it remains valid when $a_P$ is
obtained from a function depending on $c(P)$.

For a measurable function $u_c$ on $\R$ and $J\in\mathcal J_c$,
let $u_{c,J}$ be the function on $\R/(4|J|\Z)$ equal to $u_c$ on
$J$ and zero on the remainder of a period containing $J$. Norms
and convolutions on this circle use Haar probability measure.
A triple $(T,c,J)$ with $T\in\mathcal T$ and $J\in\mathcal J_c$
is said to be \emph{relevant} if $J\subseteq D_P$ for some $P\in T$
with $c(P)=c$.

\begin{lemma}\label{lem:terminal-aux}
Let $b\in[1,\infty)$, $\lambda\in[e^{-b},\infty)$, and
$A_0\in[C_*(1+b)^2,e^b]$, where $C_*$ is sufficiently large.
For measurable functions $u_c$ with $\|u_c\|_\infty\le e^b$ for any
label $c$, let $a_P=\langle u_{c(P)},\phi_P\rangle$. With these
coefficients, let $\mathcal T$ be the trees recorded in one finite
signed pass as in Subsection~\ref{sec:direct}, with threshold
$\lambda$ and initial size at most $\lambda$.
Assume that the following statements hold.
\begin{enumerate}[\normalfont(i)]
\item
The packet profiles have the uniform Schwartz bounds of
Subsection~\ref{sec:packet-start} and satisfy \eqref{eq:termgevrey}.
The assigned intervals satisfy \eqref{eq:leafass}, and the overlap
of the distinct intervals $D_I$ is at most $e^{8b}$.
\item
The coefficients $a_P$ satisfy \eqref{eq:abgram}.
\item
There exist $R\in[0,e^b]$ and numbers $m'_{c,J}\in[0,1]$ such that
\begin{align*}
 \|u_{c,J}\|_2^2&\le e^b m'_{c,J}
                  \qquad\text{for any }J\in\mathcal J_c,\\
 \sum_{\genfrac{}{}{0pt}{}{c,J}{(T,c,J)\ \mathrm{relevant}}}
 |J|m'_{c,J}&\le R|T|\qquad\text{for any }T\in\mathcal T.
\end{align*}
\end{enumerate}
If the series on the right of \eqref{eq:terminal-aux} is finite, then
\begin{equation}\label{eq:terminal-aux}
 \lambda^4\sum_{T\in\mathcal T}|T|
 \lesssim (1+b)^2 A_0^3 R
 \sum_c\sum_{J\in\mathcal J_c}|J|\frac{\|u_{c,J}*u_{c,J}\|_2^2}{m'_{c,J}},
\end{equation}
where the summand is taken to be zero when $m'_{c,J}=0$.
The constant $C_*$ and the implicit positive constant depend only
on the fixed packet and Gram bounds.
\end{lemma}

\begin{proof}
Let $F$ denote the series on the right of \eqref{eq:terminal-aux}.
The case $M=0$ is immediate. Since \textup{(iii)} with $R=0$ implies
\textup{(iii)} for any $R\in(0,e^b]$, the case $R=0$ follows by
letting $R$ tend to zero in the estimate for positive $R$.

\proofstep{1}{Localization and square estimates}
For any $T\in\mathcal T$, the intervals $I_P$ of a fixed length in $T$
are disjoint and satisfy $I_P\subseteq T\cap D_P$. At any point,
distinct lengths correspond to distinct assigned intervals. Hence the
overlap assumption gives $\sum_{P\in T}s_P\le e^{8b}|T|$. We discard
the packets with $|a_P|<\epsilon_0 e^{-6b}\sqrt{s_P}$, where
$\epsilon_0\in(0,1)$ is sufficiently small. Their squared coefficient
mass is at most $\epsilon_0^2e^{-4b}M\le\epsilon_0^2\lambda^2M$.

Let $\theta_D$ be a translate and dilate of a fixed smooth cutoff
with values in $[0,1]$, supported in the central quarter of $D$ and
equal to one on the central sixth. For the retained packets, let
\[
 S_{T,c}:=\sum_{\genfrac{}{}{0pt}{}{P\in T}{c(P)=c}}
              a_P\phi_P\theta_{D_P},\qquad S_c:=\sum_T S_{T,c}.
\]
We claim that
\begin{align}
 \lambda^2 M&\lesssim\left|\sum_c\langle u_c,S_c\rangle\right|,\notag\\
 \sum_c\|S_c\|_2^2&\lesssim\lambda^2M,\qquad
 \sum_c\|S_{T,c}\|_2^2\lesssim\lambda^2|T|.
 \label{eq:leafgram}
\end{align}
Here the norms and pairings are on $\R$ with Lebesgue measure.
By \eqref{eq:leafass}, the support of $1-\theta_{D_P}$ is at distance
at least $\frac{A_0s_P}{36}$ from $c_{I_P}$. By \eqref{eq:termgevrey},
\eqref{eq:abgram}, and the Cauchy--Schwarz inequality, we obtain
\[
 \left|\sum_P |a_P|^2-\sum_c\langle u_c,S_c\rangle\right|
 \lesssim e^{b-\kappa\sqrt{A_0}}\sum_P|a_P|\sqrt{s_P}
 \lesssim e^{5b-\kappa\sqrt{A_0}}\lambda M ,
\]
where the sums over $P$ are over the retained packets and $\kappa$
is a fixed positive constant. Since $\lambda\ge e^{-b}$, from
\eqref{eq:abgram} and the bound on the discarded mass, we deduce the
lower bound in \eqref{eq:leafgram} for sufficiently large $C_*$.

For a fixed $I$ and any scalars $b_P$, the Cauchy--Schwarz
inequality and Plancherel's identity give
\begin{align*}
 \left\|\sum_{I_P=I}b_P\phi_P\right\|_1
 &\lesssim\sqrt{|I|}\left\|
 \left[1+\left(\frac{\cdot-c_I}{|I|}\right)^2\right]
       \sum_{I_P=I}b_P\phi_P\right\|_2\\
 &\lesssim\sqrt{|I|}\left(\sum_{I_P=I}|b_P|^2\right)^{1/2},
\end{align*}
where the last inequality used the uniform Schwartz bounds and the
bounded overlap of the Fourier supports, which is preserved under
multiplication by the polynomial. Since all packets with $I_P=I$
have label $c(I)$, by duality and $\|u_{c(I)}\|_\infty\le e^b$,
we obtain $\sum_{I_P=I}|a_P|^2\lesssim e^{2b}|I|$.

For any subcollection of the retained packets, let
$E_D:=\sum_{D_P=D}|a_P|^2$, with the sum restricted to that
subcollection. The distinct time intervals $I$ assigned to $D$
have the same length, are disjoint, and lie in $D$. Thus,
$E_D\lesssim e^{2b}|D|$. Since the retained coefficients satisfy
$\frac{|a_P|}{\sqrt{s_P}}\le\epsilon_0^{-1}e^{6b}\frac{|a_P|^2}{s_P}$,
by \eqref{eq:termgevrey} we obtain
\[
 \left|(1-\theta_D(x))\sum_{D_P=D}a_P\phi_P(x)\right|
 \lesssim \epsilon_0^{-1}e^{6b-\kappa\sqrt{A_0}}\frac{E_D}{|D|}
       \left(1+\frac{|x-c_D|}{|D|}\right)^{-4},
\]
where we used $s_P=\frac{|D|}{A_0}$ and
$|x-c_{I_P}|\gtrsim |D|+|x-c_D|$ on the support of $1-\theta_D$,
and decreased $\kappa$ to absorb the factor $A_0$. By summing
over annuli about $c_D$ and using $E_D\lesssim e^{2b}|D|$, we obtain
\begin{align*}
 \left|\left\langle\sum_D(1-\theta_D)\sum_{D_P=D}a_P\phi_P,v
        \right\rangle\right|
 &\lesssim\epsilon_0^{-1}e^{7b-\kappa\sqrt{A_0}}
        \sum_D\sqrt{E_D|D|}\inf_D\mathcal M v\\
 &\lesssim\epsilon_0^{-1}e^{11b-\kappa\sqrt{A_0}}
         \left(\sum_D E_D\right)^{1/2}\|v\|_2
         \qquad\text{for any }v\in L^2(\R),
\end{align*}
where $\mathcal M$ is the Hardy--Littlewood maximal operator and
the last inequality used the overlap bound
$\sum_D |D|(\inf_D\mathcal M v)^2\le e^{8b}\|\mathcal M v\|_2^2$.
Since $\sqrt{A_0}\ge\sqrt{C_*}(1+b)$, the factor
$\epsilon_0^{-1}e^{11b-\kappa\sqrt{A_0}}$ is at most one for sufficiently
large $C_*$.
By duality, the cutoff error for each label is bounded in $L^2$
by a constant times the square root of its squared coefficient mass.
Squaring, summing over the labels, and using the absolute Gram
bounds for the uncut sums in \eqref{eq:abgram} yields the two square
estimates in \eqref{eq:leafgram}, globally and within a fixed tree.

\proofstep{2}{Oscillation on the terminal intervals}
For a relevant triple $(T,c,J)$, let $\ell:=|J|$ and
\[
 L_{T,c,J}:=\sup_{y\in J}\left[
 |S_{T,c}(y)|+\ell |(e(-\nu_T\,\cdot)S_{T,c})'(y)|\right].
\]
By the partition property of $\mathcal J_c$, any $D_P$ with
$c(P)=c$ that meets $J$ contains $J$. Since
$s_P|\tau_{Pi}-\nu_T|\le10^5$ and $|D_P|\ge s_P$, the derivative of
$e(-\nu_T\,\cdot)\phi_P\theta_{D_P}$ at $y$ is bounded in absolute
value by a constant times $s_P^{-3/2}(1+\frac{|y-c_{I_P}|}{s_P})^{-2}$.
At a fixed length, the squared decay factors sum to a bounded
quantity by the disjointness of the time intervals in $T$.
By the Cauchy--Schwarz inequality at each length and
$\sum_{s\in 2^\Z:\,s\ge\frac{\ell}{A_0}}s^{-1}\lesssim\frac{A_0}{\ell}$,
we obtain
\[
 L_{T,c,J}\lesssim
 \left(\frac{1}{\ell}\int_J|S_{T,c}|^2\right)^{1/2}
 + A_0\left(\sum_{\genfrac{}{}{0pt}{}{P\in T,\, c(P)=c}{J\subseteq D_P}}
                \frac{|a_P|^2}{s_P}\right)^{1/2},
\]
where we also bounded the oscillation of the demodulated sum on $J$
by $\ell$ times the supremum of the absolute value of its derivative.
Using the disjointness of the terminal intervals for each label and
$\sum_{J\in\mathcal J_{c(P)}:\,J\subseteq D_P}|J|=A_0s_P$, we obtain
\begin{equation}\label{eq:leafW}
 \sum_{\genfrac{}{}{0pt}{}{c,J}{(T,c,J)\ \mathrm{relevant}}}|J|L_{T,c,J}^2
 \lesssim \sum_c\|S_{T,c}\|_2^2+A_0^3\sum_{P\in T}|a_P|^2
 \lesssim A_0^3\lambda^2 |T|,
\end{equation}
where the last inequality used \eqref{eq:leafgram} and \eqref{eq:abgram}.
By \textup{(iii)}, the Cauchy--Schwarz inequality, and \eqref{eq:leafW},
we obtain
\begin{equation}\label{eq:leafosc}
 \sum_{\genfrac{}{}{0pt}{}{c,J}{(T,c,J)\ \mathrm{relevant}}}
       |J|\sqrt{m'_{c,J}} L_{T,c,J}
 \lesssim A_0^{3/2}\sqrt R\,\lambda |T|.
\end{equation}

\proofstep{3}{The Fourier coefficients on the terminal intervals}
For $J\in\mathcal J_c$ and $\ell:=|J|$, let
\[
 U_{c,J}(k):=\frac{1}{\ell}\int_J u_c(y)e\left(-\frac{ky}{\ell}\right)\,dy
          =4\widehat u_{c,J}(4k)\qquad(k\in\Z).
\]
By Parseval's identity and \textup{(iii)}, we obtain
\[
 \sum_k|U_{c,J}(k)|^2\le4e^b m'_{c,J},\qquad
 \sum_k|U_{c,J}(k)|^4\le4^4\|u_{c,J}*u_{c,J}\|_2^2.
\]
We omit the intervals with $m'_{c,J}=0$, on which $u_c$ vanishes
almost everywhere. We split the pairing into the coefficients below
$\tau\sqrt{m'_{c,J}}$ in absolute value and those at least that large,
where
\[
 \tau:=\frac{c_0\lambda}{(1+b)A_0^{3/2}\sqrt R}
\]
and $c_0\in(0,1)$ is sufficiently small.

For the small coefficients, we expand $S_c=\sum_T S_{T,c}$.
The restriction of $S_{T,c}$ to $J$ vanishes unless $(T,c,J)$ is
relevant. Using $\sup_J|S_{T,c}|\le L_{T,c,J}$ for $|k-\ell\nu_T|\le1$
and integrating by parts after demodulation for
$|k-\ell\nu_T|\in(1,\infty)$, we obtain
\[
 \left|\frac{1}{\ell}\int_J S_{T,c}(y)e\left(-\frac{ky}{\ell}\right)\,dy
 \right|\lesssim \frac{L_{T,c,J}}{1+|k-\ell\nu_T|}.
\]
Let $p:=2(1+b)$ and $p':=\frac{p}{p-1}$. By comparison with
$1+\sum_{n\ge1}n^{-p'}$, we obtain
$\|(1+|k-\ell\nu_T|)^{-1}\|_{\ell^{p'}(\Z)}\lesssim p$,
uniformly in $\ell\nu_T$. Using the threshold and the
$\ell^2$ bound for $U_{c,J}$, we obtain
\begin{align*}
 \left(\sum_{|U_{c,J}(k)|<\tau\sqrt{m'_{c,J}}}
             |U_{c,J}(k)|^p\right)^{1/p}
 &\le \tau\sqrt{m'_{c,J}}\left(\frac{4e^b}{\tau^2}\right)^{1/p}\\
 &\lesssim c_0^{-1/2}\tau\sqrt{m'_{c,J}},
\end{align*}
where the last inequality used
$\tau\ge\frac{c_0e^{-3b}}{1+b}$ and $p=2(1+b)\ge4$. By H\"older's
inequality in $k$ and \eqref{eq:leafosc}, the total contribution
of the small coefficients is bounded by a constant times
\[
 c_0^{-1/2}(1+b)\tau A_0^{3/2}\sqrt R\,\lambda M
 =c_0^{1/2}\lambda^2 M.
\]
For sufficiently small $c_0$, this contribution is absorbed in
the lower bound in \eqref{eq:leafgram}.

For the large coefficients, using the $\ell^4$ bound for $U_{c,J}$,
we obtain
\[
 \sum_{c,J}|J|\sum_{|U_{c,J}(k)|\ge\tau\sqrt{m'_{c,J}}}|U_{c,J}(k)|^2
 \le \tau^{-2}\sum_{c,J}\frac{|J|}{m'_{c,J}}\sum_k|U_{c,J}(k)|^4
 \le4^4\tau^{-2} F .
\]
Since the terminal intervals for each label are disjoint and
cover the support of $S_c$, by Parseval's identity, the
Cauchy--Schwarz inequality, and \eqref{eq:leafgram}, we obtain
\[
 \lambda^2M\lesssim
 \tau^{-1}\sqrt F\left(\sum_c\|S_c\|_2^2\right)^{1/2}
 \lesssim\tau^{-1}\sqrt F\,\lambda\sqrt M.
\]
Thus, by squaring and substituting the value of $\tau$, we obtain
\eqref{eq:terminal-aux}.
\end{proof}

\section{A recursion for the original spatial forms}\label{sec:recursive}

In this section, we prove a recursive estimate for the original
forms \eqref{eq:pieces} on families of bounded overlap.

Let $P$ be a sufficiently large positive number and $A_0$ the dyadic
number in $[e^{\sqrt P},2e^{\sqrt P})$. For fixed $s,t,\eta\in(0,\infty)$,
$A_0^sP^t\le e^{\eta P}$ for sufficiently large $P$.

Let $J_0$ be an interval in a fixed shifted dyadic grid. We refer
to the intervals in this grid as \emph{cells}. Let $\{I\}$ be a finite
family of standard dyadic intervals such that
$\|\sum_I\1_I\|_\infty\le e^P$. Suppose that to each $I$ there
corresponds a cell $D_I\subseteq J_0$ satisfying
\begin{equation}\label{eq:newassign}
       |D_I|=A_0|I|,\qquad |c_I-c_{D_I}|\le\frac{|D_I|}{18}.
\end{equation}
In particular, $I\subseteq D_I$. Throughout this section we use
the Gevrey cutoffs of Subsection~\ref{sec:terminal-aux} in
\eqref{eq:pieces}.

Fix $A\ge2$ and let $|h|\le1$ on $\R$. For $i\in\{1,2\}$,
let $Y_i\in[\exp(-P^A),1]$ and $0\le f_i\le1$ be supported in
$J_0$. We assume that $d_{f_i}(I)\le Y_i$ for any $I$ in the family
and $\int_{J_0}f_i\le Y_i|J_0|$. When the family is nonempty,
the latter inequality follows from \eqref{eq:witness} with $D=J_0$.
We assume that $f_i$ vanishes outside $\{x\in J_0:q_i(x)=1\}$,
where $q_i$ is the pullback of a $[0,1]$-valued Lipschitz function
along an affine map from $\R$ to a torus. The torus has dimension
at most $P^A$, and the function on the torus has Lipschitz constant
at most $e^{P^A}$. The function $q_i$ is called a \emph{mask} for $f_i$.
In particular, the constant function $1$ is a mask for any $f_i$
supported in $J_0$.

For any fixed $\theta\in(0,\frac14)$, let
\begin{equation}\label{eq:budget}
 \mathcal B(J_0):=|J_0|(Y_1Y_2)^{1-\theta}
 \prod_{i=1}^2\left[\max\{Y_i,\av_{J_0}q_i\}\right]^\theta.
\end{equation}

\begin{proposition}\label{prop:recur}
Under the above assumptions, let $l$ be a nonnegative integer,
$\varepsilon_0\in(0,\frac{1}{10})$, and $\eta\in(0,\infty)$.
For sufficiently large $P$,
\begin{equation}\label{eq:recur}
 \left|\sum_I\Lambda_I(f_1,f_2,h)\right|
 \le \mathcal B(J_0)\,e^{\eta P}
 \left(e^{\frac32\varepsilon_0P}
                   +e^{(1-l\varepsilon_0\theta)P}\right),
\end{equation}
where the lower bound on $P$ depends only on $l$, $A$, $\varepsilon_0$,
$\theta$, $\eta$, and the fixed cutoffs.
\end{proposition}

\subsection{A test on each cell}\label{sec:masktest}

In this subsection, we use the test on a cell to bound localized
fourth moments on that cell and its children.

By combining the affine maps for the two masks and extending each
torus function independently of the added coordinates, we write
$q_i(x)=Q_i(z^0+x\lambda)$ with $Q_i\colon\mathbb T^d\to[0,1]$
and $d\le 2P^A$. If the combined frequency list is empty, we use
one zero frequency. For a nonempty family, we use
Lemma~\ref{lem:lie-gauss} with frequency vector $\lambda$,
$A'=A+1$, and $C=100(A+2)$ on the dyadic scales between the
smallest and largest lengths $|I|$ in the family. We denote by
$Q_{i,T}$ the function $Q_T$ in Lemma~\ref{lem:lie-gauss} with
$Q=Q_i$ and $z=z^0$.

Fix one of the resulting blocks $[a,b]$ and let $G$, $\rho$, $K$,
$n$, $W$, and $\sigma$ be as in Lemma~\ref{lem:lie-gauss}.
We write $V$ for the Lie algebra of $G$ and $c_G$ for the density
of Haar measure in its local coordinates. Let
\[
  \nu=\int_G K^{4/3},\qquad \Omega=\|K*K\|_2^2,\qquad
  k_z(x)=K(z-\rho(x))\quad(z\in G,\ x\in\R).
\]
By \eqref{eq:lie-ratio}, we have $\Omega\sim C_Y^n\nu^3$, where
the positive equivalence constants are absolute. Moreover,
$\log(1/\nu)$ and $\log(1/\Omega)$ are bounded by a polynomial
in $P$ depending only on $A$.

On a cell $D$ we use Lebesgue measure. For $J$ equal to $D$ or either of its children,
we consider the circle $\R/(4|J|\Z)$ with Haar probability measure
$dx/(4|J|)$ on a period containing $J$. A function given on $J$
is extended by zero on the rest of this period. In particular,
$f k_z$ is formed on $J$ before this extension.
We use Lemma~\ref{l:drc} and Proposition~\ref{p:angular} on this
circle via the measure-preserving group isomorphism
$t\mapsto 4|J|t$ from $\R/\Z$.

\begin{lemma}\label{lem:cleanangular}
There exists $A_1\in(A+1,\infty)$ depending only on $A$ with the
following property. Let $D$ be a cell with $|D|\ge A_0a$, let
$c\in[e^{-P^A},1]$, and let $0\le u\le1$ on $D$. Assume that
\begin{equation}\label{eq:anytest}
 \int_D u Q\le c\int_D Q+e^{-P^{A_1}}|D|
\end{equation}
for any $Q$ obtained by composing a $[0,1]$-valued function on a
torus with an affine map from $\R$ to that torus, where the torus has
dimension at most $P^{A_1}$ and the function on the torus has Lipschitz
constant at most $e^{P^{A_1}}$. Then, for any $z\in G$,
\begin{equation}\label{eq:angularmass}
                \int_D u k_z^{4/3}\lesssim c\nu |D| .
\end{equation}
Moreover, if $J$ is $D$ or either child of $D$ and $0\le f\le u$ on $J$,
then
\begin{equation}\label{eq:angularcap}
 \frac{1}{4|J|}\int_J f k_z^{\frac{4}{3}}\lesssim c\nu,\qquad
 \|(f k_z)*(f k_z)\|_2^2\lesssim c^2\frac{\Omega}{\nu^2}
 \left(\frac{1}{4|J|}\int_J f k_z^{\frac{4}{3}}\right)^2,
\end{equation}
where the convolution and the norm are taken on the circle of
length $4|J|$. The implicit positive constants in
\eqref{eq:angularmass} and \eqref{eq:angularcap} are independent
of $D$, $u$, $f$, $z$, $c$, $P$, and the dimensions.
\end{lemma}

\begin{proof}
Write $\xi=e^{-P^{A_1}}$.

\proofstep{1}{The mass estimate}
For either Gaussian on $V$
\[
 \Phi(y)=\exp\left(-\frac{|y|^2}{2\sigma^2}\right)
 \qquad\text{or}\qquad
 \Phi(y)=\exp\left(-\frac{2|y|^2}{3\sigma^2}\right),
\]
let $\Phi_0$ be its restriction to the ball of radius $2W\sigma$,
extended by zero to $G$. For $n\ge1$, let $\mathcal Q$ be the cubes
in an orthonormal grid of mesh $\sigma\exp(-P^C)$ meeting this ball.
These cubes lie in the ball of radius $5\sqrt d\,W\sigma$, and on
any such cube the oscillation of $\log\Phi$ is at most
$10W\sqrt d\,\exp(-P^C)\le1$. By \eqref{eq:lie-box} and this
oscillation bound, we obtain
\begin{equation}\label{eq:gaussian-line-local}
 \frac{1}{|I|}\int_I \Phi_0(w-m\rho(x))\,dx
 \lesssim \sum_{E\in\mathcal Q}|E|_G\sup_E\Phi
 \lesssim c_G\int_V\Phi(y)\,dy
\end{equation}
for $|I|\ge\frac{a}{4}$, $w\in G$, and $m\in\{1,2\}$, where the
implicit positive constants are absolute. For $n=0$,
the bound of the line average by $c_G\int_V\Phi$ holds with both
quantities equal to one.

To apply \eqref{eq:anytest}, we multiply the second Gaussian
centered at $z$ on the ambient torus by a radial cutoff equal
to one up to radius $W\sigma$ and decreasing linearly to zero at
radius $(W+1)\sigma$. This majorant of $k_z^{\frac{4}{3}}$ has
Lipschitz constant bounded by an absolute multiple of
$\frac{1}{\sigma}$. Since $(W+1)\sigma\le2W\sigma$, from
\eqref{eq:gaussian-line-local} with $w=z$ and $m=1$ and the first
comparison in \eqref{eq:lie-gaussian-integrals}, it follows that
the integral of this majorant along $\rho(x)$ over $D$ is
$\lesssim\nu|D|$. Taking $A_1$ large enough to admit this test and
to ensure $\xi\le c\nu$, we obtain \eqref{eq:angularmass} from
\eqref{eq:anytest}. Since $|J|\ge\frac{|D|}{2}$ and $f\le u$ on $J$,
this also proves the first estimate in \eqref{eq:angularcap}.

\proofstep{2}{Tests on the circle}
Fix $J$ and $f$ as in the statement and write
$m=\frac{1}{4|J|}\int_J f k_z^{\frac{4}{3}}$.
Let $\eta_1\in(0,\frac{1}{100})$ satisfy
$\log(\frac{2}{\eta_1})\le P^{\frac{A_1}{10}}$.
For any polynomial test $Q$ in Lemma~\ref{l:drc}, we represent
each frequency in its spectrum by a word in $W_1(\kappa)$ and
replace the generators by independent torus coordinates. The
resulting polynomial has at most $3^{\#\kappa}$ terms with
coefficients of modulus at most one. Since its frequencies lie
in $\{-1,0,1\}^{\#\kappa}$, the logarithm of one plus its Lipschitz
constant is bounded by a constant times $\#\kappa$.

Truncating the real part of the polynomial to $[0,1]$ preserves
its values on the line with frequency vector $\frac{\kappa}{4|J|}$.
Since $\#\kappa\lesssim[\log(\frac{2}{\eta_1})]^8$, the pullback
$Q$ is admissible in \eqref{eq:anytest} for sufficiently large $P$.
Using \eqref{eq:anytest}, $|D|\le 2|J|$, and the nonnegativity
of $Q$, we obtain
\[
 \frac{1}{4|J|}\int_J fQ
 \le \frac{1}{4|J|}\int_D uQ
 \le c\int_{\R/(4|J|\Z)} Q+\frac{\xi|D|}{4|J|}
 \le c\int_{\R/(4|J|\Z)} Q+\eta_1,
\]
where the last inequality used
$\log(\frac{2}{\eta_1})\le P^{\frac{A_1}{10}}$.
Thus, $f$ satisfies \eqref{eq:sift-test} with $c$ and $\eta_1$.

When $n=0$, we have $k_z=1$ and $\nu=\Omega=1$. We take
$\eta_1=\exp(-3P^A)\le c^2$. Applying Lemma~\ref{l:drc} with the
auxiliary function identically one, we find that the autocorrelation
$f*\check f$ is bounded by $64(cm+\eta_1)$ outside a set of
measure at most $\eta_1$. Its integral is $m^2$ and its supremum
is at most $m$. Thus, by Parseval's identity and $m\lesssim c$,
\[
 \|f*f\|_2^2=\|f*\check f\|_2^2
 \le 64(cm+\eta_1)m^2+\eta_1m^2\lesssim c^2m^2 .
\]
This proves \eqref{eq:angularcap} when $n=0$.

\proofstep{3}{The fourth moment for positive dimension}
Suppose now that $n\ge1$. On the circle of length $4|J|$, let
\[
 E=\{x\in J:|z-\rho(x)|\le W\sigma\}.
\]
For $x\in E$, represent $z-\rho(x)$ in the local Euclidean
coordinates of Lemma~\ref{lem:lie-gauss}, and map the cube
$[-W\sigma,W\sigma]^n$ affinely onto $[0,1]^n$. Let $S(x)$ be
the resulting point. If $x_1+x_2=x_3+x_4$ on the circle with
$x_i\in E$, the same equality holds on $\R$, since $J+J$ has
length $2|J|$. By the homomorphism property of $\rho$, the sums
of the corresponding representatives agree modulo $\Z^d$. Their
difference has norm at most $4W\sigma<1$, so these sums agree
in the Lie algebra. Consequently,
$S(x_1)+S(x_2)=S(x_3)+S(x_4)$. For the weight $k$ we take the
full Gaussian in the rescaled coordinates. Since its Euclidean
Lipschitz constant before rescaling is at most $1/\sigma$, its
Lipschitz constant with respect to the maximum norm is at most
$2W\sqrt n$. With $b=f$ in Proposition~\ref{p:angular}, the function
$U$ is $f k_z$ and $\int_E f\,k(S)^{\frac{4}{3}}=m$.

For a sufficiently large absolute constant $C_0$, let
$\alpha=C_0 c_G(2W\sigma)^n$. Since $c_G$ is the reciprocal of
the covolume of $V\cap\Z^d$, which is the square root of a
positive integer Gram determinant, it follows that $c_G\le1$.
Thus, $\alpha\le1$ for sufficiently large $P$.
By \eqref{eq:lie-box} with $I=J$, we obtain $|E|\le\alpha$ in
normalized circle measure. Since $K$ is bounded by one and is
supported in the cube of side $2W\sigma$, it follows that
$\nu\le\alpha$. We choose
\[
 \theta_1=\frac{1}{200}\left(\frac{c^2 C_Y^n\nu}{\alpha}\right)^3
 \in \left(0,\frac{1}{100}\right).
\]
By the definition of $\theta_1$ and \eqref{eq:lie-gaussian-integrals},
we obtain
\begin{equation}\label{eq:avoidcycle}
 \theta_1^{\frac{1}{3}}\alpha\le c^2 C_Y^n\nu,\qquad
 \log\left(\frac{1}{\theta_1}\right)\lesssim P^A+n\log(2W),
\end{equation}
where the second inequality used $c\ge e^{-P^A}$ and
$\frac{\alpha}{\nu}\lesssim(2W)^n$ after canceling $c_G\sigma^n$.

In Proposition~\ref{p:angular}, we take $\theta=\theta_1$,
let $M$ be the least dyadic number at least $100n$, and choose
\[
 D_0=\theta_1^{-1},\qquad
 N=\lceil 200(1+\log D_0+n)\rceil,\qquad
 R_N=\frac{\theta_1 M^{-2N}}{200(1+2W\sqrt n)} .
\]
Since $\operatorname{Lip}(k)\le2W\sqrt n$, it follows that $R_N$
satisfies the required upper bound. By \eqref{eq:avoidcycle} and
$M\le200n$, we obtain
\[
 \log\left(\frac{1}{R_N}\right)
 \lesssim [P^A+n\log(2W)]\log(2n).
\]
Since $n\le d\le P^{A+1}$ and $C=100(A+2)$, it follows that
$2W\sigma R_N\ge\sigma\exp(-P^C)$ for sufficiently large $P$.
The inverse image of a cube $B$ of side $R_N$ under the affine
rescaling has side length $2W\sigma R_N$. If this inverse image
meets the ball of radius $W\sigma$, it lies in the ball of radius
$5\sqrt d\,W\sigma$. By \eqref{eq:lie-box} we obtain
\[
 |\{x\in E:S(x)\in B\}|\le\alpha R_N^n=D_0\theta_1\alpha R_N^n
\]
for sufficiently large $C_0$, as required in \textup{(i)} of
Proposition~\ref{p:angular}.

Let
\[
 \eta_1=\frac{c\theta_1\alpha^3}{2000N}\left(\frac{R_N}{3}\right)^n .
\]
Since $c\ge e^{-P^A}$ and $\alpha\ge\nu$, from
\eqref{eq:lie-ratio} and the bounds on $\theta_1$, $N$, and $R_N$,
it follows that $\log(\frac{2}{\eta_1})$ is bounded by a fixed power
of $P$ depending only on $A$.
The same conclusion holds for $\log(\frac{1}{\sigma})$ by
Lemma~\ref{lem:lie-gauss} and for $\log(\frac{1}{c\nu})$ by
\eqref{eq:lie-ratio} and $c\ge e^{-P^A}$. Thus, we can choose
$A_1$ depending only on $A$ so that the tests in Steps~1 and~2
are admissible and their errors have the required bounds. This
choice also covers $\eta_1=\exp(-3P^A)$ when $n=0$.

By Young's inequality and $f^{\frac{4}{3}}\le f$, we obtain
\[
 \|(f k_z)*(f k_z)\|_2^2
 \le\left(\int_{\R/(4|J|\Z)} (f k_z)^{\frac{4}{3}}\right)^3
 \le m^3.
\]
Combining this estimate with \eqref{eq:angular-fourth}, we obtain
\begin{align*}
 \|(f k_z)*(f k_z)\|_2^2
 &\lesssim c C_Y^n m^3+\min\{m^3,\theta_1\alpha^3\}\\
 &\le c C_Y^n m^3+\theta_1^{\frac{1}{3}}\alpha m^2\\
 &\lesssim c^2 C_Y^n\nu m^2,
\end{align*}
where the last inequality used $m\lesssim c\nu$ from Step~1
and \eqref{eq:avoidcycle}. Using \eqref{eq:lie-ratio}, we obtain
\eqref{eq:angularcap}.
\end{proof}

\subsection{Proof of Proposition~\ref{prop:recur}}

In this subsection, we estimate the remainders satisfying
\eqref{eq:anytest} and the parts removed in the recursion.

Under the assumptions of Proposition~\ref{prop:recur}, fix a nonempty
subfamily of the time intervals $I$ with lengths in one block $[a,b]$
of Subsection~\ref{sec:masktest} and with assigned cells $D_I$
contained in a cell $T$. For $i=1,2$, let $\gamma_i(I)$ be a label
for $I$, and let $f_{i,\gamma}$ be nonnegative functions indexed by
the labels. We write
\[
 u_{i,D}:=\sum_{\gamma\in\{\gamma_i(I):D_I\subseteq D\}} f_{i,\gamma},
 \qquad \beta_i:=\max\left\{Y_i,\int_G Q_{i,T}\right\},
\]
where $D$ is a cell contained in $T$.

\begin{lemma}\label{lem:tested-families}
Let $\eta\in(0,\infty)$ and $c_i\in[e^{-P^A},1]$ for $i=1,2$.
Assume that the following statements hold.
\begin{enumerate}[\normalfont(i)]
\item $|T|\le A_0b$ and $\|\sum_{D\in\{D_I\}}\1_D\|_\infty\le e^{6P}$.
\item $\sum_\gamma f_{i,\gamma}\le\1_T f_i$ for $i=1,2$.
\item For $i=1,2$, \eqref{eq:anytest} holds with $u=u_{i,D}$ and
$c=c_i$ on any cell $D\subseteq T$ containing at least one $D_I$.
\end{enumerate}
Then, for sufficiently large $P$,
\[
 \left|\sum_I\Lambda_I(f_{1,\gamma_1(I)},f_{2,\gamma_2(I)},h)\right|
 \le e^{\eta P}|T|\prod_{i=1}^2\left[(c_i\beta_i)^{\frac{3}{4}}
 Y_i^{\frac{1}{4}}\right],
\]
where the lower bound on $P$ depends only on $A$, $\eta$, and the
fixed cutoffs.
\end{lemma}

\begin{proof}
\renewcommand{\steplevel}{4}
\pdfbookmark[3]{Proof of Lemma \ref{lem:tested-families}}{proof-tested}
\proofstep{1}{An integral representation of the spatial forms}
We use the relation $y_1+y_2=2y_3$ satisfied by the three points
$y_1=x-t$, $y_2=x+t$, and $y_3=x$ in \eqref{eq:pieces}.
Since $\rho$ is a homomorphism, by translating $z$ and $v$ by
$\rho(y_1)$ and $\rho(y_2)$, respectively, we obtain
\begin{equation}\label{eq:jointrepr}
 \iint_{G^2} k_z(y_1)k_v(y_2)
      (K*K)(z+v-2\rho(y_3))\,dz\,dv=\Omega .
\end{equation}
Indeed, after the translations the integral equals
$\iint_{G^2}K(z)K(v)(K*K)(z+v)\,dz\,dv=\|K*K\|_2^2$.

Let $(z_1,z_2)=(z,v)$ and put
\[
 w_{i,\gamma}=f_{i,\gamma}k_{z_i},\qquad
 w_3(x)=\1_T(x)h(x)(K*K)(z+v-2\rho(x)).
\]
Since the midpoint of two points in $T$ belongs to $T$, the
factor $\1_T$ leaves the integral unchanged. By \eqref{eq:pieces},
\eqref{eq:jointrepr}, and Fubini's theorem, the sum in the lemma
equals
\[
 \frac{1}{\Omega}\iint_{G^2}\sum_I
     \Lambda_I(w_{1,\gamma_1(I)},w_{2,\gamma_2(I)},w_3)\,dz\,dv .
\]

By the convolution comparison in Step~4 of the proof of
Lemma~\ref{lem:lie-gauss}, we obtain $(K*K)^2\le c_G^2(\pi\sigma^2)^n\Phi_0$
for the first Gaussian used in \eqref{eq:gaussian-line-local}.
Since $T$ contains an assigned cell, it follows that $|T|\ge A_0a$.
For fixed $z,v\in G$, using $|h|\le1$, \eqref{eq:gaussian-line-local}
with $w=z+v$ and $m=2$, and \eqref{eq:lie-gaussian-integrals}, we
obtain
\[
 \|w_3\|_2^2\lesssim |T|c_G^3(\pi\sigma^2)^n(2\pi\sigma^2)^{\frac{n}{2}}
 \lesssim |T|\Omega .
\]
If $w_{i,\gamma}(x)\ne0$, then $x\in T$, $q_i(x)=1$, and
$|z_i-\rho(x)|\le W\sigma$. By \eqref{eq:lie-shift} and the Lipschitz
bound of $Q_i$, we obtain
\[
 Q_{i,T}(z_i)
 \ge 1-\exp(-3P^{A'}-P^C)-e^{P^A}W\sigma
 \ge \frac{1}{2},
\]
where we used $|T|\le A_0b\le e^Pb$ and
$\sigma\le\exp(-2P^{A'})$. Thus, it suffices to integrate over
$V_1\times V_2$, where
\[
 V_i=\{u\in G:Q_{i,T}(u)\ge\frac{1}{2}\},\qquad |V_i|_G\le2\beta_i .
\]

\proofstep{2}{Packing estimates for a signed pass}
For any $i\in\{1,2\}$ and label $\gamma$ used for that coordinate,
we start from $T$ and bisect precisely the cells that are proper
ancestors of some $D_I$ with $\gamma_i(I)=\gamma$. The leaves $J$
partition $T$, and each assigned cell of label $\gamma$ is a union
of leaves. For a leaf $J$, we take $D=J$ if $J=T$ and otherwise
take its parent $D$. Since $D$ contains an assigned cell of label
$\gamma$, we have $|D|\ge A_0a$ and $f_{i,\gamma}\le u_{i,D}$ on $J$.
By hypothesis \textup{(iii)}, we obtain \eqref{eq:anytest} on
$D$ with $u=u_{i,D}$ and $c=c_i$.

Let
\[
 m_{i,\gamma,J}=\frac{1}{4|J|}\int_J f_{i,\gamma}k_{z_i}^{\frac{4}{3}},
 \qquad M_i(z_i)=\sum_{\gamma,J}|J|m_{i,\gamma,J}.
\]
Since the leaves of any fixed label partition $T$,
$4M_i(z_i)=\sum_\gamma\int_T f_{i,\gamma}k_{z_i}^{\frac{4}{3}}$.
By $|w_{i,\gamma}|^2\le f_{i,\gamma}k_{z_i}^{\frac{4}{3}}$,
hypothesis \textup{(ii)}, Haar invariance, and \eqref{eq:witness},
we obtain
\begin{align}
 \sum_\gamma\|w_{i,\gamma}\|_2^2 &\le 4M_i(z_i)\le |T|,\notag\\
 \int_G M_i(z_i)\,dz_i &\le\frac{\nu}{4}\int_T f_i
                      \le\frac{\nu}{4}Y_i|T|.
 \label{eq:massintegral}
\end{align}

Fix one class and one profile in \eqref{eq:packet-series}. Consider
a signed pass for coordinate $i\in\{1,2\}$ with threshold $\lambda$
and initial size at most $\lambda$. Write $T'$ for a recorded
tree and its top interval. By \eqref{eq:abgram}, the
Cauchy--Schwarz inequality, and \eqref{eq:massintegral}, we obtain
\[
 \lambda^2\sum_{T'}|T'|\lesssim\sum_P|a_P|^2
 \lesssim \left(M_i(z_i)\lambda^2\sum_{T'}|T'|\right)^{\frac12},
\]
where the second inequality used the pairing of the packet synthesis
within a label $\gamma$ with $w_{i,\gamma}$, and the sum over $P$ is over the
recorded packets. Grouping the synthesis by label only deletes
cross terms from the absolute Gram sum in \eqref{eq:abgram}.

In Lemma~\ref{lem:terminal-aux}, we use $u_\gamma=w_{i,\gamma}$ and
$m'_{\gamma,J}=m_{i,\gamma,J}$. Since
$|w_{i,\gamma}|^2\le f_{i,\gamma} k_{z_i}^{\frac{4}{3}}$, it follows
that $\|\1_J w_{i,\gamma}\|_2^2\le m_{i,\gamma,J}\le1$ on the circle
of length $4|J|$. By \eqref{eq:angularcap} with $f=f_{i,\gamma}$
on $J$, we obtain the bound $\lesssim c_i^2\frac{\Omega}{\nu^2}M_i(z_i)$
for the series in \eqref{eq:terminal-aux}.

For a recorded tree with top $T'$, let $D$ run over the maximal
assigned cells of its packets. These cells are disjoint and
$\sum_D|D|\lesssim A_0|T'|$, since each contains a time interval
$I\subseteq T'$ and has length $A_0|I|$. Any relevant pair
$(\gamma,J)$ has $J$ contained in a unique maximal $D$, with
$\gamma$ among the labels in $u_{i,D}$. By disjointness of the
leaves with a fixed label and \eqref{eq:angularmass}, we obtain
\[
 \sum_{\genfrac{}{}{0pt}{}{\gamma,J}{(T',\gamma,J)\ \mathrm{relevant}}}
       |J|m_{i,\gamma,J}
 \le \frac14\sum_D\int_D u_{i,D} k_{z_i}^{\frac{4}{3}}
 \lesssim c_i\nu\sum_D|D|
 \lesssim A_0c_i\nu|T'|.
\]
Thus, we can take $R=C' A_0 c_i\nu$ for a sufficiently large
absolute constant $C'$.

By \eqref{eq:lie-ratio} and $c_i\ge e^{-P^A}$, we can choose $b_*$
to be a fixed power of $P$, depending only on $A$, such that
$b_*\ge P^2$ and $c_i,\Omega\ge e^{-\frac{b_*}{100}}$. Since
$A_0\in[e^{\sqrt P},2e^{\sqrt P})$, for sufficiently large $P$
we have $C_*(1+b_*)^2\le A_0\le e^{b_*}$, $R\le e^{b_*}$, and
$e^{6P}\le e^{8b_*}$. Taking $b=b_*$ in
Lemma~\ref{lem:terminal-aux}, by \eqref{eq:termgevrey},
\eqref{eq:newassign}, \eqref{eq:abgram}, and the bounds above,
we obtain the second estimate below when $\lambda\ge e^{-b_*}$.
When $\lambda\in(0,e^{-b_*})$, the same estimate follows from the
energy bound because $\lambda^2\le\frac{c_i^3\Omega}{\nu}$.
Thus, for any $\lambda\in(0,\infty)$,
\begin{align}
 \lambda^2\sum_{T'}|T'|&\lesssim M_i(z_i),\notag\\
 \lambda^4\sum_{T'}|T'|&\lesssim
 (1+b_*)^2 A_0^4 c_i^3\frac{\Omega}{\nu}M_i(z_i).
 \label{eq:passfinal}
\end{align}

\proofstep{3}{Summation over the sizes}
If $M_i(z_i)=0$ for either $i$, then the corresponding
$w_{i,\gamma}$ vanish almost everywhere by \eqref{eq:massintegral}.
For positive masses, let
\[
 F_i=\left(\frac{c_i^3\Omega M_i(z_i)}{\nu|T|}\right)^{\frac14}
 \quad(i=1,2),\qquad F_3=\sqrt{\Omega}.
\]
At a dyadic level $s$, we use the thresholds
\[
 \lambda_i(s)=\min\left\{F_i\sqrt{s},\,
                   s\left(\frac{M_i(z_i)}{|T|}\right)^{\frac12}\right\}
 \quad(i=1,2),\qquad \lambda_3(s)=F_3s.
\]
For a finite collection in the fixed class and profile, we start
with $s$ large enough that the respective thresholds dominate the
three sizes. We reduce the sizes successively using the two signed
passes of Subsection~\ref{sec:direct} in each coordinate.
By monotonicity, the resulting $j$-size is at most
$\frac12\lambda_j(s)\le\lambda_j(\frac{s}{2})$, so we can continue
at $\frac{s}{2}$. By \eqref{eq:single}, each packet with a nonzero
product of coefficients is eventually removed.

By \eqref{eq:passfinal}, any signed pass for $i=1,2$ satisfies
$\sum_{T'}|T'|\lesssim (1+b_*)^2 A_0^4|T|s^{-2}$, using the
second estimate for $\lambda_i(s)=F_i\sqrt{s}$ and the first
estimate for $\lambda_i(s)=s(\frac{M_i(z_i)}{|T|})^{\frac12}$.
The same bound for the third coordinate follows from
\eqref{eq:packing} and $\|w_3\|_2^2\lesssim\Omega|T|$.

By \eqref{eq:massintegral} and the choice of $b_*$, we have
$\frac{M_i(z_i)}{|T|F_i^2}
=(\frac{\nu M_i(z_i)}{c_i^3\Omega|T|})^{\frac12}\le e^{b_*}$.
Moreover, since $|w_3|\le1$, the packet coefficients for $w_3$
have modulus at most a constant times $\sqrt{|I_P|}$. Each tree
contains at most one packet for any time interval, so the overlap
bound $e^P$ gives an initial third size $\lesssim e^{\frac{P}{2}}$,
which is at most $e^{b_*}F_3$ for sufficiently large $P$.
Using \eqref{eq:one-tree}, the contribution at level $s$ is
therefore bounded by a constant times
\[
 (1+b_*)^2 A_0^4 |T| F_1F_2F_3
 \min\left\{1,e^{b_*}s,\frac{e^{b_*}}{s}\right\}.
\]
Indeed, the product of the first two thresholds is at most
$F_1F_2s\min\{1,e^{b_*}s\}$, and the third size is at most
$F_3\min\{s,e^{b_*}\}$. The sum of the displayed minimum over
dyadic $s$ is $\lesssim 1+b_*$ by the geometric sums outside
$[e^{-b_*},e^{b_*}]$. These estimates are uniform in the finite
collection, the class, and the profile. By exhausting the packets
and summing the profile weights in \eqref{eq:packet-series}, we obtain
\[
 \left|\sum_I \Lambda_I(w_{1,\gamma_1(I)},w_{2,\gamma_2(I)},w_3)\right|
 \lesssim (1+b_*)^3 A_0^4 |T|F_1F_2F_3.
\]

\proofstep{4}{Integration over the two group variables}
By H\"older's inequality, $|V_i|_G\le2\beta_i$, and
\eqref{eq:massintegral}, we obtain
\begin{align*}
 \int_{V_i} F_i\,dz_i
 &\le |V_i|_G^{\frac34}
       \left(\frac{c_i^3\Omega}{\nu|T|}\int_G M_i(z_i)\,dz_i\right)^{\frac14}\\
 &\lesssim\Omega^{\frac14}(\beta_i c_i)^{\frac34}Y_i^{\frac14}.
\end{align*}
Since $F_i$ depends only on $z_i$ and $F_3=\sqrt{\Omega}$, the
integral of $F_1F_2F_3$ over $V_1\times V_2$ factors, and the powers
of $\Omega$ cancel the factor $\frac{1}{\Omega}$ from Step~1.
Since $b_*$ is a fixed power of $P$ and $A_0\in[e^{\sqrt P},2e^{\sqrt P})$,
the constant multiple of $(1+b_*)^3 A_0^4$ in the resulting bound
is at most $e^{\eta P}$ for sufficiently large $P$, depending
only on $A$, $\eta$, and the fixed cutoffs.
\end{proof}

\begin{proof}[Proof of Proposition~\ref{prop:recur}]
We argue by induction on $l$, proving the assertion for any fixed
$A\ge2$ and $\eta\in(0,\infty)$ at each step. For $l=0$, by
Subsection~\ref{sec:count} and the overlap bound, we obtain
\[
 \sum_I|\Lambda_I(f_1,f_2,h)|
 \lesssim Y_1Y_2\sum_I |I|\le e^P Y_1Y_2|J_0|\le e^P\mathcal B(J_0),
\]
which gives \eqref{eq:recur} for sufficiently large $P$.
Let $l\ge1$ and assume that the assertion holds at $l-1$.

\renewcommand{\steplevel}{4}
\pdfbookmark[3]{Induction in Proposition \ref{prop:recur}}{proof-recursion}
\proofstep{1}{Reduction to the maximal cells of a block}
Let $|h|\le1$, and let $u_i$ and $v_i$ be measurable functions
with $|u_i|,|v_i|\le1$ and $u_i=v_i$ on $D_I$ for $i\in\{1,2\}$.
Then
\begin{equation}\label{eq:gev-tail}
 \left|\Lambda_I(u_1,u_2,h)-\Lambda_I(v_1,v_2,h)\right|
 \lesssim e^{-c_*\sqrt{A_0}}|I|,
\end{equation}
where the positive constant $c_*$ and the implicit positive constant
depend only on the cutoffs. Indeed, wherever the two integrands in
\eqref{eq:pieces} differ, at least one of $x-t$ and $x+t$ lies outside
$D_I$. By \eqref{eq:newassign}, we obtain $|x-c_I|+|t|\gtrsim A_0|I|$
on this region. Thus, the Gevrey decay of the two kernels in
\eqref{eq:pieces} yields \eqref{eq:gev-tail}. For any fixed $A'>0$,
$\exp(P^{A'}-c_*\sqrt{A_0})\to0$ as $P\to\infty$.

Consider the decomposition of the scales in
Subsection~\ref{sec:masktest}. The intervals at any exceptional
scale are disjoint, and the number of exceptional scales is bounded
by a fixed power of $P$ by Lemma~\ref{lem:lie-gauss}. Thus, for
sufficiently large $P$, their total contribution is bounded by
$e^{\frac{\eta P}{2}}Y_1Y_2|J_0|$. In one of the remaining blocks,
let $T$ run over the maximal assigned cells. By \eqref{eq:gev-tail},
we may restrict the inputs to each $T$ in the sum over $D_I\subseteq T$,
with total error at most $C e^{P-c_*\sqrt{A_0}}|J_0|$. We retain
the notation $f_i$ for the restrictions.

For each $T$, let
\[
 \beta_i=\max\left\{Y_i,\int_G Q_{i,T}\right\},\qquad
 c_i=\min\left\{1,\frac{e^{\varepsilon_0 P}Y_i}{\beta_i}\right\}.
\]
In particular, $c_i\ge Y_i\ge e^{-P^A}$. By \eqref{eq:witness},
$\int_T f_i\le Y_i|T|$. For any assigned cell $U\subseteq T$,
we also have
\begin{equation}\label{eq:propagate}
 \av_U q_i\lesssim\beta_i,\qquad
 \sum_T |T|\beta_i\lesssim |J_0|\max\{Y_i,\av_{J_0}q_i\}.
\end{equation}
Indeed, $|U|\ge A_0a$ and $|T|\le A_0b\le e^Pb$, and the error
in \eqref{eq:lie-mask} is at most $Y_i$. By \eqref{eq:lie-mask} on
$U$, we obtain the first estimate in \eqref{eq:propagate}. Taking
$U=T$ in \eqref{eq:lie-mask}, we obtain
$\beta_i\lesssim Y_i+\av_T q_i$. The second estimate in
\eqref{eq:propagate} follows by summing over the disjoint cells $T$.
Thus, if $\mathcal B_T=|T|Y_1Y_2\prod_i(\beta_i/Y_i)^\theta$,
H\"older's inequality with exponents $1/\theta$, $1/\theta$, and
$1/(1-2\theta)$ gives $\sum_T\mathcal B_T\lesssim\mathcal B(J_0)$.

\proofstep{2}{Decomposition of the inputs on a fixed cell \texorpdfstring{$T$}{T}}
Let $A_1$ be the exponent from Lemma~\ref{lem:cleanangular} and
write $\xi=e^{-P^{A_1}}$. Starting at $T$, we test the current
remainders on any cell of any path ending at an assigned cell $D_I$, including both endpoints.
If \eqref{eq:anytest} fails for a remainder $u$ of the $i$th
input on $D$, there exist an admissible $Q$ and $s\in[0,1]$ such that
\[
 \int_{D\cap\{Q\ge s\}}u>
 c_i |D\cap\{Q\ge s-\xi/2\}|+\xi|D|/2 .
\]
Indeed, integrating the reverse inequality over $s\in[0,1]$
would give \eqref{eq:anytest}, since the shift by $\xi/2$
increases the integral of the measure by at most $\xi|D|/2$.
For this removal, indexed by $v$, let
\[
 D_v=D,\quad r_v=u\1_{D\cap\{Q\ge s\}},\quad
 m_v=\int r_v,\quad q_v=\min\{1,\max\{0,1+2(Q-s)/\xi\}\}.
\]
The mask $q_v$ equals one on the removed part and has torus
Lipschitz constant at most $2\exp(2P^{A_1})$. By the choice of $s$
and the fact that \eqref{eq:anytest} always holds for $c_i=1$,
\begin{equation}\label{eq:recursivecharge}
 c_i<1,\qquad m_v\ge\xi|D_v|/2,\qquad \int_{D_v}q_v\le m_v/c_i .
\end{equation}
We subtract $r_v$ from the current remainder on the whole line
and repeat the test. At each $D$ we finish the first input before
testing the second, then pass both tested remainders to the children.
By \eqref{eq:recursivecharge}, only finitely many removals occur
at each cell. Since incomparable cells are disjoint, for each
$i$ the corresponding removed functions sum pointwise to at most
$f_i$. In particular,
\[
 \sum_v m_v\le Y_i|T|,\qquad
 \sum_v |D_v|\le 2Y_i|T|/\xi ,
\]
where both sums are taken over the removals from that input.

Let $R$ be the least power of two at least $e^{5P}/\xi$.
We discard $I$ if the path from $T$ through $D_I$ contains
at least $R$ removals in either input or more than $e^{6P}$
distinct assigned cells. Since $I\subseteq D_I$, integrating the
three counting functions over $T$ bounds the measure of the union
of the discarded intervals by
\[
 \frac{2(Y_1+Y_2)|T|}{R\xi}
       +e^{-6P}\sum_I |D_I|\le (4+A_0)e^{-5P}|T|,
\]
where we used $\sum_I|D_I|\le A_0e^P|T|$. By the overlap bound and
Subsection~\ref{sec:count}, the absolute contribution of these
intervals is at most a constant multiple of
$(4+A_0)e^{-4P}Y_1Y_2|T|$. By nesting, the retained distinct cells
have overlap at most $e^{6P}$.

For a cell $D$ let $f_{i,D}^+$ be the remainder after the removals
through $D$. For a removal $v$ from input $i$, let $g_{j,v}$ be
the other remainder immediately before $v$, where $j=3-i$.
Telescoping on each retained path gives the forms with inputs
$f_{1,D_I}^+$ and $f_{2,D_I}^+$ and, for each $v$, the sum
\begin{equation}\label{eq:rectelescope}
 (-1)^{i-1}\sum_{\genfrac{}{}{0pt}{}{I\ {\mathrm{retained}}}{D_I\subseteq D_v}}
               \Lambda_I(r_v,g_{j,v},h).
\end{equation}
Here $g_{j,v}$ is fixed throughout this sum, and the sign follows
from the oddness of the kernel in \eqref{eq:pieces}.

\proofstep{3}{Application of the induction hypothesis to the removed parts}
By the overlap bound, the terms in \eqref{eq:rectelescope} for which
$d_{r_v}(I)\le\xi e^{-4P}$ contribute at most a constant multiple of
$Y_j\xi e^{-3P}|D_v|$. Summing over $v$ gives
$O(e^{-3P}Y_1Y_2|T|)$. Since $r_v\le f_i$, we may group the
remaining intervals according to
$d/2<d_{r_v}(I)\le d$, with $d=2^{-k}Y_i$ and $k\ge0$.

In one such class restrict both inputs to the disjoint maximal
assigned cells $U$ of this class. The sum of the errors in
\eqref{eq:gev-tail} is negligible since the sum of the lengths
$|I|$ with multiplicity over all removals is at most
$e^P\sum_v|D_v|$. By \eqref{eq:localdensity} and \eqref{eq:witness},
the new density and average bounds are $d$ and $Y_j$. For each $U$,
an interval $I$ of this class with $D_I=U$ gives
$\mathcal M r_v\gtrsim d/A_0$ on $U$ by \eqref{eq:witness}.
Thus, by the weak type $(1,1)$ estimate and \eqref{eq:recursivecharge},
\[
 \sum_U d|U|\lesssim A_0m_v,\qquad
 \sum_U |U|\max\{d,\av_U q_v\}\lesssim A_0m_v+m_v/c_i.
\]
Since $g_{j,v}\le f_j$, we retain $q_j$ as its mask. With
$b_U=\max\{d,\av_U q_v\}$, by \eqref{eq:budget},
\eqref{eq:propagate}, and H\"older's inequality, we obtain
\begin{align*}
 \sum_U\mathcal B(U)
 &\lesssim Y_j(\beta_j/Y_j)^\theta
      \left(\sum_U d|U|\right)^{1-\theta}
      \left(\sum_U b_U|U|\right)^\theta\\
 &\lesssim A_0 Y_j(\beta_j/Y_j)^\theta m_v c_i^{-\theta}.
\end{align*}
The gain in the induction now follows from $c_i<1$. Indeed,
$c_i^{-\theta}=e^{-\varepsilon_0\theta P}(\beta_i/Y_i)^\theta$
and $\sum_v m_v\le Y_i|T|$. Since $d>\xi e^{-4P}$, there are
$O(P^{A_1}+P)$ choices of $d$, and $A_2=A_1+4$, which depends
only on $A$, is sufficient for both the lower density bounds and
the new mask. Applying \eqref{eq:recur} on each $U$ with $l-1$,
$A_2$, and $\frac{\eta}{4}$ in place of $l$, $A$, and $\eta$,
respectively, and summing over the classes and the removals,
we obtain, apart from the errors already estimated, the bound
\begin{equation}\label{eq:newhigh}
 \mathcal B_T e^{(\frac{\eta}{2}-\varepsilon_0\theta)P}
 \left(e^{\frac32\varepsilon_0P}
              +e^{[1-(l-1)\varepsilon_0\theta]P}\right),
\end{equation}
where the constant multiple of $A_0$ times the number of density
classes was bounded by $e^{\frac{\eta P}{4}}$ for sufficiently
large $P$.

\proofstep{4}{Estimation of the tested remainders}
For $i\in\{1,2\}$, we number the removals in the complete tree by
their order along each path. For $1\le k<R$, let $H_{i,k}$ be the sum of all
parts of index $k$ and put $H_{i,R}=f_i-\sum_{k<R}H_{i,k}$.
In particular, $H_{i,R}$ includes all the parts of index at least
$R$. For a vertex $D$ of a retained path, let $n_i(D)$ be the
number of removals through $D$. Then
\[
 f_{i,D}^+=\sum_{k=n_i(D)+1}^R H_{i,k}\quad\text{on }D .
\]
Indeed, any removal with index $k\le n_i(D)$ meeting $D$ must
lie on that path. At $D=D_I$, replacing $f_{i,D_I}^+$ by this
sum on the whole line gives the error \eqref{eq:gev-tail} once
per input and per interval.

Starting with $\{1,\ldots,R\}$ and successively bisecting it,
we partition each suffix $\{n_i(D_I)+1,\ldots,R\}$ into maximal
dyadic blocks. There is at most one such block of any given
length. Indeed, each proper maximal block is the right child of
a parent crossing the left endpoint of the suffix.
Fix one block length for each input and retain the intervals for
which both blocks occur. For the corresponding label $\gamma$ let
$f_{i,\gamma}=\sum_{k\in\gamma}H_{i,k}$. At any vertex $D$, the
distinct blocks used below it are disjoint since they have the
same length. By the monotonicity of $n_i$ along paths, they all
lie in $\{n_i(D)+1,\ldots,R\}$. Hence, on $D$, the sum of the
corresponding functions is at most $f_{i,D}^+$ and satisfies
\eqref{eq:anytest}. The sum over all distinct labels is also
bounded on the line by $\1_T f_i$.

Applying Lemma~\ref{lem:tested-families} with $\frac{\eta}{4}$ in place
of $\eta$ and using $\beta_i c_i\le e^{\varepsilon_0 P}Y_i$, we obtain
the bound $|T|Y_1Y_2e^{(\frac{\eta}{4}+\frac32\varepsilon_0)P}$ for a
fixed pair of lengths. The number of pairs is $O((P^{A_1}+P)^2)$,
hence at most $e^{\frac{\eta P}{4}}$ for sufficiently large $P$.
Summing over the pairs yields
\begin{equation}\label{eq:newlow}
 |T|Y_1Y_2e^{(\frac{\eta}{2}+\frac32\varepsilon_0)P}.
\end{equation}

Since $|T|Y_1Y_2\le\mathcal B_T$ and
$-\varepsilon_0\theta+1-(l-1)\varepsilon_0\theta
=1-l\varepsilon_0\theta$, using \eqref{eq:newhigh},
\eqref{eq:newlow}, and \eqref{eq:propagate} to sum over $T$, we
obtain a bound for each block by a fixed constant times
\[
 \mathcal B(J_0)e^{\frac{\eta P}{2}}
 \left(e^{\frac32\varepsilon_0P}
             +e^{(1-l\varepsilon_0\theta)P}\right).
\]
The earlier error estimates are included in this bound, using
the disjointness of the maximal cells $T$ and
$\mathcal B(J_0)\ge |J_0|Y_1Y_2$. The exceptional scales together
satisfy the same bound. Since the number of blocks is bounded by
a fixed power of $P$, it follows that the constants and this count
are absorbed by $e^{\frac{\eta P}{2}}$ for sufficiently large $P$.
This proves \eqref{eq:recur}.
\end{proof}

\section{Proof of Theorem~\ref{thm:all}}\label{sec:conclusion}

In this section, we prove Theorem~\ref{thm:all} using
Propositions~\ref{prop:nx} and~\ref{prop:recur}.

\begin{proof}[Proof of Theorem~\ref{thm:all}]

\proofstep{1}{Reduction to the exceptional intervals}
Let $E,F,H,f,g,X$, and $Y$ be as in
Subsection~\ref{sec:strategy}, and let $\delta\in(0,1/10)$.
We claim that, for any finite collection $\mathcal C$ of standard
dyadic intervals, there exists an open set $O$ with $|O|\le1/4$
such that, for any $|h|\le\1_{H\setminus O}$,
\begin{equation}\label{eq:finalrestricted}
 \left|\sum_{I\in\mathcal C}\Lambda_I(f,g,h)\right|
 \lesssim_\delta (XY)^{1-\delta},
\end{equation}
provided $Y$ is sufficiently small depending only on $\delta$.
In particular, the implicit positive constant is independent of
the collection $\mathcal C$ and the functions $f$, $g$, and $h$.

Let $Z:=XY$ and $P:=\log(2/Z)$. We first choose $N$ sufficiently
large and then $\eps$ sufficiently small so that the hypotheses
of Proposition~\ref{prop:nx} hold and
\[
 \frac{1}{2N}+C_\circ 10^N\eps<\frac{\delta}{2}.
\]
Let $O$ and $\mathcal X$ be given by that proposition.
Since $B<2Z^{-\eps}$, $\Gamma=B^{10^N}$, and $Z\le Y$,
by \eqref{eq:nxres} we obtain
\[
 \left|\sum_{I\in\mathcal C\setminus\mathcal X}
                    \Lambda_I(f,g,h)\right|
 \lesssim_\delta Z^{1-1/(2N)-C_\circ10^N\eps}
 \le Z^{1-\delta/2}.
\]

\proofstep{2}{Summation over \texorpdfstring{$\mathcal X$}{the exceptional intervals}}
For any $\tau\in2^\Z$, let
\[
 \mathcal X_\tau:=
 \left\{I\in\mathcal X:\frac{\tau}{2}<
 \max\left\{\frac{d_f(I)}{X},\frac{d_g(I)}{Y}\right\}\le\tau\right\}.
\]
By Proposition~\ref{prop:nx}\textup{(i)} and \eqref{eq:density},
$Z^2\le\tau\lesssim1$ whenever $\mathcal X_\tau\ne\emptyset$.

Let $A_0$ be as in Section~\ref{sec:recursive}. Observe that one
can choose fifteen shifted dyadic grids on $\R$ so that, at any
dyadic length $s$, their interval centers together are spaced by
$\frac{s}{15}$. Thus, for any $I\in\mathcal X_\tau$, we can choose
a cell $D_I$ of length $A_0|I|$ in one of these grids with
$|c_I-c_{D_I}|\le\frac{|D_I|}{30}$, which gives \eqref{eq:newassign}.

Fix $\tau$ and one grid. Among the cells $D_I$ in this grid with
$I\in\mathcal X_\tau$, we select those that are maximal with respect
to inclusion, counting each cell only once. For any selected cell
$J_0$, choose an interval $I\in\mathcal X_\tau$ with $D_I=J_0$.
Using the lower bound in the definition of $\mathcal X_\tau$ and
\eqref{eq:witness}, we find that
either $\mathcal Mf\gtrsim\frac{\tau X}{A_0}$ on $J_0$ or
$\mathcal Mg\gtrsim\frac{\tau Y}{A_0}$ on $J_0$. By disjointness and
the weak type $(1,1)$ estimate for $\mathcal M$, we have
\begin{equation}\label{eq:finaltops}
 \sum_{J_0}|J_0|\lesssim\frac{A_0}{\tau}
 \left(\frac{\|f\|_1}{X}+\frac{\|g\|_1}{Y}\right)
 \lesssim\frac{A_0}{\tau}.
\end{equation}
We now decompose the real and imaginary parts of $f$ and $g$ into
their positive and negative parts, keeping the same subcollections.
Let $f_1$ and $f_2$ be any two such nonnegative parts of $f$ and $g$,
respectively. By the definition of $\mathcal X_\tau$ and the bounds
$f_1\le |f|$ and $f_2\le |g|$, we obtain $d_{f_1}(I)\le Y_1:=\tau X$
and $d_{f_2}(I)\le Y_2:=\tau Y$ for any $I\in\mathcal X_\tau$.

For the fixed grid and $\tau$, using $I\subseteq D_I$,
\eqref{eq:gev-tail}, \eqref{eq:nxoverlap}, and \eqref{eq:finaltops},
we obtain
\begin{align*}
 &\sum_{J_0}\sum_{I:\,D_I\subseteq J_0}
 \left|\Lambda_I(f_1,f_2,h)
       -\Lambda_I(f_1\1_{J_0},f_2\1_{J_0},h)\right|\\
 &\qquad\lesssim e^{-c_*\sqrt{A_0}}
       \sum_{J_0}\sum_{I:\,D_I\subseteq J_0}|I|\\
 &\qquad\lesssim e^{-c_*\sqrt{A_0}}Z^{-1}\sum_{J_0}|J_0|
       \lesssim e^{-c_*\sqrt{A_0}}A_0Z^{-3},
\end{align*}
where the last inequality used $\tau\ge Z^2$. Since $A_0\ge e^{\sqrt P}$,
it follows that the sum of these errors over the $O(P)$ possible
values of $\tau$ and the fifteen grids is $O(Z^2)$.

Fix a selected cell $J_0$. The pairs $(I,D_I)$ with $D_I\subseteq J_0$
satisfy \eqref{eq:newassign}. By \eqref{eq:nxoverlap}, we obtain
\[
 \left\|\sum_{I:\,D_I\subseteq J_0}\1_I\right\|_\infty
 \le Z^{-1}<e^P.
\]
Since $0\le f_i\1_{J_0}\le f_i\le1$, it follows that
$d_{f_i\1_{J_0}}(I)\le d_{f_i}(I)\le Y_i$ for any $I$ in this sum.
Using \eqref{eq:witness} with $D=J_0$ and an interval $I$ with
$D_I=J_0$, we obtain
\[
 \int_{J_0} f_i(x)\,dx\le |J_0|\,d_{f_i}(I)\le Y_i|J_0|.
\]
Since $Z^2\le\tau\lesssim1$ and $Z\le X\le Y$, it follows that
$Z^3\le Y_i\lesssim Y$. Thus, $Y_i\in[e^{-P^2},1]$ for sufficiently
large $P$ and sufficiently small $Y$.
We take $q_1=q_2\equiv1$, represented by the constant function on
$\mathbb T$ with Lipschitz constant zero. Then
$\{x\in J_0:q_i(x)=1\}=J_0$, and $f_i\1_{J_0}$ vanishes outside
this set. Moreover, $|h|\le1$. Therefore, all the hypotheses of
Proposition~\ref{prop:recur} are satisfied for $f_1\1_{J_0}$ and
$f_2\1_{J_0}$ with $A=2$.

By \eqref{eq:budget}, we obtain
\[
 \mathcal B(J_0)=|J_0|(Y_1Y_2)^{1-\theta}
                =|J_0|Z^{1-\theta}\tau^{2-2\theta}.
\]
Let $\theta=\varepsilon_0=\frac{\delta}{20}$,
$\eta=\frac{\delta}{16}$, and $l=\lceil\frac{1}{\varepsilon_0\theta}\rceil$.
Then $1-l\varepsilon_0\theta\le0$. By \eqref{eq:recur} and
\eqref{eq:finaltops}, we obtain
\begin{align*}
 \sum_{J_0}\left|\sum_{I:\,D_I\subseteq J_0}
  \Lambda_I(f_1\1_{J_0},f_2\1_{J_0},h)\right|
  \lesssim A_0e^{(\eta+\frac32\varepsilon_0)P}
                      Z^{1-\theta}\tau^{1-2\theta}.
\end{align*}
Since $1-2\theta\in(0,\infty)$, it follows that the sum of
$\tau^{1-2\theta}$ over the nonempty dyadic groups is bounded
independently of $Z$. Using $A_0\le e^{\eta P}$ and
$P=\log\frac{2}{Z}$, we conclude that summing over $\tau$ and
the fifteen grids gives a bound $\lesssim_\delta Z^{1-\frac{\delta}{4}}$,
where we used $\theta+2\eta+\frac32\varepsilon_0=\frac{\delta}{4}$.
Since $Z^{1-\frac{\delta}{4}}\le Z^{1-\delta}$, adding the truncation
error and combining the bounds for the finitely many nonnegative
pairs with Step~1 yields \eqref{eq:finalrestricted}.

\proofstep{3}{The restricted weak type estimates}
Let $\alpha,\beta\in(0,1)$ satisfy $1<\alpha+\beta<2$. Fix
$\delta\in(0,\min\{1/10,1-\alpha,1-\beta\})$.
Let $E$ and $F$ be measurable subsets of $\R$ of finite positive
measure, $|f|\le\1_E$, $|g|\le\1_F$, and $\lambda\in(0,\infty)$.
Set
\[
 L:=|\{x\in\R:|\BHT(f,g)(x)|>\lambda\}|.
\]
Since $f,g\in L^2(\R)$, by \cite[Theorem~1]{LT2}, $L<\infty$.
We may assume that $L>0$. For this step, let $X:=|E|/L$ and
$Y:=|F|/L$. By the antisymmetry of $\BHT$, we may assume
$X\le Y$ by interchanging the two inputs and $\alpha,\beta$
simultaneously. We claim that
\begin{equation}\label{eq:weak}
 \lambda\lesssim_{\alpha,\beta}X^\alpha Y^\beta .
\end{equation}

Choose $Y_0\in(0,1)$, depending only on $\delta$, so that
\eqref{eq:finalrestricted} holds with $|H|=1$ whenever
$0<X\le Y<Y_0$. If $Y\ge Y_0$, applying
\cite[Theorem~1]{LT2} with the reciprocal input exponents
$\alpha$ and $1-\alpha$, we obtain
\[
 \lambda\le\frac{\|\BHT(f,g)\|_1}{L}
 \lesssim_\alpha X^\alpha Y^{1-\alpha}
 \le Y_0^{1-\alpha-\beta}X^\alpha Y^\beta ,
\]
where we used $\alpha+\beta>1$.

If $Y<Y_0$, we rescale by $x\mapsto Lx$ and keep the notation
$f,g,E,F$ for the rescaled functions and sets. Then $|E|=X$,
$|F|=Y$, and, by dilation invariance,
$\{x\in\R:|\BHT(f,g)(x)|>\lambda\}$ has measure one.
By \eqref{eq:limit}, we may choose a finite collection
$\mathcal C$ of standard dyadic intervals satisfying
\[
 \|\BHT(f,g)-T_{\mathcal C}(f,g)\|_1\le (XY)^{1-\delta}.
\]
For this $\mathcal C$, let $H'$ be the set
$\{x\in\R:|\BHT(f,g)(x)|>\lambda\}$ with the open set given by
\eqref{eq:finalrestricted} removed. Then $|H'|\ge\frac34$.
Let $h$ equal
$\frac{\overline{\BHT(f,g)}}{|\BHT(f,g)|}$ on $H'$ and zero elsewhere.
Using \eqref{eq:finalrestricted} with this $h$ and the choice of
$\mathcal C$, we obtain
\begin{align*}
 \frac{3\lambda}{4}
 &\le\int_{H'}|\BHT(f,g)(x)|\,dx
       =\left|\int_{\R}\BHT(f,g)(x)h(x)\,dx\right|\\
 &\le\left|\sum_{I\in\mathcal C}\Lambda_I(f,g,h)\right|
       +\|\BHT(f,g)-T_{\mathcal C}(f,g)\|_1\\
 &\lesssim_\delta (XY)^{1-\delta}\le X^\alpha Y^\beta,
\end{align*}
where the last inequality used the choice of $\delta$ and
$0<X\le Y<Y_0<1$. This proves \eqref{eq:weak} in this case as well.

\proofstep{4}{Interpolation and extension}\phantomsection\label{sec:upgrade}
By \eqref{eq:weak} and the definitions of $X$ and $Y$, we have
\[
 \sup_{\lambda>0}\lambda
 |\{x\in\R:|\BHT(f,g)(x)|>\lambda\}|^{\alpha+\beta}
 \lesssim_{\alpha,\beta}|E|^\alpha|F|^\beta .
\]
Let $r\in(1/2,1)$. We choose a nondegenerate triangle contained
in $\{(a,b)\in(0,1)^2:1<a+b<2\}$ with $(1/p,1/q)$ in its
interior. At each vertex $(a,b)$, we apply \eqref{eq:weak} with
$(\alpha,\beta)=(a,b)$ to obtain the restricted weak type
$(1/a,1/b,1/(a+b))$ bound.

For any $R\in(0,\infty)$, applying the multilinear Marcinkiewicz
interpolation theorem of Grafakos et al.\
\cite[Corollary~1.1]{GLLZ} with $\gamma_1=\gamma_2=-\gamma_0\ne0$
to simple functions on $[-R,R]$ extended by zero to $\R$, we
obtain the desired strong type estimate with a constant independent
of $R$.

For any $f,g\in\mathcal S(\R)$, we approximate $f$ and $g$ by
such simple functions simultaneously in their respective input
norms and in $L^2(\R)$. By bilinearity and completeness, the
outputs converge in $L^r(\R)$, while \cite[Theorem~1]{LT2}
gives convergence to $\BHT(f,g)$ in $L^1(\R)$. By uniqueness
of the limit in measure, the two limits agree almost everywhere.
For $r\in[1,\infty)$ the estimate already follows from
\cite[Theorem~1]{LT2}. By the density of $\mathcal S(\R)$ in
$L^p(\R)$ and $L^q(\R)$, bilinearity, and the completeness of
$L^r(\R)$, we obtain the asserted unique extension.
\end{proof}

\noindent\textbf{Acknowledgements.}
The authors acknowledge the use of generative AI tools to develop part of the mathematical arguments in this article.

\pdfbookmark[1]{References}{bht-bib}

\bigskip
\noindent\begin{minipage}{\linewidth}
\noindent Mingming Cao
\medskip

\noindent Institute for Advanced Study in Mathematics,
Harbin Institute of Technology,\\
Harbin 150001, The People's Republic of China
\smallskip

\noindent\textit{E-mail:} \texttt{mingming.cao@hit.edu.cn}
\bigskip

\noindent Dachun Yang, Wen Yuan and Yirui Zhao
\medskip

\noindent Laboratory of Mathematics and Complex Systems
(Ministry of Education of China), School of Mathematical Sciences,
Institute for Advanced Study, Beijing Normal University,
Beijing 100875, The People's Republic of China
\smallskip

\noindent\textit{E-mails:} \texttt{dcyang@bnu.edu.cn} (D. Yang)

\noindent\phantom{\textit{E-mails:}} \texttt{wenyuan@bnu.edu.cn} (W. Yuan)

\noindent\phantom{\textit{E-mails:}} \texttt{yiruizhao@mail.bnu.edu.cn} (Y. Zhao)
\end{minipage}


\begin{thebibliography}{99}

\bibitem{AG}
N. J. Alves and L. Grafakos,
The bilinear Hilbert transforms are not of restricted weak type
$(1,1,\frac{1}{2})$,
arXiv:2611.11401.

\vspace{-0.3cm}

\bibitem{BS}
T. F. Bloom and O. Sisask,
The Kelley--Meka bounds for sets free of three-term arithmetic progressions,
Essent. Number Theory 2 (2023), 15--44.

\vspace{-0.3cm}

\bibitem{BL}
H. J. Brascamp and E. H. Lieb,
Best constants in Young's inequality, its converse, and its generalization
to more than three functions,
Adv. Math. 20 (1976), 151--173.

\vspace{-0.3cm}

\bibitem{CCE}
E. A. Carlen and D. Cordero-Erausquin,
Subadditivity of the entropy and its relation to Brascamp--Lieb type inequalities,
Geom. Funct. Anal. 19 (2009), 373--405.

\vspace{-0.3cm}

\bibitem{Chang}
M.-C. Chang,
A polynomial bound in Freiman's theorem,
Duke Math. J. 113 (2002), 399--419.

\vspace{-0.3cm}

\bibitem{CL}
D. Cordero-Erausquin and M. Ledoux,
The geometry of Euclidean convolution inequalities and entropy,
Proc. Amer. Math. Soc. 138 (2010), 2755--2769.

\vspace{-0.3cm}

\bibitem{CS}
E. Croot and O. Sisask,
A probabilistic technique for finding almost-periods of convolutions,
Geom. Funct. Anal. 20 (2010), 1367--1396.

\vspace{-0.3cm}

\bibitem{DP}
F. Di Plinio,
The critical line for modulation invariant bilinear multipliers,
arXiv:2611.02768.

\vspace{-0.3cm}

\bibitem{GLLZ}
L. Grafakos, L. Liu, S. Lu and F. Zhao,
The
multilinear Marcinkiewicz interpolation theorem revisited:
The behavior of the constant,
J. Funct. Anal. 262 (2012), 2289--2313.

\vspace{-0.3cm}

\bibitem{Hu}
B. Hu,
Weak $L^{\frac{2}{3}}$ bounds for the bilinear Hilbert transform,
arXiv:2611.13598.

\vspace{-0.3cm}

\bibitem{KM}
Z. Kelley and R. Meka,
Strong bounds for 3-progressions,
in: 2023 IEEE 64th Annual Symposium on Foundations of Computer Science (FOCS),
IEEE, 2023, pp. 933--973.

\vspace{-0.3cm}

\bibitem{Lac}
M. T. Lacey,
The bilinear maximal functions map into $L^p$ for $\frac{2}{3}<p\le1$,
Ann. of Math. (2) 151 (2000), 35--57.

\vspace{-0.3cm}

\bibitem{LT1}
M. Lacey and C. Thiele,
$L^p$ estimates on the bilinear Hilbert transform for $2<p<\infty$,
Ann. of Math. (2) 146 (1997), 693--724.

\vspace{-0.3cm}

\bibitem{LT2}
M. Lacey and C. Thiele,
On Calder\'on's conjecture,
Ann. of Math. (2) 149 (1999), 475--496.

\vspace{-0.3cm}

\bibitem{MZ}
J. Marcinkiewicz and A. Zygmund,
Quelques in\'egalit\'es pour les op\'erations lin\'eaires,
Fund. Math. 32 (1939), 115--121.

\vspace{-0.3cm}

\bibitem{MarSau}
J.-P. Marco and D. Sauzin,
Stability and instability
for Gevrey quasi-convex near-integrable Hamiltonian systems,
Publ. Math. Inst. Hautes \'Etudes Sci. 96 (2003), 199--275.

\vspace{-0.3cm}

\bibitem{MTTsing}
C. Muscalu, T. Tao and C. Thiele,
Multi-linear operators given by singular multipliers,
J. Amer. Math. Soc. 15 (2002), 469--496.

\vspace{-0.3cm}

\bibitem{MTT}
C. Muscalu, T. Tao and C. Thiele,
$L^p$ estimates for the biest. II. The Fourier case,
Math. Ann. 329 (2004), 427--461.

\vspace{-0.3cm}

\bibitem{SanLG}
T. Sanders,
The Littlewood--Gowers problem,
J. Anal. Math. 101 (2007), 123--162.

\vspace{-0.3cm}

\bibitem{San}
T. Sanders,
On the Bogolyubov--Ruzsa lemma,
Anal. PDE 5 (2012), 627--655.

\vspace{-0.3cm}

\bibitem{Shannon}
C. E. Shannon,
A mathematical theory of communication,
Bell System Tech. J. 27 (1948), 379--423.

\vspace{-0.3cm}

\bibitem{Tao}
T. Tao,
Cancellation for the multilinear Hilbert transform,
Collect. Math. 67 (2016), 191--206.

\end{thebibliography}
\end{document}